\documentclass[11pt, reqno]{amsart}

\usepackage{amsmath,amssymb,amsthm,mathtools}
\usepackage[section]{placeins}
\usepackage{pgfplots}
\pgfplotsset{compat=1.17}
\usepackage{xcolor}
\definecolor{lava}{rgb}{0.81, 0.06, 0.13}
\definecolor{tealgreen}{rgb}{0.0, 0.51, 0.5}

\usepackage[
    a4paper,
    left=0.85in,
    right=0.85in,
    top=0.75in,
    bottom=0.75in
]{geometry}

\usepackage{microtype}
\usepackage{setspace}
\usepackage[colorlinks,linkcolor=red,citecolor=blue,urlcolor=tealgreen,hypertexnames=false]{hyperref}
\hypersetup{unicode=true}

\theoremstyle{plain}
\newtheorem{theorem}{Theorem}[section]
\newtheorem{proposition}[theorem]{Proposition}
\newtheorem{lemma}[theorem]{Lemma}
\newtheorem{corollary}[theorem]{Corollary}

\theoremstyle{definition}
\newtheorem{definition}[theorem]{Definition}
\newtheorem{heuristic}[theorem]{Heuristic derivation}

\theoremstyle{remark}
\newtheorem{remark}[theorem]{Remark}

\numberwithin{equation}{section}

\newcommand{\R}{\mathbb{R}}
\newcommand{\dd}{\,\mathrm{d}}
\newcommand{\jap}[1]{\langle #1\rangle}
\newcommand{\Mx}{\mathcal{M}_x}
\newcommand{\My}{\mathcal{M}_y}
\newcommand{\Sx}{S_x}
\newcommand{\Sy}{S_y}
\begin{document}

\title[Fujita-type conjecture of Levine]{On a Fujita-type conjecture of Levine for degenerate weakly coupled parabolic systems}

\author{Mohamed Majdoub}
\address{Department of Mathematics, College of Science, Imam Abdulrahman Bin Faisal University, P.O. Box 1982, Dammam 31441, Saudi Arabia}
\address{Basic and Applied Scientific Research Center, Imam Abdulrahman Bin Faisal University, P.O. Box 1982, Dammam 31441, Saudi Arabia}
\email{mmajdoub@iau.edu.sa}
\email{med.majdoub@gmail.com}
\email{mohamed.majdoub@fst.rnu.tn}
\urladdr{https://orcid.org/0000-0001-6038-1069}
\subjclass[2020]{Primary 35B33, 35B44, 35K57; Secondary 35A01, 35B40, 35B51, 35K40, 35K45, 35K58, 35K65}
\keywords{Fujita critical curve; weakly coupled parabolic system; partial diffusion; degenerate parabolic system; partially degenerate system; partial heat semigroups; finite-time blow-up; small-data global existence; life span; Kaplan's eigenfunction method; power-law envelopes; Levine's conjecture}
\begin{abstract}
We study the Cauchy problem for a weakly coupled system of two semilinear heat equations in $\mathbb{R}^M\times\mathbb{R}^N$, in which each component diffuses only in its own group of variables. This degenerate system was considered by H.~A.~Levine in 1996, who formulated a Fujita-type conjecture for it. We answer Levine's question. The Fujita critical curve is explicit, consists of at most three arcs, and belongs to the blow-up range. It depends on the two dimensions separately, and it is not given by scaling. Below it, every nontrivial nonnegative solution blows up in finite time. Above it, small localized data give global bounded solutions. In particular, the blow-up part of Levine's conjecture fails for every pair of dimensions. The same approach settles the partially degenerate system $u_t=u_{xx}+v^p$, $v_t=v_{xx}+v_{yy}+u^q$ in $\mathbb{R}^2$, for which Fila, Levine and Uda left a range of exponents open in 1994, and Levine's conjecture fails there as well. The blow-up proofs combine an anisotropic slaving effect with a Kaplan-type argument, fed by lower bounds for the first three nonlinear generations of the solution. Global existence follows by comparison with explicit power-law envelopes, which capture heavy tails, growing partial masses and decay rates slower than the linear ones. We also show that slowly decaying data blow up for all exponents, we give upper bounds for the life span of small solutions, and we show that, for equal dimensions, the threshold for data that are small in the natural space of partial masses differs from the threshold for localized data.
\end{abstract}
\maketitle

\section{Introduction}\label{sec:intro}

Let $M,N\ge 1$ be integers, and write $z=(x,y)\in\mathbb{R}^{M+N}$, where $x\in\mathbb{R}^M$ and $y\in\mathbb{R}^N$. We denote by $\Delta_x$ and $\Delta_y$ the Laplace operators acting on the $x$- and $y$-variables, respectively. In this paper, we consider the Cauchy problem
\begin{equation}\label{eq:system}
\begin{cases}
U_t=\Delta_x U+V^p,\\
V_t=\Delta_y V+U^q,\\
U(x,y,0)=U_0(x,y),\\
V(x,y,0)=V_0(x,y),
\end{cases}
\end{equation}
for $(x,y)\in\mathbb{R}^{M+N}$ and $t>0$, where $p,q>1$. The initial data $U_0,V_0$ are bounded and nonnegative, and at least one of them is not identically zero.

This system was considered by H.~A.~Levine in 1996 \cite{Levine1996}, who formulated a Fujita-type conjecture for it, and the question was raised again by Levine in a private communication with the author \cite{Levine}. In this paper we answer it. We determine the Fujita critical curve of \eqref{eq:system} explicitly. It consists of at most three arcs, and it belongs to the blow-up range (Corollary~\ref{cor:sharp}). On and below the curve, every nontrivial nonnegative solution blows up in finite time. Above it, small localized data give global bounded solutions. The curve depends on $M$ and $N$ separately, and not on $M+N$ alone. It is not given by scaling either. Indeed, the scaling of \eqref{eq:system} is that of the Escobedo--Herrero system in $\R^{M+N}$, but the blow-up region is strictly larger, in every dimension (Remark~\ref{rem:notMN}). As a consequence, the blow-up part of Levine's conjecture fails for every pair $(M,N)$ (Corollary~\ref{cor:levine}). The same approach settles the partially degenerate system $u_t=u_{xx}+v^p$, $v_t=v_{xx}+v_{yy}+u^q$ in $\R^2$, for which Fila, Levine and Uda \cite{FilaLevineUda1994} left a range of exponents open in 1994 (Theorem~\ref{thm:FLU}). There too, Levine's conjecture fails (Corollary~\ref{cor:FLUlevine}).

Throughout the paper we set
\begin{equation}\label{eq:alphabeta}
\alpha:=\frac{p+1}{pq-1},\qquad \beta:=\frac{q+1}{pq-1}.
\end{equation}
These exponents satisfy the identities $\alpha+1=p\beta$ and $\beta+1=q\alpha$, which will be used repeatedly. They were introduced by Escobedo and Herrero \cite{EscobedoHerrero1991} for the classical weakly coupled system, and they encode the scaling of \eqref{eq:system}. Indeed, if $(U,V)$ solves \eqref{eq:system}, then so does
\begin{equation}\label{eq:scaling}
U_\lambda(x,y,t)=\lambda^{2\alpha}U(\lambda x,\lambda y,\lambda^2t),\qquad V_\lambda(x,y,t)=\lambda^{2\beta}V(\lambda x,\lambda y,\lambda^2t),\qquad \lambda>0.
\end{equation}

For the scalar equation $u_t=\Delta u+u^p$ in $\R^n$, Fujita \cite{Fujita1966} proved that every nontrivial nonnegative solution blows up in finite time when $1<p<1+2/n$, whereas small data give global solutions when $p>1+2/n$. The critical exponent $p=1+2/n$ belongs to the blow-up range. This was shown by Hayakawa \cite{Hayakawa1973} for $n=1,2$ and by Kobayashi, Sirao and Tanaka \cite{KST1977} in every dimension (see also \cite{Sugitani1975,AronsonWeinberger1978,Weissler1981}). For the large body of work that followed, we refer to the surveys of Levine \cite{Levine1990} and of Deng and Levine \cite{DengLevine2000}, and to the monographs \cite{SGKM1995,Hu2011} and \cite[Chapter~II]{QuittnerSouplet2019}. The role of the decay of the initial data, which leads to the so-called second critical exponent, was clarified by Lee and Ni \cite{LeeNi1992} and by Wang \cite{Wang1993}. The same papers, together with the work of Gui and Wang \cite{GuiWang1995}, describe the life span of small solutions. A useful principle, due to Meier \cite{Meier1990}, is that the Fujita exponent is dictated by the decay of the linear flow. Roughly speaking, let $a^*$ be the supremum of the rates $a$ for which $\sup_{t>0}t^a\|e^{t\Delta}u_0\|_\infty<\infty$ holds for some nontrivial $0\le u_0\in L^\infty$. Then $p_F=1+1/a^*$. In $\R^n$ we have $a^*=n/2$, and we recover $p_F=1+2/n$. This point of view is well suited to \eqref{eq:system}, since its two components decay at different rates. A general approach to critical Fujita exponents along these lines was developed by Galaktionov and Levine \cite{GalaktionovLevine1998}.

For the weakly coupled system $u_t=\Delta u+v^p$, $v_t=\Delta v+u^q$ in $\R^n$ with $pq>1$, Escobedo and Herrero \cite{EscobedoHerrero1991} proved that every nontrivial nonnegative solution blows up in finite time if and only if
\begin{equation}\label{eq:EH}
\frac n2\le\max\{\alpha,\beta\}.
\end{equation}
When \eqref{eq:EH} fails, small data give global bounded solutions. We refer to \cite[Chapter~III]{QuittnerSouplet2019} for a self-contained account with further references, and to \cite{MitidieriPohozaev2001} for a proof of the blow-up part based on rescaled test functions (see also \cite{KiraneQafsaoui2002} for related systems). Shortly afterwards, Levine \cite{Levine1991} proved a Fujita-type theorem for the same system in cones and in exterior domains, under homogeneous Dirichlet conditions. In that setting, the dimension $n$ is replaced by a critical value that depends on the geometry of the domain, in the spirit of the result of Levine and Meier for the scalar equation in cones \cite{LevineMeier1990}. Further properties of this system were obtained in bounded domains \cite{EscobedoHerrero1993}, for critical blow-up and global existence numbers \cite{EscobedoLevine1995}, and for the blow-up behavior \cite{AHV1997}. The influence of the decay of the data, the life span and the large-time behavior of global solutions were studied in \cite{MochizukiHuang1998,HuangMochizukiMukai1998,Kobayashi2001,SnoussiTayachi2002}. Systems of $m\ge2$ equations coupled in a cyclic way were treated by Renc{\l}awowicz \cite{Renclawowicz2000}.

Several works have examined how unequal or degenerate diffusion affects these thresholds. Fila, Levine and Uda \cite{FilaLevineUda1994} considered $u_t=\delta\Delta u+v^p$, $v_t=\Delta v+u^q$ with $0\le\delta\le1$ and $pq>1$. When $\min\{p,q\}\ge1$, they proved that all nontrivial nonnegative solutions blow up when $\delta=0$, that is, when $u$ does not diffuse at all, and also when $0<\delta\le1$ and \eqref{eq:EH} holds. When $0<\delta\le1$ and \eqref{eq:EH} fails, they constructed nontrivial global solutions, so that \eqref{eq:EH} is the exact threshold for every $\delta\in(0,1]$ \cite[Theorem~1.1]{FilaLevineUda1994}. If moreover $n>2$ and $\max\{\alpha,\beta\}<\frac{n-2}2$, they also obtained global solutions that are bounded and satisfy explicit power-law bounds in space. They also treated the case $\min\{p,q\}<1$, and they observed that the comparison of fundamental solutions with Gaussians extends these results to uniformly elliptic operators \cite[Remark~1.1]{FilaLevineUda1994}. In the same paper, they raised the problem of \emph{partially degenerate} systems, such as $u_t=u_{xx}+v^p$, $v_t=v_{xx}+v_{yy}+u^q$ in $\R^2$, in which one component diffuses in one direction only. For this example they proved that all nonnegative solutions blow up when $\max\{\alpha,\beta\}\ge1$, and that global nontrivial solutions exist when $\max\{\alpha,\beta\}<\frac12$. The intermediate range was left open \cite[p.~812]{FilaLevineUda1994}. We settle it in Theorem~\ref{thm:FLU} below. Uda \cite{Uda1995} then treated $u_t=L_1u+t^{s_1}v^{p}$, $v_t=L_2v+t^{s_2}u^{q}$, where $s_1,s_2\ge0$, $p,q>1$, and $L_1,L_2$ are uniformly elliptic operators with smooth symmetric coefficients on the whole of $\R^n$. By means of Aronson's two-sided Gaussian bounds for the fundamental solutions \cite{Aronson1967} (see \cite[Lemma~1.1]{Uda1995}), he reduced this system to the case $L_1=L_2=\Delta$. He treated the latter with the iteration arguments of Escobedo and Herrero for blow-up, and with hot-spot supersolutions for global existence. He obtained the threshold \eqref{eq:EH}, with $\alpha$ and $\beta$ replaced by $\frac{(s_2+1)p+s_1+1}{pq-1}$ and $\frac{(s_1+1)q+s_2+1}{pq-1}$ \cite[Theorems~3.5 and~4.2]{Uda1995}. In particular, \eqref{eq:EH} is the exact threshold for any two positive diffusivities. Critical exponents for degenerate systems of porous medium type were determined by Qi and Levine \cite{QiLevine1993}. More recently, Fujita-type thresholds were obtained for coupled systems with degenerate diffusion coefficients and time-dependent sources \cite{CGLZ2024,CCCFLL2026}, and for a heat exchanger system, in which the two components are also coupled through the diffusion \cite{Treton2023}. The general interplay between reaction and diffusion, including blow-up induced or inhibited by diffusion, is surveyed by Fila and Ninomiya \cite{FilaNinomiya2005}.

For a single equation, degenerate diffusion is well understood when the operator is hypoelliptic in the sense of H\"ormander \cite{Hormander1967}. On the Heisenberg group, for instance, the Fujita exponent of $u_t=\Delta_{\mathbb H}u+u^p$ equals $1+2/Q$, where $Q$ is the homogeneous dimension \cite{Zhang1998,PohozaevVeron2000}, and sharp lifespan estimates are available \cite{GeorgievPalmieri2021}. Analogous results were obtained for a class of degenerate hypoelliptic operators \cite{Pascucci1999} and on unimodular Lie groups \cite{RuzhanskyYessirkegenov2022}. They were also obtained for degenerate equations of porous medium type on the Heisenberg group \cite{FRT2024} and, recently, for heat equations driven by general H\"ormander vector fields \cite{CKR2025}. In these situations, the commutators compensate for the missing directions, and the critical exponent is still governed by a single, possibly homogeneous, dimension. No such compensation takes place inside the equations of \eqref{eq:system}. Indeed, $\partial_t-\Delta_x$ is not hypoelliptic on $\R^{M+N}$, and only the coupling transports information in every direction.

The author has studied the Fujita phenomenon in several related settings. These include semilinear equations with spatio-temporal forcing terms \cite{Majdoub2021,Majdoub2023,AAAAM2023}, in the line of the work of Bandle, Levine and Zhang on inhomogeneous equations and systems \cite{BandleLevineZhang2000}. They also include equations with a nonlocal nonlinearity and a forcing term \cite{BBM2025a}, and mixed local--nonlocal diffusion equations with regularly varying time weights \cite{BBM2025b}. Space--time fractional diffusion equations with forcing were treated in \cite{BBM2025c}, and degenerate and singular parabolic equations with forcing in \cite{MajdoubTorebek2026}. Inhomogeneous heat equations with regularly varying forcing were considered in \cite{KumarMajdoub2026}, and parabolic equations with a singular drift supported on an interface in \cite{MajdoubMliki2026}. In all of these works, the diffusion acts in every spatial direction, possibly with a weight, a singular drift or a nonlocal operator. As a consequence, the critical exponent can be read off from the decay of a single linear flow. System \eqref{eq:system} is different in kind. Neither equation diffuses in all directions, and the diffusion directions of the two components are complementary. Whether \eqref{eq:system} exhibits a Fujita-type phenomenon, and how the critical exponents depend on the two dimensions, is precisely the question of Levine mentioned above.

The question goes back to a note of Levine \cite{Levine1996}. He considered nonnegative solutions of the system $u_t=-L_1u+v^{p}$, $v_t=-L_2v+u^{q}$, where $p,q\ge1$ and $pq>1$. Here $L_1$ and $L_2$ are uniformly elliptic operators with time-independent coefficients, acting on two subspaces $\R^{N_1}$ and $\R^{N_2}$ of $\R^{N_1+N_2-k}$, and $k$ is the dimension of their intersection. For this system, he formulated the following conjecture. If $\max\{\alpha-\frac{N_1}2,\beta-\frac{N_2}2\}<0$, then there are both nontrivial global solutions and nonglobal solutions. If $\max\{\alpha-\frac{N_1}2,\beta-\frac{N_2}2\}\ge0$, then all nontrivial solutions are nonglobal. System \eqref{eq:system} corresponds to $k=0$, $N_1=M$ and $N_2=N$, and in this case the conjecture reads
\begin{equation}\label{eq:levineconj}
\text{all nontrivial solutions blow up}\iff \alpha\ge\frac M2\quad\text{or}\quad\beta\ge\frac N2 .
\end{equation}
The heuristic behind \eqref{eq:levineconj} compares the blow-up rate of each component of the ODE system $y'=z^p$, $z'=y^q$ with the decay rate of its own linear equation. The same comparison underlies the analysis of Deng, Fila and Levine for two heat equations coupled through the boundary conditions \cite{DengFilaLevine1994}. Using Aronson's bounds, Levine reduced the problem to Laplacians acting on overlapping coordinate subspaces \cite[(1.5)]{Levine1996}. He then sketched a proof of blow-up when $\max\{\alpha,\beta\}\ge\frac12(N_1+N_2-k)$ \cite[Lemma~6]{Levine1996}. He also proposed an argument for the blow-up part of the conjecture in the subcritical case $\max\{\alpha-\frac{N_1}2,\beta-\frac{N_2}2\}>0$, based on a nondegenerate regularization of the system and on explicit subsolutions. As he pointed out himself, this argument contains a gap \cite[Remark~2]{Levine1996}. For small-data global existence when $\alpha<\frac{N_1}2$ and $\beta<\frac{N_2}2$, he referred to a manuscript of Uda \cite[Lemma~9]{Levine1996}, whose title essentially coincides with that of \cite{Uda1995}. However, the results of \cite{Uda1995} require $L_1$ and $L_2$ to be uniformly elliptic on the whole space, and they rely on Gaussian bounds that fail for $\Delta_x$ on $\R^{M+N}$. We conclude that they do not apply to \eqref{eq:system}. For small localized data, this global existence statement follows from Theorem~\ref{thm:E} below. For data that are merely small in the space $X$ of Section~\ref{subsec:notation}, it remains unproved (Remark~\ref{rem:levine}(iv)). To the best of our knowledge, apart from \cite{Levine1996}, which contains no complete proofs, system \eqref{eq:system} has not been analyzed in the literature. We shall see that the blow-up part of \eqref{eq:levineconj} fails, whatever the dimensions $M$ and $N$ (Corollary~\ref{cor:levine}).

Two structural facts drive the whole analysis. First, $U$ never moves in $y$ and $V$ never moves in $x$. Integrating each equation in its own diffusion variable, we find that the partial masses $\int U(x,y,t)\dd x$ (at fixed $y$) and $\int V(x,y,t)\dd y$ (at fixed $x$) are nondecreasing in $t$, see \eqref{eq:masses} below. Second, the linear decay rates are anisotropic. In the absence of coupling, and for data with finite partial masses, $\|U(t)\|_\infty$ decays like $t^{-M/2}$ and $\|V(t)\|_\infty$ like $t^{-N/2}$. Both rates are slower than the rate $t^{-(M+N)/2}$ of the heat semigroup on $\R^{M+N}$. In view of Meier's characterization, one therefore expects blow-up to be more likely than for the Escobedo--Herrero system in dimension $M+N$, and the critical set to depend on $M$ and $N$ separately. Both expectations are confirmed below.

\subsection{Notation and notion of solution}\label{subsec:notation}
This subsection fixes the notation used throughout the paper. We introduce the partial heat semigroups, which generate the linear part of each equation, and the partial masses, which measure the size of a function along the fibers on which each semigroup acts. They lead to the space $X$ in which small data are taken. We then define mild solutions and the global set $\mathcal G$.

For $t>0$, let $G^{(d)}_t(\xi)=(4\pi t)^{-d/2}e^{-|\xi|^2/(4t)}$ be the heat kernel of $\R^d$. For $f\in L^\infty(\R^{M+N})$ we define the \emph{partial heat semigroups}
\begin{equation*}
(\Sx(t)f)(x,y)=\int_{\R^M}G^{(M)}_t(x-x')f(x',y)\dd x',\qquad (\Sy(t)f)(x,y)=\int_{\R^N}G^{(N)}_t(y-y')f(x,y')\dd y',
\end{equation*}
with $\Sx(0)=\Sy(0)=\mathrm{Id}$. They are generated by $\Delta_x$ and $\Delta_y$, respectively. For a measurable function $f$ on $\R^{M+N}$ we introduce the two \emph{partial mass functions}
\begin{equation}\label{eq:massfunctions}
m_xf(y):=\int_{\R^M}|f(x,y)|\dd x\quad(y\in\R^N),\qquad m_yf(x):=\int_{\R^N}|f(x,y)|\dd y\quad(x\in\R^M).
\end{equation}
The subscript indicates the variable of integration. Thus $m_xf$ is a function of $y$ alone, obtained by integrating out $x$, and $m_yf$ is a function of $x$ alone, obtained by integrating out $y$. By Tonelli's theorem both are measurable, with values in $[0,\infty]$. The \emph{partial masses} of $f$ are the numbers
\begin{equation}\label{eq:partialmasses}
\begin{aligned}
\Mx(f)&:=\|m_xf\|_{L^\infty(\R^N_y)}=\operatorname*{ess\,sup}_{y\in\R^N}\int_{\R^M}|f(x,y)|\dd x,\\
\My(f)&:=\|m_yf\|_{L^\infty(\R^M_x)}=\operatorname*{ess\,sup}_{x\in\R^M}\int_{\R^N}|f(x,y)|\dd y .
\end{aligned}
\end{equation}
In words, $\Mx(f)$ is the largest mass of $f$ along the $x$-fibers $\R^M\times\{y\}$, and $\My(f)$ is the largest mass of $f$ along the $y$-fibers $\{x\}\times\R^N$. In the notation of mixed Lebesgue norms \cite{BenedekPanzone1961}, we have $\Mx(f)=\|f\|_{L^\infty_y(L^1_x)}$ and $\My(f)=\|f\|_{L^\infty_x(L^1_y)}$. The natural space for small data is
\begin{equation*}
X:=\big\{f\in L^\infty(\R^{M+N}):\ \|f\|_X:=\|f\|_\infty+\Mx(f)+\My(f)<\infty\big\},
\end{equation*}
that is, $X=L^\infty(\R^{M+N})\cap L^\infty_y(L^1_x)\cap L^\infty_x(L^1_y)$. Finally, we write $\jap t:=1+t$.

\begin{definition}\label{def:mild}
Let $0<T\le\infty$. A pair $(U,V)$ of nonnegative measurable functions on $\R^{M+N}\times(0,T)$, bounded on $\R^{M+N}\times(0,T')$ for every $T'<T$, is called a \emph{mild solution} of \eqref{eq:system} on $(0,T)$ if, for almost every $t\in(0,T)$,
\begin{equation}\label{eq:duhamel}
U(t)=\Sx(t)U_0+\int_0^t\Sx(t-s)V(s)^p\dd s,\qquad V(t)=\Sy(t)V_0+\int_0^t\Sy(t-s)U(s)^q\dd s .
\end{equation}
\end{definition}

For nonnegative bounded data, \eqref{eq:system} has a unique mild solution on a maximal interval $(0,T_{\max})$, and $\|U(t)\|_\infty+\|V(t)\|_\infty$ is unbounded near $T_{\max}$ when $T_{\max}<\infty$ (Lemma~\ref{lem:lwp}). The solution is called \emph{global} if $T_{\max}=\infty$. We say that \emph{\eqref{eq:system} has no nontrivial nonnegative global mild solution} if $T_{\max}<\infty$ for all nonnegative bounded data $(U_0,V_0)\not\equiv(0,0)$. Finally, we say that $(p,q)$ belongs to the \emph{global set} $\mathcal G=\mathcal G(M,N)$ if \eqref{eq:system} admits a global mild solution, bounded on $\R^{M+N}\times(0,\infty)$, for some nontrivial nonnegative bounded data.

\subsection{Main results}
We now state our results. Their proofs are given in Sections~\ref{sec:blowup} and~\ref{sec:global}. We first state the blow-up results (Theorems~\ref{thm:A}--\ref{thm:critical} and Corollary~\ref{cor:blowup}), together with their consequences for slowly decaying data and for the life span (Theorem~\ref{thm:tails}, Corollary~\ref{cor:slowdecay} and Proposition~\ref{prop:lifespan}). We then state the global existence results for data in $X$ and for localized data (Theorems~\ref{thm:C}, \ref{thm:D} and~\ref{thm:E}), and we show by means of diagonal data that localization cannot be dropped (Proposition~\ref{prop:diagonal}). Finally, we identify the critical curve and compare it with Levine's conjecture (Corollaries~\ref{cor:curve}--\ref{cor:levine}). In Section~\ref{subsec:FLUintro} we state our result on the example of Fila, Levine and Uda. The first two theorems are obtained by the test-function method with product cut-offs.

\begin{theorem}\label{thm:A}
Let $p,q>1$ and assume that $\frac{M+N}{2}\le\max\{\alpha,\beta\}$. Then \eqref{eq:system} has no nontrivial nonnegative global mild solution.
\end{theorem}

In other words, the Escobedo--Herrero blow-up region in dimension $M+N$, namely
\begin{equation}\label{eq:regA}
\frac{M+N}{2}\le\max\{\alpha,\beta\},
\end{equation}
lies outside $\mathcal G$, the critical case included. Theorem~\ref{thm:A} was stated by Levine \cite[Lemma~6]{Levine1996}, with a sketch of proof based on a comparison with a nondegenerate regularization of \eqref{eq:system} \cite[Lemma~1]{Levine1996} and on the results of \cite{EscobedoHerrero1991,FilaLevineUda1994}. The regularized system involves two different constant anisotropic diffusion matrices, and its blow-up is covered by \cite[Theorem~3.5]{Uda1995}. The proof given below is short and self-contained. The next result shows that blow-up also occurs in the region
\begin{equation}\label{eq:regB}
pq<1+\frac{2}{\min\{M,N\}}.
\end{equation}

\begin{theorem}\label{thm:B}
Let $p,q>1$ and assume that $pq<1+\frac{2}{\min\{M,N\}}$. Then \eqref{eq:system} has no nontrivial nonnegative global mild solution.
\end{theorem}

Condition \eqref{eq:regB} does not involve the larger of the two dimensions at all. For instance, with $M=1$, $N=10$ and $p=q$, condition \eqref{eq:regA} gives blow-up only for $p\le13/11$, while \eqref{eq:regB} gives it for $p<\sqrt3$. The mechanism behind \eqref{eq:regB} is a \emph{slaving} effect. In a bounded window of the $y$-variables, $U$ is trapped, while $V$ is permanently regenerated by $U^q$. Hence $V$ behaves locally like a multiple of $U^q$, and $U$ effectively solves a scalar Fujita problem in $\R^M$ with exponent $pq$ (Remark~\ref{rem:slaving}). We show in Remark~\ref{rem:BinA} that \eqref{eq:regB} is contained in \eqref{eq:regA} when $M=N$, whereas it contains exponents outside \eqref{eq:regA} as soon as $M\neq N$.

Proposition~\ref{prop:testlimit} shows that the test-function method with product cut-offs at power-law scales cannot give more than Theorems~\ref{thm:A} and~\ref{thm:B}. To go further, we use a Kaplan-type argument fed by explicit pointwise lower bounds. As a first application, we show that the critical case of \eqref{eq:regB} belongs to the blow-up range.

\begin{theorem}\label{thm:Bcrit}
Let $p,q>1$ and assume that $pq=1+\frac2M$ or $pq=1+\frac2N$. Then \eqref{eq:system} has no nontrivial nonnegative global mild solution.
\end{theorem}

The same argument, applied on the parabolic box, reaches the region
\begin{equation}\label{eq:regC}
\frac N2+\frac M{2p}<\beta\qquad\text{or}\qquad \frac M2+\frac N{2q}<\alpha .
\end{equation}

\begin{theorem}\label{thm:farfield}
Let $p,q>1$ and assume that
\begin{equation*}
\frac N2+\frac M{2p}<\beta\qquad\text{or}\qquad\frac M2+\frac N{2q}<\alpha .
\end{equation*}
Then \eqref{eq:system} has no nontrivial nonnegative global mild solution.
\end{theorem}

The region \eqref{eq:regC} strictly contains \eqref{eq:regA} (Remarks~\ref{rem:farfield}(i) and~\ref{rem:notMN}). The idea is simple. Since $U$ does not diffuse in $y$, the linear flow $\Sx(t)U_0$ never fills the parabolic box $\{|x|,|y|\lesssim\sqrt t\}$. The first nonlinear generation does fill it, because it is created by $V^p$, which is spread in $y$. Its amplitude on the box is of order $t^{1-M/2-Np/2}$, and this exceeds the Kaplan threshold $t^{-\alpha}$ exactly under the first condition in \eqref{eq:regC}.

In order to describe the boundary of \eqref{eq:regC}, we introduce the quantities
\begin{equation}\label{eq:Gamma}
\theta_U:=q-\frac{N(pq-1)}2,\qquad \theta_V:=p-\frac{M(pq-1)}2,\qquad \Gamma_1:=\theta_V+p\,\theta_U,\qquad \Gamma_2:=\theta_U+q\,\theta_V .
\end{equation}
A direct computation gives
\begin{equation*}
\Gamma_1=\frac{p(pq-1)}2\Big(2\beta-N-\frac Mp\Big),\qquad \Gamma_2=\frac{q(pq-1)}2\Big(2\alpha-M-\frac Nq\Big),
\end{equation*}
so that \eqref{eq:regC} is the set $\{\Gamma_1>0\}\cup\{\Gamma_2>0\}$. The meaning of $\theta_U$ and $\theta_V$ is explained in Appendix~\ref{sec:heur}, where these numbers govern a reduced dynamics of the partial masses. On the curves $\Gamma_1=0$ and $\Gamma_2=0$, the first nonlinear generation sits exactly at the scaling level, and the proof of Theorem~\ref{thm:farfield} no longer applies. We show that the third generation provides the missing logarithmic factor.

\begin{theorem}\label{thm:critical}
Let $p,q>1$ and assume that $\Gamma_1=0$ or $\Gamma_2=0$, that is,
\begin{equation*}
\frac N2+\frac M{2p}=\beta\qquad\text{or}\qquad\frac M2+\frac N{2q}=\alpha .
\end{equation*}
Then \eqref{eq:system} has no nontrivial nonnegative global mild solution.
\end{theorem}

The logarithm has a simple origin. When $\Gamma_1=0$, the second nonlinear generation of $V$ decays like $|x|^{-M/p}$ in the $x$-variables, up to the diffusive scale $|x|\simeq\sqrt t$. Hence the integral of $V^p$ over $\{|x|<\sqrt t\}$ grows like $\log t$, and this factor is transmitted to the third generation of $U$ on the whole parabolic box (Lemma~\ref{lem:generations}). Collecting Theorems~\ref{thm:B}, \ref{thm:Bcrit}, \ref{thm:farfield} and~\ref{thm:critical}, we obtain the following statement.

\begin{corollary}\label{cor:blowup}
Let $M,N\ge1$ and $p,q>1$. If
\begin{equation}\label{eq:conj-intro}
pq\le1+\frac2{\min\{M,N\}}\qquad\text{or}\qquad\frac N2+\frac M{2p}\le\beta\qquad\text{or}\qquad\frac M2+\frac N{2q}\le\alpha ,
\end{equation}
then every nontrivial nonnegative mild solution of \eqref{eq:system} blows up in finite time.
\end{corollary}

Equivalently, blow-up occurs whenever $pq\le1+2/\min\{M,N\}$, $\Gamma_1\ge0$ or $\Gamma_2\ge0$. Theorem~\ref{thm:E} below shows that this result is sharp. In other words, the region \eqref{eq:conj-intro} is exactly the set of exponents for which all nontrivial solutions blow up.

{The Kaplan-type argument also applies to data with slowly decaying tails, and it gives upper bounds for the life span of small solutions. For $d\ge1$ and $a\in[0,\infty]$, we define the weight $\omega^{(d)}_a$ on $\R^d$ by
\begin{equation*}
\omega^{(d)}_a(\xi):=(1+|\xi|)^{-a}\quad\text{if }a<\infty,\qquad \omega^{(d)}_\infty:=\mathbf 1_{B^d_1},
\end{equation*}
where $B^d_1$ is the unit ball of $\R^d$, and we write $(\omega^{(M)}_a\otimes\omega^{(N)}_b)(x,y):=\omega^{(M)}_a(x)\,\omega^{(N)}_b(y)$. Thus $a=\infty$ corresponds to localized data.}

\begin{theorem}\label{thm:tails}
{Let $p,q>1$, let $a,b\in[0,\infty]$ and $c_0>0$, and let $(U_0,V_0)$ be nonnegative bounded data.
\begin{enumerate}
\item[(i)] If $U_0(x,y)\ge c_0\,\omega^{(M)}_a(x)\,\omega^{(N)}_b(y)$ for almost every $(x,y)$, and
\begin{equation*}
\min\{a,M\}+\min\Big\{b,\frac Nq\Big\}<2\alpha,
\end{equation*}
then the solution of \eqref{eq:system} blows up in finite time.
\item[(ii)] If $V_0(x,y)\ge c_0\,\omega^{(M)}_a(x)\,\omega^{(N)}_b(y)$ for almost every $(x,y)$, and
\begin{equation*}
\min\{b,N\}+\min\Big\{a,\frac Mp\Big\}<2\beta,
\end{equation*}
then the solution of \eqref{eq:system} blows up in finite time.
\end{enumerate}}
\end{theorem}

{For localized data, that is, for $a=b=\infty$, these conditions are those of Theorem~\ref{thm:farfield}, and Theorem~\ref{thm:tails} contains Theorem~\ref{thm:farfield} (Remark~\ref{rem:tails}). Note that the amplitude $c_0$ plays no role. As a consequence, smallness in $L^\infty$ alone never prevents blow-up, whatever the exponents and the dimensions.}

\begin{corollary}\label{cor:slowdecay}
{Let $p,q>1$ and $0\le m<\max\{\alpha,\beta\}$. For every $\varepsilon>0$, the solution of \eqref{eq:system} with data $U_0=V_0=\varepsilon(1+|x|)^{-m}(1+|y|)^{-m}$ blows up in finite time. In particular, the conclusions of Theorems~\ref{thm:D} and~\ref{thm:E} fail if their decay exponent $m$ is replaced by any number smaller than $\max\{\alpha,\beta\}$.}
\end{corollary}

{The second result gives upper bounds for the life span of small solutions in the blow-up region. We write $T_{\max}$ for the maximal existence time of Lemma~\ref{lem:lwp}.}

\begin{proposition}\label{prop:lifespan}
{Let $p,q>1$ and $0<\varepsilon\le1$. There exists $C>0$, depending only on $M,N,p,q$, with the following properties.
\begin{enumerate}
\item[(i)] If $\Gamma_1>0$ and $V_0\ge\varepsilon\,\mathbf 1_{B^M_1\times B^N_1}$, then $T_{\max}\le C\varepsilon^{-p(pq-1)/\Gamma_1}$.
\item[(ii)] If $\Gamma_2>0$ and $U_0\ge\varepsilon\,\mathbf 1_{B^M_1\times B^N_1}$, then $T_{\max}\le C\varepsilon^{-q(pq-1)/\Gamma_2}$.
\item[(iii)] If $\Gamma_1=0$ and $V_0\ge\varepsilon\,\mathbf 1_{B^M_1\times B^N_1}$, then $T_{\max}\le\exp(C\varepsilon^{-p^2q})$. If $\Gamma_2=0$ and $U_0\ge\varepsilon\,\mathbf 1_{B^M_1\times B^N_1}$, then $T_{\max}\le\exp(C\varepsilon^{-q^2p})$.
\end{enumerate}}
\end{proposition}

{Finally, both components blow up together. More precisely, if $T_{\max}<\infty$, then $U$ and $V$ are both unbounded near $T_{\max}$ (Lemma~\ref{lem:lwp}).}

We now turn to global existence. The conditions below involve the space $X$ of Section~\ref{subsec:notation}.

\begin{theorem}\label{thm:C}
Let $p>1+\frac2N$ and $q>1+\frac2M$, and assume moreover that
\begin{equation}\label{eq:H}
N(q-1)\Big(p-\frac2M\Big)>2\ \ \text{if}\ M>\max\{N,2\},\qquad M(p-1)\Big(q-\frac2N\Big)>2\ \ \text{if}\ N>\max\{M,2\}.
\end{equation}
Define the decay rates
\begin{equation*}
(a,b):=\begin{cases}\Big(\dfrac M2,\ \min\Big\{\dfrac N2,\dfrac M2\Big(q-\dfrac2N\Big)\Big\}\Big) & \text{if }M\le N,\\[3mm]
\Big(\min\Big\{\dfrac M2,\dfrac N2\Big(p-\dfrac2M\Big)\Big\},\ \dfrac N2\Big) & \text{if }M>N.\end{cases}
\end{equation*}
There exist $\varepsilon_0>0$ and $C>0$ such that, for all nonnegative $U_0,V_0\in X$ with $\|U_0\|_X+\|V_0\|_X\le\varepsilon\le\varepsilon_0$, the mild solution of \eqref{eq:system} is global and satisfies, for almost every $t>0$,
\begin{equation*}
\|U(t)\|_\infty\le C\varepsilon\jap t^{-a},\qquad \|V(t)\|_\infty\le C\varepsilon\jap t^{-b},\qquad \|U(t)\|_X+\|V(t)\|_X\le C\varepsilon .
\end{equation*}
\end{theorem}

Condition \eqref{eq:H} is active only when $M\neq N$ and $\max\{M,N\}\ge3$. It is a mild coupling condition. For instance, when $M<N$ it holds as soon as $q\ge\frac NM+\frac2N$, in which case $b=\frac N2$ and both components decay at their linear rates. On the diagonal $p=q$ it holds automatically, so that small data give global solutions for every $p=q>1+\frac2{\min\{M,N\}}$. In general, the component living in the larger dimension is only shown to decay at the slower rate given by $a$ or $b$. For localized data, condition \eqref{eq:H} is not needed (Theorem~\ref{thm:E}). For general data in $X$, we do not know whether \eqref{eq:H} is necessary (Remark~\ref{rem:H}).

Theorem~\ref{thm:C} keeps the partial masses of both components bounded, and its proof does not use the spatial structure of the data. For localized data we can go much further, by means of explicit pointwise envelopes with power-law tails.

\begin{theorem}\label{thm:D}
Let $p,q>1$ and assume that
\begin{equation}\label{eq:nearfield}
q\big(Np-\max\{M,2\}\big)>N\qquad\text{and}\qquad p\big(Mq-\max\{N,2\}\big)>M .
\end{equation}
There exist $m>0$, $\varepsilon_0>0$ and $C>0$, depending only on $M,N,p,q$, with the following property. Let $0<\varepsilon\le\varepsilon_0$, and let $U_0,V_0$ be measurable functions such that
\begin{equation*}
0\le U_0(x,y),\,V_0(x,y)\le\varepsilon(1+|x|)^{-m}(1+|y|)^{-m}\qquad\text{for a.e. }(x,y)\in\R^{M+N}.
\end{equation*}
Then the mild solution of \eqref{eq:system} is global, and for almost every $t>0$,
\begin{equation*}
\|U(t)\|_\infty\le C\varepsilon\jap t^{-M/2},\qquad \|V(t)\|_\infty\le C\varepsilon\jap t^{-N/2} .
\end{equation*}
\end{theorem}

Since $\max\{M,2\}\ge2$, the first condition in \eqref{eq:nearfield} implies $q(Np-2)>N$, which is the inequality $\theta_U<0$, and the second one implies $\theta_V<0$. When $\max\{M,N\}\le2$, condition \eqref{eq:nearfield} is \emph{equivalent} to $\theta_U<0$ and $\theta_V<0$. These two inequalities have a transparent meaning. The first nonlinear generation of $U$ has a tail of order $|y|^{2-Np}$ in the $y$-variables, and $\theta_U<0$ means precisely that $U^q$ is integrable in $y$ along this tail. When $\max\{M,N\}\ge3$, condition \eqref{eq:nearfield} is stronger. The additional restriction comes from the near field, that is, from the region close to the $x$-support of $V$ (respectively the $y$-support of $U$), see Remark~\ref{rem:D}.

Neither restriction is necessary. The envelopes of Theorem~\ref{thm:D} consist of a single term for each component. They keep the partial masses $\int U\dd x$ and $\int V\dd y$ bounded, and both nonlinearities integrable along the tails. If we allow a far-field and a near-field term for each component, and partial masses that may grow in time, we obtain global existence in the whole complement of the blow-up region of Corollary~\ref{cor:blowup}.

\begin{theorem}\label{thm:E}
Let $p,q>1$ and assume that none of the conditions in \eqref{eq:conj-intro} holds, that is,
\begin{equation}\label{eq:globalregion}
pq>1+\frac2{\min\{M,N\}},\qquad \frac N2+\frac M{2p}>\beta\qquad\text{and}\qquad\frac M2+\frac N{2q}>\alpha .
\end{equation}
There exist $m>0$, $\varrho>0$, $\varepsilon_0>0$ and $C>0$, depending only on $M,N,p,q$, with the following property. Let $0<\varepsilon\le\varepsilon_0$, and let $U_0,V_0$ be measurable functions such that
\begin{equation*}
0\le U_0(x,y),\,V_0(x,y)\le\varepsilon(1+|x|)^{-m}(1+|y|)^{-m}\qquad\text{for a.e. }(x,y)\in\R^{M+N}.
\end{equation*}
Then the mild solution of \eqref{eq:system} is global, and for almost every $t>0$,
\begin{equation*}
\|U(t)\|_\infty+\|V(t)\|_\infty\le C\varepsilon\jap t^{-\varrho} .
\end{equation*}
\end{theorem}

In the notation \eqref{eq:Gamma}, condition \eqref{eq:globalregion} reads $pq>1+2/\min\{M,N\}$, $\Gamma_1<0$ and $\Gamma_2<0$. The proof gives more than the statement, namely the pointwise bounds $U\le C\varepsilon\,\Phi_U$ and $V\le C\varepsilon\,\Phi_V$ with the explicit envelopes \eqref{eq:envelopes}. Each envelope is the sum of two terms. The \emph{far-field term} is spread at the diffusive scale in the diffusion variable of the component, and it carries a fixed power-law tail in the other variable. The \emph{near-field term} is created by the source during the most recent times, and it is of Newtonian type when the diffusion variable has dimension at least three. Three features distinguish Theorem~\ref{thm:E} from Theorem~\ref{thm:D}. First, the tail of one component, say of $U$ in $y$, may be so heavy that $U^q$ is not integrable in $y$ along it. This happens when $\theta_U\ge0$. The tail must then be cut off at the diffusive scale $|y|\simeq\sqrt t$, the component $V$ inherits a tail in $x$, and the scheme closes precisely because $\Gamma_1<0$. Secondly, the partial masses need not remain bounded. For instance, when $N=1$ and $p<2$, the partial mass $\int U\dd x$ of every nontrivial {global} solution grows at least like $t^{1-p/2}$. {Hence the solutions of Theorem~\ref{thm:E} with such exponents are global and bounded, but they are unbounded in $X$.} Thirdly, in dimensions at least three, the near-field terms may dominate, and the decay rates may differ from the linear ones. For instance, when $\theta_V<0$ and $2<Np<M$, the norm $\|U(t)\|_\infty$ of the solutions of Theorem~\ref{thm:E} is bounded from above and from below by multiples of $t^{-Np/2}$, which is slower than the linear rate $t^{-M/2}$. These points are discussed in Remark~\ref{rem:E}, in Appendix~\ref{app:proofs}.

In Theorems~\ref{thm:D} and~\ref{thm:E}, the data are localized. This restriction cannot be removed. Indeed, the next result shows that, at least when $M=N$, smallness in the space $X$ does not prevent blow-up above the critical curve.

\begin{proposition}\label{prop:diagonal}
Let $M=N=n$, and assume that $\frac n2\le\max\{\alpha,\beta\}$. Let $0\le g\in C_c(\R^n)$ with $g\not\equiv0$, and for $\varepsilon>0$ set $U_0^\varepsilon(x,y)=V_0^\varepsilon(x,y):=\varepsilon g(x-y)$. Then $U_0^\varepsilon,V_0^\varepsilon\in X$ with $\|U_0^\varepsilon\|_X+\|V_0^\varepsilon\|_X=2\varepsilon(\|g\|_\infty+2\|g\|_{L^1})$, and the solution of \eqref{eq:system} with data $(U_0^\varepsilon,V_0^\varepsilon)$ blows up in finite time for every $\varepsilon>0$.
\end{proposition}

Combining the previous results with a comparison argument (Proposition~\ref{prop:monotone}), we obtain the existence of a critical curve.

\begin{corollary}[Existence of a critical curve]\label{cor:curve}
Fix $M,N\ge1$, and let $\mathcal G\subset(1,\infty)^2$ be the set of exponents $(p,q)$ for which \eqref{eq:system} has a global mild solution, bounded on $\R^{M+N}\times(0,\infty)$, with nontrivial nonnegative bounded data. Then the following hold.
\begin{enumerate}
\item[(i)] $\mathcal G$ is upward closed: if $(p,q)\in\mathcal G$, $\tilde p\ge p$ and $\tilde q\ge q$, then $(\tilde p,\tilde q)\in\mathcal G$.
\item[(ii)] $\mathcal G$ contains every $(p,q)$ satisfying the hypotheses of Theorem~\ref{thm:C}, of Theorem~\ref{thm:D} or of Theorem~\ref{thm:E}. In particular $\mathcal G\neq\emptyset$.
\item[(iii)] $\mathcal G$ is disjoint from the blow-up region of Corollary~\ref{cor:blowup}, which contains the regions \eqref{eq:regA} and \eqref{eq:regB}.
\end{enumerate}
Consequently, the function $q_*(p):=\inf\{q>1:(p,q)\in\mathcal G\}$ (with $\inf\emptyset=+\infty$) is nonincreasing. It is finite for every $p>1+2/N$, and
\begin{equation}\label{eq:sandwich}
\{(p,q):\ q>q_*(p)\}\subset\mathcal G\subset\{(p,q):\ q\ge q_*(p)\}.
\end{equation}
In other words, up to its boundary, $\mathcal G$ is the region lying above the graph of $q_*$, and this graph is the critical curve of \eqref{eq:system}.
\end{corollary}

In particular, \eqref{eq:system} exhibits a Fujita-type threshold, which answers the question of Levine mentioned above, and this threshold is not a function of $M+N$ alone (Remark~\ref{rem:notMN}). Thanks to Theorem~\ref{thm:E}, the critical curve can be identified explicitly.

\begin{corollary}[The Fujita critical curve]\label{cor:sharp}
Let $M,N\ge1$ and $p,q>1$.
\begin{enumerate}
\item[(i)] If one of the conditions \eqref{eq:conj-intro} holds, then every nontrivial nonnegative mild solution of \eqref{eq:system} blows up in finite time.
\item[(ii)] If none of them holds, then small localized data, in the sense of Theorem~\ref{thm:E}, give global solutions that are bounded on $\R^{M+N}\times(0,\infty)$ and decay uniformly as $t\to\infty$.
\end{enumerate}
Consequently, $\mathcal G(M,N)$ is the set of all $(p,q)\in(1,\infty)^2$ satisfying \eqref{eq:globalregion}. Moreover, $\mathcal G(M,N)=\{(p,q)\in(1,\infty)^2:\ q>q_*(p)\}$, where the critical curve of Corollary~\ref{cor:curve} is given by
\begin{equation}\label{eq:qstar}
q_*(p)=\max\big\{1,\ \mathfrak q_0(p),\ \mathfrak q_1(p),\ \mathfrak q_2(p)\big\},
\end{equation}
with
\begin{equation*}
\mathfrak q_0(p):=\frac1p\Big(1+\frac2{\min\{M,N\}}\Big),\qquad \mathfrak q_1(p):=\frac{M+(N+2)p}{p\,(M+Np-2)},
\end{equation*}
\begin{equation*}
\mathfrak q_2(p):=\frac{2p+2+M-Np+\sqrt{(2p+2+M-Np)^2+4MNp}}{2Mp} .
\end{equation*}
In particular, {$q_*$ is finite, continuous and nonincreasing on $(1,\infty)$}, $\mathcal G(M,N)$ is open, and every point of the critical curve $\{q=q_*(p)>1\}$ belongs to the blow-up range.
\end{corollary}

The three functions $\mathfrak q_0,\mathfrak q_1,\mathfrak q_2$ correspond to the three conditions in \eqref{eq:conj-intro}, that is, to the slaving mechanism and to the two far-field mechanisms. Thus \eqref{eq:system} has a Fujita critical curve in the strongest sense, and the critical case belongs to the blow-up range, as for the scalar equation and for the Escobedo--Herrero system. Figure~\ref{fig:regions}, in Appendix~\ref{sec:heur}, shows the critical curve and the regions covered by the different theorems for $(M,N)=(1,1)$ and $(M,N)=(1,4)$. On the diagonal, the statement takes a particularly simple form.

\begin{corollary}\label{cor:diag}
Let $M=N=n\ge1$ and $p=q$, and put $p_c(n):=(1+\sqrt{1+n^2})/n$, so that $p_c(1)=1+\sqrt2$ and $p_c(2)=(1+\sqrt5)/2$. If $p\le p_c(n)$, every nontrivial nonnegative solution of \eqref{eq:system} blows up in finite time. If $p>p_c(n)$, small localized data, in the sense of Theorem~\ref{thm:E}, give global bounded solutions. Moreover, $(p_c(n),p_c(n))\notin\mathcal G$ and $q_*(p_c(n))=p_c(n)$.
\end{corollary}

In other words, for $M=N=n$ the critical curve crosses the diagonal at the point $(p_c,p_c)$, and this point belongs to the blow-up range. For every $n\ge1$, the critical exponent $p_c(n)$ lies strictly between $1+1/n$ and $1+2/n$, which are the Fujita exponents of $\R^{2n}$ and of $\R^n$. For $n=1$ and $n=2$ it equals $1+\sqrt2$ and $(1+\sqrt5)/2$, respectively (see also Figure~\ref{fig:sym}). Theorems~\ref{thm:C} and~\ref{thm:E} also show that the blow-up part of Levine's conjecture \eqref{eq:levineconj} fails in all dimensions.

\begin{corollary}\label{cor:levine}
\begin{enumerate}
\item[(i)] Let $1\le M<N$, and put $p_\flat:=1+\frac{2N}{MN+2N-2M}$, so that $1+\frac2N\le p_\flat<1+\frac2M$. For every $p\in(p_\flat,1+\frac2M)$ and every $q$ with
\begin{equation*}
1+\frac2M<q<\frac{2p+2+M}{Mp},
\end{equation*}
we have $\alpha>\frac M2$, while small data in $X$ give global solutions of \eqref{eq:system}, bounded on $\R^{M+N}\times(0,\infty)$. In particular $(p,q)\in\mathcal G(M,N)$. If $M>N$, the same conclusion holds with the roles of $(M,p)$ and $(N,q)$ exchanged, and $\beta>\frac N2$ in place of $\alpha>\frac M2$.
\item[(ii)] Let $M=N=n\ge1$. Then $p_c(n)<1+\frac2n$, and for every $p=q\in(p_c(n),1+\frac2n]$ we have $\alpha=\beta\ge\frac n2$, while small localized data, in the sense of Theorem~\ref{thm:E}, give global bounded solutions of \eqref{eq:system}.
\end{enumerate}
Hence the blow-up part of \eqref{eq:levineconj} fails for every pair $(M,N)$.
\end{corollary}

A comparison of \eqref{eq:levineconj} with all our results is given in Appendix~\ref{app:levine}. In short, every blow-up region proved here lies inside the blow-up region predicted by \eqref{eq:levineconj}. However, the latter is too large for all $(M,N)$, and the counterexamples contain a nonempty open set of exponents. On the other hand, by Theorem~\ref{thm:E}, the global part of \eqref{eq:levineconj} is correct for small localized data. When $M=N$, Levine's threshold is attained by data that are small in $X$ but not localized (Proposition~\ref{prop:diagonal}). Together with Corollary~\ref{cor:levine}(ii), this shows that, for $M=N$, the threshold for small data in $X$ is strictly different from the threshold for small localized data.

\subsection{A partially degenerate example of Fila, Levine and Uda}\label{subsec:FLUintro}
The methods of this paper also apply when the two diffusion subspaces are nested. We illustrate this on the example of Fila, Levine and Uda recalled above, namely
\begin{equation}\label{eq:FLU}
\begin{cases}
u_t=\partial_x^2u+v^p,\\
v_t=\partial_x^2v+\partial_y^2v+u^q,\\
u(x,y,0)=u_0(x,y),\quad v(x,y,0)=v_0(x,y),
\end{cases}
\qquad (x,y)\in\R^2,\ t>0,
\end{equation}
with $p,q>1$ and nonnegative bounded data. The component $u$ diffuses only in $x$, while $v$ diffuses in both variables. In \cite[p.~812]{FilaLevineUda1994} it is shown that all nonnegative solutions blow up when $\max\{\alpha,\beta\}\ge1$, and that global nontrivial solutions exist when $\max\{\alpha,\beta\}<\frac12$. The next theorem closes the gap between these two conditions.

\begin{theorem}\label{thm:FLU}
Let $p,q>1$, and let $\alpha,\beta$ be defined by \eqref{eq:alphabeta}.
\begin{enumerate}
\item[(i)] If $\beta\ge1$ or $\alpha\ge\frac{q+1}{2q}$, then every nontrivial nonnegative mild solution of \eqref{eq:FLU} blows up in finite time.
\item[(ii)] If $\beta<1$ and $\alpha<\frac{q+1}{2q}$, there exist $m>0$, $\varrho>0$, $\varepsilon_0>0$ and $C>0$, depending only on $p$ and $q$, with the following property. Let $0<\varepsilon\le\varepsilon_0$, and let $u_0,v_0$ be measurable functions such that $0\le u_0(x,y),v_0(x,y)\le\varepsilon(1+|x|)^{-m}(1+|y|)^{-m}$ for almost every $(x,y)\in\R^2$. Then the mild solution of \eqref{eq:FLU} is global, and $\|u(t)\|_\infty+\|v(t)\|_\infty\le C\varepsilon\jap t^{-\varrho}$ for almost every $t>0$.
\end{enumerate}
\end{theorem}

Since $q\alpha=\beta+1$, the condition $\alpha\ge\frac{q+1}{2q}$ is equivalent to $\beta\ge\frac{q-1}2$, and also to $p\le\frac{3q+1}{q(q-1)}$. The condition $\beta\ge1$ is equivalent to $p\le1+\frac2q$. Hence every nontrivial nonnegative solution of \eqref{eq:FLU} blows up in finite time if and only if
\begin{equation*}
p\le p_{\mathrm{FLU}}(q):=\max\Big\{1+\frac2q,\ \frac{3q+1}{q(q-1)}\Big\},
\end{equation*}
and the critical curve $\{p=p_{\mathrm{FLU}}(q)\}$ belongs to the blow-up range. The first expression is the larger one exactly when $q\ge3$. The condition $\beta\ge1$ is the Escobedo--Herrero condition in $\R^2$, the space in which $v$ diffuses. The condition $\alpha\ge\frac{q+1}{2q}$, that is, $\frac12+\frac1{2q}\le\alpha$, is the second condition of Theorem~\ref{thm:farfield} with $M=N=1$. It comes from the first nonlinear generation of $v$, which is created by the core of $u$, and this core never spreads in $y$. Since $\frac{q+1}{2q}<1$, Theorem~\ref{thm:FLU}(i) contains the blow-up result of \cite[p.~812]{FilaLevineUda1994}. For instance, $(p,q)=(3,2)$ gives $\max\{\alpha,\beta\}=\frac45<1$, but $\alpha\ge\frac34$, so that all nontrivial solutions blow up. Levine's conjecture also fails for \eqref{eq:FLU}.

\begin{corollary}\label{cor:FLUlevine}
For \eqref{eq:FLU}, Levine's conjecture, with $N_1=1$, $N_2=2$ and $k=1$, predicts that all nontrivial solutions blow up if and only if $\alpha\ge\frac12$ or $\beta\ge1$. The set of exponents with $\beta<1$ and $\frac12\le\alpha<\frac{q+1}{2q}$ contains $(6,\frac52)$ and a neighborhood of $(5,\frac52)$. For these exponents, small localized data give global solutions of \eqref{eq:FLU}. Hence the blow-up part of Levine's conjecture fails for \eqref{eq:FLU} as well. On the other hand, small localized data give global solutions whenever $\alpha<\frac12$ and $\beta<1$.
\end{corollary}

\begin{proof}
For $(p,q)=(6,\frac52)$ we have $pq-1=14$, $\alpha=\frac12$, $\beta=\frac14$ and $\frac{q+1}{2q}=\frac7{10}$. For $(p,q)=(5,\frac52)$ we have $\alpha=\frac{12}{23}\in(\frac12,\frac7{10})$ and $\beta=\frac7{23}<1$, and these strict inequalities persist in a neighborhood of $(5,\frac52)$. Theorem~\ref{thm:FLU}(ii) gives global solutions for these exponents. Finally, if $\alpha<\frac12$ and $\beta<1$, then $\alpha<\frac{q+1}{2q}$, and Theorem~\ref{thm:FLU}(ii) applies.
\end{proof}

\subsection{Organization of the paper}
Section~\ref{sec:prelim} collects the properties of the partial heat semigroups, local well-posedness, the weak formulation, a positivity lemma and two Kaplan-type lemmas. Section~\ref{sec:blowup} contains the proofs of the main blow-up results. It treats the test-function method and its limitation, and the Kaplan-type results that go beyond it, including the critical curves $\Gamma_1=0$ and $\Gamma_2=0$. The geometry behind these results is illustrated in Figure~\ref{fig:geometry}. Section~\ref{sec:global} proves global existence for localized data, discusses diagonal data, and establishes the critical curve together with its explicit form. Section~\ref{sec:FLU} treats the example of Fila, Levine and Uda, and Section~\ref{sec:open} lists some open problems. Appendix~\ref{app:proofs} contains the proofs of the complementary results, namely Theorems~\ref{thm:C}, \ref{thm:D} and~\ref{thm:tails}, Corollary~\ref{cor:slowdecay} and Proposition~\ref{prop:lifespan}. Appendix~\ref{sec:heur} is heuristic. It explains the origin of the critical curve and of the envelopes, and none of the proofs relies on it. It illustrates the critical curve in two examples (Figure~\ref{fig:regions}) and on the diagonal $p=q$ (Figure~\ref{fig:sym}), and it ends with a summary of the status of the problem. Appendix~\ref{app:levine} compares our results with Levine's conjecture in detail.

\section{Preliminaries}\label{sec:prelim}

This section collects the tools used in Sections~\ref{sec:blowup} and~\ref{sec:global}. We first establish the basic estimates for the partial heat semigroups in the space $X$ (Lemma~\ref{lem:semigroup}) and the local well-posedness of mild solutions (Lemma~\ref{lem:lwp}). We then derive a weak formulation (Lemmas~\ref{lem:weak} and~\ref{lem:trivial}) and estimates for product test functions (Lemmas~\ref{lem:cutoff} and~\ref{lem:key}), which are the ingredients of the test-function method. Finally, we prove a positivity lemma and two Kaplan-type lemmas (Lemmas~\ref{lem:positivity}, \ref{lem:ode} and~\ref{lem:average}), on which the sharper blow-up arguments rely.

\subsection{Partial heat semigroups and the space \texorpdfstring{$X$}{X}}
We record the elementary properties of $\Sx$, $\Sy$ and of the partial masses. The main point is Lemma~\ref{lem:semigroup}. Each partial semigroup does not increase either partial mass, and it decays in $L^\infty$ at the rate dictated by the partial mass along its own diffusion variable.

We write $B^d_r(\xi_0)$ for the open ball of radius $r$ centered at $\xi_0$ in $\R^d$, and $B^d_r:=B^d_r(0)$. The partial heat semigroups $\Sx$ and $\Sy$ defined in Section~\ref{subsec:notation} commute and preserve nonnegativity. They are also symmetric, in the sense that $\int(\Sx(t)f)g\dd z=\int f(\Sx(t)g)\dd z$ for $f\in L^\infty$ and $g\in L^1$, and the same holds for $\Sy$.

Clearly $\|\cdot\|_X$ is a norm. The space $X$ is also complete. Indeed, if $(f_k)$ is Cauchy in $X$, it converges in $L^\infty$, and hence almost everywhere, to some $f$. By Fubini's theorem, for almost every $y$ the convergence also holds for almost every $x$, and Fatou's lemma applied on the fibers gives $\Mx(f-f_k)\le\liminf_{j}\Mx(f_j-f_k)$. The same argument applies to $\My$.

The two partial masses play different roles. By Lemma~\ref{lem:semigroup} below, $\Mx$ controls the decay of $\Sx$, which smooths in $x$, while $\My$ controls the decay of $\Sy$, which smooths in $y$. Since the nonlinearity $V^p$ is propagated by $\Sx$ and $U^q$ by $\Sy$, both partial masses of both components are needed. We point out that $X$ and $L^1\cap L^\infty(\R^{M+N})$ are not comparable. On the one hand, when $M=N$, the function $f(x,y)=g(x-y)$ with $0\le g\in L^1\cap L^\infty(\R^M)$, $g\not\equiv0$, satisfies $\Mx(f)=\My(f)=\|g\|_{L^1}$, but its total mass is infinite. On the other hand, for $M=N=1$ the function $f=\sum_{k\ge1}\mathbf 1_{[0,k]\times[k,k+k^{-3}]}$ is bounded and integrable on $\R^2$, but $\Mx(f)=\infty$. The first example is the basis of Proposition~\ref{prop:diagonal}.

\begin{lemma}\label{lem:semigroup}
For $f\in X$ and $t>0$ we have
\begin{equation*}
\|\Sx(t)f\|_\infty\le\|f\|_\infty,\quad \Mx(\Sx(t)f)\le\Mx(f),\quad \My(\Sx(t)f)\le\My(f),
\end{equation*}
and the same three inequalities hold with $\Sy$ in place of $\Sx$. Moreover,
\begin{equation*}
\|\Sx(t)f\|_\infty\le(4\pi t)^{-M/2}\Mx(f),\qquad \|\Sy(t)f\|_\infty\le(4\pi t)^{-N/2}\My(f).
\end{equation*}
\end{lemma}

\begin{proof}
The $L^\infty$ bounds follow from $\int G^{(M)}_t=1$. For fixed $y$, Tonelli's theorem gives
\begin{equation*}
\int|\Sx(t)f(x,y)|\dd x\le\iint G^{(M)}_t(x-x')|f(x',y)|\dd x'\dd x=\int|f(x',y)|\dd x',
\end{equation*}
and we deduce that $\Mx(\Sx(t)f)\le\Mx(f)$. For fixed $x$, we obtain in the same way
\begin{equation*}
\int|\Sx(t)f(x,y)|\dd y\le\int G^{(M)}_t(x-x')\Big(\int|f(x',y)|\dd y\Big)\dd x'\le\My(f),
\end{equation*}
whence $\My(\Sx(t)f)\le\My(f)$. The statements for $\Sy$ are symmetric. Finally, for almost every $y$ we have $|\Sx(t)f(x,y)|\le\|G^{(M)}_t\|_\infty\int|f(x',y)|\dd x'\le(4\pi t)^{-M/2}\Mx(f)$, and the bound for $\Sy$ is obtained similarly.
\end{proof}

\emph{A convention on time-dependent partial masses.} For a measurable function $f$ defined on $\R^{M+N}\times(0,T)$, Tonelli's theorem shows that the function $(y,t)\mapsto\int|f(x,y,t)|\dd x$ is measurable on $\R^N\times(0,T)$. We write $\operatorname*{ess\,sup}_{0<t<T}\Mx(f(t))$ for its essential supremum over $\R^N\times(0,T)$, and we define $\operatorname*{ess\,sup}_{0<t<T}\My(f(t))$ in the same way. Essential suprema over $t$ of sums of such quantities are understood as the sums of the corresponding essential suprema. This convention avoids any discussion of the measurability of $t\mapsto\Mx(f(t))$. With it, Lemma~\ref{lem:semigroup} and Tonelli's theorem give, for every measurable $h\ge0$ on $\R^{M+N}\times(0,T)$ and every $0<t<T$,
\begin{equation}\label{eq:massduhamel}
\int\Big(\int_0^t\Sx(t-s)h(s)\dd s\Big)(x,y)\dd x=\int_0^t\!\!\int h(x,y,s)\dd x\dd s\le t\operatorname*{ess\,sup}_{0<s<t}\Mx(h(s))
\end{equation}
for almost every $y$, together with the analogous bounds for $\My$ and for $\Sy$. More generally, if $\int h(x,y,s)\dd x\le k(s)$ for almost every $(y,s)$, with $k\ge0$ measurable, then the left-hand side of \eqref{eq:massduhamel} is at most $\int_0^tk(s)\dd s$ for almost every $y$. All the estimates of partial masses of Duhamel terms below are obtained in this way.

\subsection{Local well-posedness}
We show that \eqref{eq:system} is locally well posed for mild solutions with bounded data, with a blow-up alternative in $L^\infty$, and that the partial masses remain finite as long as the solution exists. We also show that both components become unbounded at a finite maximal time. The proof follows the classical contraction argument, with the partial semigroups in place of the heat semigroup.

The right-hand sides of \eqref{eq:duhamel} are defined for every $t$, and they depend only on the values of $(U,V)$ at almost every time. Hence, after modifying $(U,V)$ on a null set of times, we may and do assume that \eqref{eq:duhamel} holds for \emph{every} $t\in(0,T)$. The modified pair is still bounded on $\R^{M+N}\times(0,T')$ for every $T'<T$. Indeed, if $K$ bounds $(U,V)$ there, the right-hand sides of \eqref{eq:duhamel} are bounded by $\|U_0\|_\infty+T'K^p$ and $\|V_0\|_\infty+T'K^q$. Using $\Sx(t)\Sx(t_0-s)=\Sx(t+t_0-s)$ and Tonelli's theorem, we then obtain the semigroup identity
\begin{equation}\label{eq:restart}
U(t_0+t)=\Sx(t)U(t_0)+\int_0^t\Sx(t-s)V(t_0+s)^p\dd s,\qquad 0<t_0<t_0+t<T,
\end{equation}
and the analogous identity for $V$. In other words, $(U(t_0+\cdot),V(t_0+\cdot))$ is a mild solution with data $(U(t_0),V(t_0))$. Conversely, gluing a mild solution on $(0,t_0]$ to a mild solution starting from $(U(t_0),V(t_0))$ produces a mild solution on the union of the two intervals.

\begin{lemma}\label{lem:lwp}
Let $U_0,V_0\in L^\infty(\R^{M+N})$ be nonnegative. There exist $T_{\max}\in(0,\infty]$ and a unique nonnegative mild solution of \eqref{eq:system} on $(0,T_{\max})$. If $T_{\max}<\infty$, then
\begin{equation*}
\|U\|_{L^\infty(\R^{M+N}\times(0,t))}+\|V\|_{L^\infty(\R^{M+N}\times(0,t))}\longrightarrow\infty\qquad\text{as }t\uparrow T_{\max}.
\end{equation*}
{In this case, both components are unbounded, that is,
\begin{equation*}
\|U\|_{L^\infty(\R^{M+N}\times(0,t))}\to\infty\qquad\text{and}\qquad\|V\|_{L^\infty(\R^{M+N}\times(0,t))}\to\infty\qquad\text{as }t\uparrow T_{\max}.
\end{equation*}} If in addition $U_0,V_0\in X$, then $\operatorname*{ess\,sup}_{0<s<t}(\|U(s)\|_X+\|V(s)\|_X)<\infty$ for every $t<T_{\max}$.
\end{lemma}

\begin{proof}
The argument is the classical contraction argument of \cite{EscobedoHerrero1991}, which was adapted to uniformly elliptic operators in \cite[Theorem~2.1]{Uda1995} (see also \cite[p.~193]{Levine1996} and \cite[Chapter~III]{QuittnerSouplet2019}). We give the details, since only the partial semigroups are available here.

\emph{Local existence.} Let $A\ge\|U_0\|_\infty+\|V_0\|_\infty$, put $\rho:=A+1$, and choose $\tau=\tau(A)>0$ such that $\tau(\rho^p+\rho^q)\le1$ and $\tau(p\rho^{p-1}+q\rho^{q-1})\le\frac12$. Let $B$ be the set of pairs of nonnegative measurable functions on $Q_\tau:=\R^{M+N}\times(0,\tau)$ with $\|U\|_{L^\infty(Q_\tau)}+\|V\|_{L^\infty(Q_\tau)}\le\rho$, endowed with the distance $d$ induced by this norm. Then $B$ is complete. Let $\Gamma(U,V)$ denote the pair of right-hand sides of \eqref{eq:duhamel}. Since $\Sx$ and $\Sy$ preserve nonnegativity and do not increase the $L^\infty$ norm, we have $\|\Gamma(U,V)\|\le A+\tau(\rho^p+\rho^q)\le\rho$, so that $\Gamma$ maps $B$ into itself. We also use the bound $|a^p-b^p|\le p\rho^{p-1}|a-b|$ for $a,b\in[0,\rho]$, and similarly for $q$. It follows that
\begin{equation*}
d(\Gamma(U,V),\Gamma(\tilde U,\tilde V))\le\tau(p\rho^{p-1}+q\rho^{q-1})\,d((U,V),(\tilde U,\tilde V))\le\tfrac12\, d((U,V),(\tilde U,\tilde V)).
\end{equation*}
By the contraction mapping principle, $\Gamma$ has a fixed point in $B$, which is a nonnegative mild solution on $(0,\tau)$.

\emph{Partial masses.} Assume now that $U_0,V_0\in X$, and set $A_X:=\Mx(U_0)+\My(U_0)+\Mx(V_0)+\My(V_0)$. The fixed point is the limit in $B$ of the iterates $(U_k,V_k):=\Gamma^k(0,0)$. We have $\Mx(V^p)\le\|V\|_\infty^{p-1}\Mx(V)$ and $\My(V^p)\le\|V\|_\infty^{p-1}\My(V)$, and similarly for $U^q$. Hence Lemma~\ref{lem:semigroup} and \eqref{eq:massduhamel} show that
\begin{equation*}
Y_k:=\operatorname*{ess\,sup}_{0<t<\tau}\big(\Mx(U_k(t))+\My(U_k(t))+\Mx(V_k(t))+\My(V_k(t))\big)
\end{equation*}
satisfies $Y_{k+1}\le A_X+\tau(\rho^{p-1}+\rho^{q-1})Y_k\le A_X+\frac12Y_k$, where we used $\tau(\rho^{p-1}+\rho^{q-1})\le\tau(p\rho^{p-1}+q\rho^{q-1})\le\frac12$. We infer that $Y_k\le2A_X$ for all $k$. As $U_k\to U$ and $V_k\to V$ almost everywhere, Fatou's lemma gives the same bound $2A_X$ for the partial masses of the fixed point.

\emph{Uniqueness.} Let $(U,V)$ and $(\tilde U,\tilde V)$ be two mild solutions on $(0,T)$ with the same data, fix $T'<T$, and let $K$ bound both pairs on $\R^{M+N}\times(0,T')$. The function $e(s):=\|U(s)-\tilde U(s)\|_\infty+\|V(s)-\tilde V(s)\|_\infty$ is bounded on $(0,T')$. It is also measurable, since $\|f\|_\infty=\lim_{k\to\infty}\|f\mathbf 1_{B_k}\|_{L^k}$ for bounded $f$, and each $s\mapsto\|f(s)\mathbf 1_{B_k}\|_{L^k}$ is measurable by Tonelli's theorem. Using \eqref{eq:duhamel} and the Lipschitz bound above with $K$ in place of $\rho$, we obtain $e(t)\le L\int_0^te(s)\dd s$ for almost every $t\in(0,T')$, where $L:=pK^{p-1}+qK^{q-1}$. We apply Gronwall's lemma to the absolutely continuous function $E(t)=\int_0^te(s)\dd s$, which satisfies $E'\le LE$ almost everywhere and $E(0)=0$, and we get $E\equiv0$. We conclude that $e=0$ almost everywhere on $(0,T')$, and the two solutions coincide.

\emph{Continuation.} Let $T_{\max}$ be the supremum of all $T$ for which a mild solution exists on $(0,T)$. By uniqueness, these solutions are restrictions of a single one. Suppose that $T_{\max}<\infty$ and that $\|U(t)\|_\infty+\|V(t)\|_\infty\le K$ for almost every $t<T_{\max}$. We choose $t_0\in(T_{\max}-\tau(K)/2,T_{\max})$ with $\|U(t_0)\|_\infty+\|V(t_0)\|_\infty\le K$, we solve from $(U(t_0),V(t_0))$ on $(0,\tau(K))$ by the first step, and we glue as explained after \eqref{eq:restart}. This produces a mild solution on $(0,t_0+\tau(K))$ with $t_0+\tau(K)>T_{\max}$, a contradiction. {Assume now that $T_{\max}<\infty$ and that $V\le K$ almost everywhere in $\R^{M+N}\times(0,T_{\max})$. The first formula in \eqref{eq:duhamel} gives $U(t)\le\|U_0\|_\infty+T_{\max}K^p$ for every $t<T_{\max}$, so that $U$ is bounded as well, and this contradicts what we have just proved. Hence $V$ is unbounded near $T_{\max}$. In the same way, the second formula in \eqref{eq:duhamel} shows that $U$ is unbounded near $T_{\max}$.} Finally, let $U_0,V_0\in X$ and $t<T_{\max}$. Let $K\ge\|U_0\|_\infty+\|V_0\|_\infty$ be such that $\|U(s)\|_\infty+\|V(s)\|_\infty\le K$ for almost every $s\in(0,t)$, put $\tau:=\tau(K)$ and $I_j:=[j\tau/2,(j+1)\tau/2)$ for $j\ge0$, and let $J$ be the smallest integer with $(J+1)\tau/2\ge t$. We denote by $Y(s)$ the sum of the four partial masses of $(U(s),V(s))$, understood in the sense of the convention of Section~\ref{sec:prelim}. By uniqueness, the solution on $(0,\tau)$ is the fixed point of the first step, and the second step, applied with $A=K$, gives $Y\le2A_X$ at almost every time of $(0,\tau)\supset I_0\cup I_1$. Assume that $Y\le2^jA_X$ at almost every time of $I_j$, for some $j\ge1$. We choose $t_j\in I_j$ such that $\|U(t_j)\|_\infty+\|V(t_j)\|_\infty\le K$ and $Y(t_j)\le2^jA_X$. By \eqref{eq:restart} and uniqueness, $(U(t_j+\cdot),V(t_j+\cdot))$ is the fixed point of the first step with data $(U(t_j),V(t_j))$. The second step then gives $Y\le2^{j+1}A_X$ at almost every time of $(t_j,t_j+\tau)$, which contains $I_{j+1}$ because $t_j+\tau\ge(j+2)\tau/2$. By induction, $Y\le2^{J+1}A_X$ at almost every time of $(0,t)$.
\end{proof}

From now on, all solutions are nonnegative. Note that a global mild solution is bounded on $\R^{M+N}\times(0,T)$ for every finite $T$, but not necessarily on $\R^{M+N}\times(0,\infty)$.

\subsection{Weak formulation}
Global mild solutions satisfy a weak formulation of \eqref{eq:system} against smooth test functions with compact support. This formulation is the starting point of the test-function method. We also show that a global solution with nontrivial data cannot have a component that vanishes identically.

\begin{lemma}\label{lem:weak}
Let $(U,V)$ be a global mild solution and let $\varphi\in C^\infty_c(\R^{M+N}\times[0,\infty))$. Then
\begin{align}
\iint V^p\varphi\dd z\dd t+\int U_0\varphi(\cdot,0)\dd z&=-\iint U\,(\partial_t\varphi+\Delta_x\varphi)\dd z\dd t,\label{eq:weakU}\\
\iint U^q\varphi\dd z\dd t+\int V_0\varphi(\cdot,0)\dd z&=-\iint V\,(\partial_t\varphi+\Delta_y\varphi)\dd z\dd t,\label{eq:weakV}
\end{align}
where the double integrals are taken over $\R^{M+N}\times(0,\infty)$.
\end{lemma}

\begin{proof}
Choose $T$ such that $\varphi(\cdot,t)=0$ for $t\ge T$, and write $\Phi:=\partial_t\varphi+\Delta_x\varphi$. For $g\in C^\infty_c(\R^{M+N})$, the map $\tau\mapsto\Sx(\tau)g$ is continuously differentiable with values in $L^1(\R^{M+N})$, and its derivative is $\Sx(\tau)\Delta_xg$. Since $\varphi$ is smooth with compact support, we infer that, for fixed $s\ge0$, the map $t\mapsto\Sx(t-s)\varphi(t)$ is differentiable on $[s,T]$ with values in $L^1$, with derivative $\Sx(t-s)\Phi(t)$. We now insert the first formula of \eqref{eq:duhamel} into $\int_0^T\int U(t)\Phi(t)\dd z\dd t$ and use the symmetry of $\Sx$. The contribution of the initial datum is
\begin{equation*}
\int U_0\int_0^T\Sx(t)\Phi(t)\dd t\dd z=\int U_0\big(\Sx(T)\varphi(T)-\varphi(0)\big)\dd z=-\int U_0\varphi(0)\dd z .
\end{equation*}
The contribution of the nonlinear term is $\int_0^T\int_0^t\int V(s)^p\,\Sx(t-s)\Phi(t)\dd z\dd s\dd t$. The integrand is absolutely integrable, since $V^p$ is bounded on $\R^{M+N}\times(0,T)$ and $\|\Sx(t-s)\Phi(t)\|_{L^1}\le\|\Phi(t)\|_{L^1}$. Hence Fubini's theorem allows us to integrate first in $t\in(s,T)$, and we get $\Sx(T-s)\varphi(T)-\varphi(s)=-\varphi(s)$. Collecting both contributions, we obtain \eqref{eq:weakU}. The proof of \eqref{eq:weakV} is identical.
\end{proof}

\begin{lemma}\label{lem:trivial}
Let $(U,V)$ be a global mild solution. If $V=0$ almost everywhere in $\R^{M+N}\times(0,\infty)$, or if $U=0$ almost everywhere in $\R^{M+N}\times(0,\infty)$, then $U_0\equiv0$ and $V_0\equiv0$.
\end{lemma}

\begin{proof}
Suppose that $V=0$ almost everywhere. By the second formula in \eqref{eq:duhamel}, we have $0=V(t)\ge\Sy(t)V_0\ge0$ and $0=V(t)\ge\int_0^t\Sy(t-s)U(s)^q\dd s\ge0$ for almost every $t$. We integrate the latter over $\R^{M+N}$ and use Tonelli's theorem together with $\int\Sy(\tau)g\dd z=\int g\dd z$ for $g\ge0$. We obtain $\int_0^t\int U(s)^q\dd z\dd s=0$, so that $U=0$ almost everywhere, and therefore $0=U(t)\ge\Sx(t)U_0\ge0$. Now, if $f\ge0$ and $\Sx(t)f=0$ almost everywhere, then for almost every $y$ the function $x\mapsto\int G^{(M)}_t(x-x')f(x',y)\dd x'$ vanishes. Since the kernel is positive, this forces $f(\cdot,y)=0$. We deduce that $U_0=0$, and in the same way $\Sy(t)V_0=0$ gives $V_0=0$. If instead $U=0$ almost everywhere, the first formula in \eqref{eq:duhamel} gives $\Sx(t)U_0=0$ and $\int_0^t\Sx(t-s)V(s)^p\dd s=0$. We conclude as before that $U_0=0$ and that $V=0$ almost everywhere, and then $V_0=0$.
\end{proof}

\subsection{Test functions}
We introduce product cut-off functions with independent scales in $x$, in $y$ and in $t$, and we estimate the quantities that arise when they are inserted into the weak formulation. Lemma~\ref{lem:key} reduces the question of blow-up to the behavior of these quantities as the scales tend to infinity.

We fix a nonincreasing function $\psi\in C^\infty([0,\infty))$ with $\psi=1$ on $[0,1]$ and $\psi=0$ on $[2,\infty)$, and an integer $\ell\ge2\max\{p',q'\}$, where $p'=p/(p-1)$ and $q'=q/(q-1)$. For $R_1,R_2,T>0$ and $(x_0,y_0)\in\R^{M}\times\R^N$ we set
\begin{equation}\label{eq:testfn}
\varphi(x,y,t)=\psi\Big(\frac{|x-x_0|^2}{R_1^2}\Big)^{\ell}\,\psi\Big(\frac{|y-y_0|^2}{R_2^2}\Big)^{\ell}\,\psi\Big(\frac tT\Big)^{\ell}.
\end{equation}
We also put $L_x\varphi:=\partial_t\varphi+\Delta_x\varphi$, $L_y\varphi:=\partial_t\varphi+\Delta_y\varphi$, and
\begin{equation*}
K_1:=\Big(\iint_{\{\varphi>0\}}|L_x\varphi|^{q'}\varphi^{1-q'}\Big)^{1/q'},\qquad K_2:=\Big(\iint_{\{\varphi>0\}}|L_y\varphi|^{p'}\varphi^{1-p'}\Big)^{1/p'} .
\end{equation*}

\begin{lemma}\label{lem:cutoff}
There is a constant $C$, depending only on $M,N,p,q,\ell,\psi$, such that
\begin{equation*}
K_1\le C\big(T^{-1}+R_1^{-2}\big)\big(R_1^MR_2^NT\big)^{1/q'},\qquad K_2\le C\big(T^{-1}+R_2^{-2}\big)\big(R_1^MR_2^NT\big)^{1/p'} .
\end{equation*}
Moreover, $|L_x\varphi|+|L_y\varphi|\le C(T^{-1}+R_1^{-2}+R_2^{-2})\varphi^{1-2/\ell}$. In particular, $L_x\varphi$ and $L_y\varphi$ vanish wherever $\varphi$ does.
\end{lemma}

\begin{proof}
Let $\theta(x)=\psi(|x-x_0|^2/R_1^2)$, so that $0\le\theta\le1$. Then $|\nabla\theta|\le C/R_1$ and $|\Delta\theta|\le C/R_1^2$, and the identity $\Delta(\theta^\ell)=\ell\theta^{\ell-1}\Delta\theta+\ell(\ell-1)\theta^{\ell-2}|\nabla\theta|^2$ yields $|\Delta(\theta^\ell)|\le CR_1^{-2}\theta^{\ell-2}$. Since the remaining factors of $\varphi$ take values in $[0,1]$, we deduce that $|\Delta_x\varphi|\le CR_1^{-2}\varphi^{1-2/\ell}$. In the same way we get $|\partial_t\varphi|\le CT^{-1}\varphi^{1-1/\ell}\le CT^{-1}\varphi^{1-2/\ell}$ and $|\Delta_y\varphi|\le CR_2^{-2}\varphi^{1-2/\ell}$, which proves the last assertion. Hence, for $r\in\{p',q'\}$, we have on $\{\varphi>0\}$
\begin{equation*}
|L_x\varphi|^{r}\varphi^{1-r}\le C(T^{-1}+R_1^{-2})^{r}\varphi^{1-2r/\ell}\le C(T^{-1}+R_1^{-2})^{r},
\end{equation*}
because $\ell\ge2r$ and $\varphi\le1$. The support of $\varphi$ has measure at most $CR_1^MR_2^NT$, and the bound for $K_1$ follows. The bound for $K_2$ is obtained in the same way.
\end{proof}

\begin{lemma}\label{lem:key}
Let $(U,V)$ be a global mild solution and let $\varphi$ be as in \eqref{eq:testfn}. Set $I:=\iint V^p\varphi$ and $J:=\iint U^q\varphi$. Denote by $\Sigma_x$ and $\Sigma_y$ the supports of $L_x\varphi$ and $L_y\varphi$, and set $I^\sharp:=\iint_{\Sigma_y}V^p\varphi$ and $J^\sharp:=\iint_{\Sigma_x}U^q\varphi$. Then $I\le (J^\sharp)^{1/q}K_1\le J^{1/q}K_1$ and $J\le (I^\sharp)^{1/p}K_2\le I^{1/p}K_2$. Consequently,
\begin{equation}\label{eq:key}
\begin{aligned}
I&\le\big(K_2^{1/q}K_1\big)^{\frac{pq}{pq-1}},& J&\le\big(K_1^{1/p}K_2\big)^{\frac{pq}{pq-1}},\\
I&\le (I^\sharp)^{\frac1{pq}}K_2^{1/q}K_1, & J&\le (J^\sharp)^{\frac1{pq}}K_1^{1/p}K_2 .
\end{aligned}
\end{equation}
\end{lemma}

\begin{proof}
All the integrals are finite, because $U$ and $V$ are bounded on the support of $\varphi$. We drop the nonnegative data term in \eqref{eq:weakU}. Since $L_x\varphi$ vanishes outside $\Sigma_x$ and wherever $\varphi=0$ (Lemma~\ref{lem:cutoff}), H\"older's inequality gives
\begin{equation*}
I\le\iint_{\Sigma_x\cap\{\varphi>0\}} U\varphi^{1/q}\,|L_x\varphi|\varphi^{-1/q}\le (J^\sharp)^{1/q}K_1 .
\end{equation*}
In the same way, \eqref{eq:weakV} gives $J\le(I^\sharp)^{1/p}K_2$. Combining the two inequalities, we obtain $I\le I^{1/(pq)}K_2^{1/q}K_1$. If $I>0$, this yields the first bound in \eqref{eq:key}, and the bound is trivial if $I=0$. The second bound follows symmetrically from $J\le(J^{1/q}K_1)^{1/p}K_2$. Finally, inserting $J\le(I^\sharp)^{1/p}K_2$ into $I\le J^{1/q}K_1$, we get the third bound, and inserting $I\le(J^\sharp)^{1/q}K_1$ into $J\le I^{1/p}K_2$, we get the fourth.
\end{proof}

\subsection{Positivity and a Kaplan-type lemma}\label{subsec:kaplan}
The test-function method of the previous subsection averages the solution over a single box, and Proposition~\ref{prop:testlimit} below shows that this is a genuine limitation. The tools of this subsection allow us to exploit pointwise lower bounds instead.

\begin{lemma}\label{lem:positivity}
Let $(U,V)$ be a mild solution of \eqref{eq:system} on $(0,T)$ with nonnegative bounded data, not both equal to zero almost everywhere. Then, for every $t_0\in(0,T)$ and every $\rho>0$, there exists $c>0$ such that $U(t_0)\ge c$ and $V(t_0)\ge c$ almost everywhere in $B^M_\rho\times B^N_\rho$.
\end{lemma}

\begin{proof}
Assume first that $U_0\not\equiv0$. Then $\iint_{B^M_R\times B^N_R}U_0>0$ for some $R\ge1$. Consequently, there is $\delta>0$ such that the set $A:=\{y\in B^N_R:\int_{B^M_R}U_0(x',y)\dd x'\ge\delta\}$ has positive measure. Indeed, otherwise we would have $\int_{B^M_R}U_0(x',y)\dd x'=0$ for almost every $y\in B^N_R$. For $s\in(0,T)$, $|x|\le2\rho$ and almost every $y\in A$, the first formula in \eqref{eq:duhamel} gives
\begin{equation*}
U(x,y,s)\ge\Sx(s)U_0(x,y)\ge\int_{B^M_R}G^{(M)}_s(x-x')U_0(x',y)\dd x'\ge\kappa(s):=(4\pi s)^{-M/2}e^{-(2\rho+R)^2/(4s)}\delta,
\end{equation*}
because $|x-x'|\le2\rho+R$. The function $\kappa$ is continuous and positive, hence $\kappa\ge\kappa_0>0$ on $[t_0/6,t_0]$.

Let $s\in[t_0/3,t_0]$. For $\sigma\in[s/2,3s/4]$ we have $\sigma\in[t_0/6,t_0]$ and $s-\sigma\in[s/4,s/2]\subset[t_0/12,t_0/2]$. Moreover, for $|y|\le2\rho$ and $\tau\in[t_0/12,t_0/2]$, we have
\begin{equation*}
\Sy(\tau)\mathbf 1_A(y)=\int_AG^{(N)}_\tau(y-y')\dd y'\ge|A|(4\pi\tau)^{-N/2}e^{-(2\rho+R)^2/(4\tau)}\ge\kappa_1>0 .
\end{equation*}
Keeping only $\sigma\in[s/2,3s/4]$ in the second formula of \eqref{eq:duhamel} and using $U(\sigma)^q\ge\kappa_0^q\mathbf 1_{B^M_{2\rho}}(x)\mathbf 1_A(y)$, we infer that
\begin{equation*}
V(s)\ge\int_{s/2}^{3s/4}\Sy(s-\sigma)U(\sigma)^q\dd\sigma\ge\frac s4\,\kappa_0^q\kappa_1\ge\kappa_2:=\frac{t_0}{12}\,\kappa_0^q\kappa_1\qquad\text{a.e. in }B^M_{2\rho}\times B^N_{2\rho} .
\end{equation*}
In particular, $V(t_0)\ge\kappa_2$ in $B^M_\rho\times B^N_\rho$. Next, for $|x|\le\rho$ and $\tau\in[t_0/3,2t_0/3]$ we have $\Sx(\tau)\mathbf 1_{B^M_{2\rho}}(x)\ge|B^M_\rho|(4\pi\tau)^{-M/2}e^{-\rho^2/(4\tau)}\ge\kappa_3>0$, since $B^M_\rho(x)\subset B^M_{2\rho}$. Keeping only $s\in[t_0/3,2t_0/3]$ in the first formula of \eqref{eq:duhamel}, we get
\begin{equation*}
U(t_0)\ge\int_{t_0/3}^{2t_0/3}\Sx(t_0-s)V(s)^p\dd s\ge\frac{t_0}{3}\,\kappa_2^p\kappa_3\qquad\text{a.e. in }B^M_\rho\times B^N_{2\rho}.
\end{equation*}
This proves the claim when $U_0\not\equiv0$. If $V_0\not\equiv0$, the same argument applies with the roles of $(U,x,M,p)$ and $(V,y,N,q)$ exchanged.
\end{proof}

The next lemma is an elementary statement about integral inequalities of Kaplan type. Kaplan's averaging argument was already applied to weakly coupled systems by Fila, Levine and Uda \cite[Lemma~2.1]{FilaLevineUda1994} and by Uda \cite[Theorem~3.4]{Uda1995}, with a normalized Gaussian weight instead of a Dirichlet eigenfunction, in order to show that large data lead to blow-up. We give a complete proof, since we need it in the precise form below.

\begin{lemma}\label{lem:ode}
Let $p,q>1$. There exists $K_*=K_*(p,q)>0$ with the following property. Let $\Lambda>0$, and let $F,G:[0,{1/\Lambda}]\to[0,\infty)$ be bounded measurable functions such that, for all $\tau\in[0,{1/\Lambda}]$,
\begin{equation}\label{eq:odeineq}
F(\tau)\ge e^{-\Lambda\tau}F(0)+\int_0^\tau e^{-\Lambda(\tau-\sigma)}G(\sigma)^p\dd\sigma,\qquad G(\tau)\ge\int_0^\tau e^{-\Lambda(\tau-\sigma)}F(\sigma)^q\dd\sigma .
\end{equation}
Then $F(0)<K_*\Lambda^\alpha$. Similarly, if for all $\tau\in[0,{1/\Lambda}]$
\begin{equation*}
G(\tau)\ge e^{-\Lambda\tau}G(0)+\int_0^\tau e^{-\Lambda(\tau-\sigma)}F(\sigma)^q\dd\sigma,\qquad F(\tau)\ge\int_0^\tau e^{-\Lambda(\tau-\sigma)}G(\sigma)^p\dd\sigma ,
\end{equation*}
then $G(0)<K_*(q,p)\Lambda^\beta$. {In particular, both conclusions hold for measurable functions $F,G$ on $[0,\infty)$ that are bounded on bounded intervals and satisfy the corresponding inequalities for all $\tau\ge0$.}
\end{lemma}

\begin{proof}
The second statement follows from the first by exchanging $(F,p)$ and $(G,q)$, since $(q+1)/(qp-1)=\beta$. We prove the first one.

\emph{Reduction to $\Lambda=1$.} Set $\tilde F(s):=\Lambda^{-\alpha}F(s/\Lambda)$ and $\tilde G(s):=\Lambda^{-\beta}G(s/\Lambda)$ for $s\in[0,1]$. The change of variables $\sigma=s'/\Lambda$ in \eqref{eq:odeineq} produces the factors $\Lambda^{p\beta-1-\alpha}$ and $\Lambda^{q\alpha-1-\beta}$, which are equal to $1$ because $\alpha+1=p\beta$ and $\beta+1=q\alpha$. Hence $(\tilde F,\tilde G)$ satisfies \eqref{eq:odeineq} with $\Lambda=1$ on $[0,1]$, and $F(0)<K_*\Lambda^\alpha$ is equivalent to $\tilde F(0)<K_*$. We may therefore assume that $\Lambda=1$. We set $K:=F(0)$ and we may assume that $K>0$.

\emph{Removal of the damping.} Let $\Phi(s):=e^sF(s)$ and $\Psi(s):=e^sG(s)$. Multiplying the inequalities \eqref{eq:odeineq} by $e^s$, we obtain $\Phi(s)\ge K+\int_0^se^{(1-p)\sigma}\Psi(\sigma)^p\dd\sigma$ and $\Psi(s)\ge\int_0^se^{(1-q)\sigma}\Phi(\sigma)^q\dd\sigma$. With $c:=e^{1-\max\{p,q\}}$, it follows that
\begin{equation}\label{eq:odeundamped}
\Phi(s)\ge K+c\int_0^s\Psi(\sigma)^p\dd\sigma,\qquad \Psi(s)\ge c\int_0^s\Phi(\sigma)^q\dd\sigma,\qquad 0\le s\le1 .
\end{equation}

\emph{An explicit blow-up.} Let $(\bar\Phi,\bar\Psi)$ be the maximal solution of $\bar\Phi'=c\bar\Psi^p$, $\bar\Psi'=c\bar\Phi^q$ with $\bar\Phi(0)=K$ and $\bar\Psi(0)=0$, defined on $[0,s^*)$. The vector field is locally Lipschitz on $[0,\infty)^2$, so this solution exists, is unique and nonnegative, and $\bar\Phi+\bar\Psi$ is unbounded on $[0,s^*)$ if $s^*<\infty$. Both components are nondecreasing. Hence $\bar\Phi\ge K$ and $\bar\Psi(s)\ge cK^qs>0$ for $s>0$, so that $\bar\Phi$ is strictly increasing. Moreover,
\begin{equation*}
\frac{\mathrm d}{\mathrm ds}\Big(\frac{\bar\Psi^{p+1}}{p+1}-\frac{\bar\Phi^{q+1}}{q+1}\Big)=c\bar\Psi^p\bar\Phi^q-c\bar\Phi^q\bar\Psi^p=0 ,
\end{equation*}
and we infer that $\bar\Psi^{p+1}=\frac{p+1}{q+1}(\bar\Phi^{q+1}-K^{q+1})$. In particular $\bar\Phi$ is unbounded on $[0,s^*)$ if $s^*<\infty$. We also obtain $\bar\Phi'=c'(\bar\Phi^{q+1}-K^{q+1})^{p/(p+1)}$, with $c':=c\big(\frac{p+1}{q+1}\big)^{p/(p+1)}$. Separating the variables and substituting $z=Kw$, we find, for $0<s<s^*$,
\begin{equation*}
s=\frac1{c'}\int_K^{\bar\Phi(s)}\frac{\mathrm dz}{(z^{q+1}-K^{q+1})^{p/(p+1)}}<\frac{I_{p,q}}{c'}\,K^{-\frac{pq-1}{p+1}},\qquad I_{p,q}:=\int_1^\infty\frac{\mathrm dw}{(w^{q+1}-1)^{p/(p+1)}} .
\end{equation*}
The integral $I_{p,q}$ is finite. It converges near $w=1$ because $p/(p+1)<1$, and at infinity because $(q+1)p/(p+1)>1$, which is equivalent to $pq>1$. We conclude that $s^*\le I_{p,q}K^{-(pq-1)/(p+1)}/c'$. We now set $K_*:=(I_{p,q}/c')^{(p+1)/(pq-1)}$, so that $s^*\le1$ whenever $K\ge K_*$.

\emph{Comparison.} Assume, by contradiction, that $K\ge K_*$, and fix $s_1\in(0,s^*)$. For pairs $(\phi,\psi)$ of nonnegative measurable functions on $[0,s_1]$, let $\mathcal T(\phi,\psi):=\big(K+c\int_0^s\psi^p,\ c\int_0^s\phi^q\big)$. The map $\mathcal T$ is order preserving. By \eqref{eq:odeundamped} we have $(\Phi,\Psi)\ge\mathcal T(\Phi,\Psi)$ on $[0,s_1]$, while $(\bar\Phi,\bar\Psi)=\mathcal T(\bar\Phi,\bar\Psi)$. By induction, the iterates $\mathcal T^k(0,0)$ are nondecreasing in $k$ and bounded above both by $(\Phi,\Psi)$ and by $(\bar\Phi,\bar\Psi)$. By monotone convergence, their limit $(\phi_\infty,\psi_\infty)$ is a fixed point of $\mathcal T$, and it is bounded by a constant $B$ on $[0,s_1]$. The function $e:=|\phi_\infty-\bar\Phi|+|\psi_\infty-\bar\Psi|$ is then bounded, measurable, and satisfies $e(s)\le L\int_0^se$ with $L:=c(pB^{p-1}+qB^{q-1})$. Gronwall's lemma gives $e\equiv0$. We deduce that $\Phi\ge\bar\Phi$ on $[0,s_1]$ for every $s_1<s^*$, so that $\Phi$ is unbounded on $[0,s^*)\subset[0,1]$. Since $F(s)=e^{-s}\Phi(s)\ge e^{-1}\Phi(s)$ for $s\le1$, the function $F$ is unbounded on $[0,1]$. This contradicts our assumption, and we conclude that $K<K_*$.
\end{proof}

For $d\ge1$ and $R>0$, we denote by $\phi^{(d)}_R$ the first Dirichlet eigenfunction of $-\Delta$ in $B^d_R$, normalized by $\phi^{(d)}_R>0$ in $B^d_R$ and $\int\phi^{(d)}_R=1$, and extended by zero outside $B^d_R$. Its eigenvalue is $\lambda^{(d)}R^{-2}$, where $\lambda^{(d)}$ is the first Dirichlet eigenvalue of the unit ball. The function $\phi^{(d)}_R$ is radial and smooth on the closed ball $\overline{B^d_R}$.

\begin{lemma}\label{lem:average}
Let $(U,V)$ be a mild solution of \eqref{eq:system} on $(0,T)$, {where $0<T\le\infty$}. Let ${0\le t<T}$ and $R_1,R_2>0$, and put $\phi:=\phi^{(M)}_{R_1}$, $\chi:=\phi^{(N)}_{R_2}$, $\lambda_1:=\lambda^{(M)}R_1^{-2}$ and $\lambda_2:=\lambda^{(N)}R_2^{-2}$. Define
\begin{equation*}
f(\tau):=\iint U(x,y,t+\tau)\phi(x)\chi(y)\dd x\dd y,\qquad g(\tau):=\iint V(x,y,t+\tau)\phi(x)\chi(y)\dd x\dd y,
\end{equation*}
for ${0\le\tau<T-t}$ (with $U(\cdot,0)=U_0$, $V(\cdot,0)=V_0$ when $t=\tau=0$). Then $f$ and $g$ are measurable and bounded on $[0,\tau_1]$ for every ${\tau_1<T-t}$, and for ${0\le\tau'\le\tau<T-t}$,
\begin{equation}\label{eq:average}
\begin{aligned}
f(\tau)&\ge e^{-\lambda_1(\tau-\tau')}f(\tau')+\int_{\tau'}^\tau e^{-\lambda_1(\tau-\sigma)}g(\sigma)^p\dd\sigma,\\
g(\tau)&\ge e^{-\lambda_2(\tau-\tau')}g(\tau')+\int_{\tau'}^\tau e^{-\lambda_2(\tau-\sigma)}f(\sigma)^q\dd\sigma .
\end{aligned}
\end{equation}
\end{lemma}

\begin{proof}
We first show that, for every $0\le h\in L^\infty(\R^M)$ and $\tau\ge0$,
\begin{equation}\label{eq:dirichlet}
\int_{\R^M}(e^{\tau\Delta}h)\,\phi\dd x\ge e^{-\lambda_1\tau}\int_{\R^M}h\,\phi\dd x .
\end{equation}
This is Kaplan's computation \cite{Kaplan1963}. Let $w(\tau):=e^{\tau\Delta}h$ and $E(\tau):=\int_{B^M_{R_1}}w(\tau)\phi\dd x$. For $\tau>0$ the function $w$ is smooth and nonnegative, with bounded derivatives on $\R^M\times[\delta,\infty)$ for every $\delta>0$. It follows that $E$ is differentiable on $(0,\infty)$, and Green's formula gives
\begin{equation*}
E'(\tau)=\int_{B^M_{R_1}}\Delta w\,\phi\dd x=\int_{B^M_{R_1}}w\,\Delta\phi\dd x-\int_{\partial B^M_{R_1}}w\,\partial_\nu\phi\dd S\ge-\lambda_1E(\tau),
\end{equation*}
because $\phi=0$ and $\partial_\nu\phi\le0$ on $\partial B^M_{R_1}$. Thus $e^{\lambda_1\tau}E(\tau)$ is nondecreasing on $(0,\infty)$. On the other hand, $E(\tau)=\int h\,e^{\tau\Delta}\phi\dd x\to\int h\phi\dd x$ as $\tau\downarrow0$, since $e^{\tau\Delta}\phi\to\phi$ in $L^1$ and $h\in L^\infty$. This proves \eqref{eq:dirichlet}.

The measurability of $f$ and $g$ follows from Tonelli's theorem. Their boundedness on $[0,\tau_1]$ for $\tau_1<T-t$ follows from the boundedness of $(U,V)$ on $\R^{M+N}\times(0,T')$ for every $T'<T$. Let $0\le\tau'\le\tau<T-t$. By \eqref{eq:restart} applied with $t_0=t+\tau'$ (or by \eqref{eq:duhamel} if $t+\tau'=0$),
\begin{equation*}
U(t+\tau)=\Sx(\tau-\tau')U(t+\tau')+\int_{\tau'}^\tau\Sx(\tau-\sigma)V(t+\sigma)^p\dd\sigma .
\end{equation*}
We multiply by $\phi(x)\chi(y)$ and integrate. Applying \eqref{eq:dirichlet} for almost every $y$, and using Tonelli's theorem, we obtain
\begin{equation*}
f(\tau)\ge e^{-\lambda_1(\tau-\tau')}f(\tau')+\int_{\tau'}^\tau e^{-\lambda_1(\tau-\sigma)}\iint V(t+\sigma)^p\phi\chi\dd x\dd y\dd\sigma .
\end{equation*}
Since $\phi(x)\chi(y)\dd x\dd y$ is a probability measure, Jensen's inequality gives $\iint V^p\phi\chi\ge(\iint V\phi\chi)^p$, and the first inequality in \eqref{eq:average} follows. The second one is proved in the same way, with the roles of $x$ and $y$ exchanged.
\end{proof}

\section{Blow-up}\label{sec:blowup}

In this section we prove the blow-up results stated in Section~\ref{sec:intro}. We begin with the test-function method. With isotropic cut-offs it gives Theorem~\ref{thm:A}, and with cut-offs of fixed size in one group of variables it gives Theorem~\ref{thm:B}. Proposition~\ref{prop:testlimit} shows that product cut-offs at power-law scales give nothing more. We then turn to Kaplan-type arguments fed by pointwise lower bounds for the solution. They give Theorems~\ref{thm:farfield}, \ref{thm:Bcrit} and~\ref{thm:critical}, and hence Corollary~\ref{cor:blowup}. The proofs of Theorem~\ref{thm:tails}, Corollary~\ref{cor:slowdecay} and Proposition~\ref{prop:lifespan}, which rely on the same lower bounds, are given in Appendix~\ref{app:proofs}.

Recall from Section~\ref{subsec:notation} that ``\eqref{eq:system} has no nontrivial nonnegative global mild solution'' means that $T_{\max}<\infty$ for all nonnegative bounded data $(U_0,V_0)\not\equiv(0,0)$. By Lemma~\ref{lem:lwp}, the $L^\infty$ norm of the solution then becomes unbounded as $t\uparrow T_{\max}$. Except for Proposition~\ref{prop:lifespan}, all the proofs argue by contradiction, starting from a global mild solution with nontrivial data.

\subsection{The Escobedo--Herrero region in dimension \texorpdfstring{$M+N$}{M+N}}
We first prove Theorem~\ref{thm:A}, by the test-function method with isotropic cut-offs at the parabolic scale $\sqrt T$ in both groups of variables. The argument is the one used for the Escobedo--Herrero system in $\R^{M+N}$. The only new point is that the two weak formulations involve the two different operators $L_x$ and $L_y$. The critical case requires an additional argument, based on the last two bounds in \eqref{eq:key}.

\begin{proof}[Proof of Theorem~\ref{thm:A}]
Suppose that $(U,V)$ is a global mild solution with nontrivial data, and assume first that $\frac{M+N}{2}\le\alpha$. We take $R_1=R_2=\sqrt T$ and $x_0=y_0=0$ in \eqref{eq:testfn}. Lemma~\ref{lem:cutoff} gives $K_1\le CT^{-1+\frac{M+N+2}{2q'}}$ and $K_2\le CT^{-1+\frac{M+N+2}{2p'}}$. Since $\frac1{p'q}+\frac1{q'}=1-\frac1{pq}$, the exponent of $T$ in $K_2^{1/q}K_1$ equals $-\frac{q+1}{q}+\big(\frac{M+N}{2}+1\big)\frac{pq-1}{pq}$. We multiply by $\frac{pq}{pq-1}$ and use $\frac{p(q+1)}{pq-1}=p\beta=1+\alpha$. We infer that the first bound in \eqref{eq:key} becomes
\begin{equation}\label{eq:IA}
I(T)\le C\,T^{\frac{M+N}{2}-\alpha}.
\end{equation}
On the other hand, $\varphi=1$ on the set $Q_T:=\{|x|\le\sqrt T,\ |y|\le\sqrt T,\ 0<t\le T\}$. Hence $I(T)\ge\iint_{Q_T}V^p$, and the right-hand side increases to $\iint_{\R^{M+N}\times(0,\infty)}V^p$ as $T\to\infty$.

If $\frac{M+N}{2}<\alpha$, then \eqref{eq:IA} gives $\iint V^p=0$, so that $V=0$ almost everywhere, which contradicts Lemma~\ref{lem:trivial}. If $\frac{M+N}{2}=\alpha$, then \eqref{eq:IA} shows that $I(T)$ is bounded, and therefore $V^p\in L^1(\R^{M+N}\times(0,\infty))$. The computation above also shows that $K_2^{1/q}K_1$ is bounded independently of $T$. The support $\Sigma_y$ of $L_y\varphi$ is contained in $\{T\le t\le2T\}\cup\{\sqrt T\le|y|\le\sqrt{2T}\}$, so that $I^\sharp\le\iint_{\{t\ge T\}\cup\{|y|\ge\sqrt T\}}V^p\to0$ by dominated convergence. The third bound in \eqref{eq:key} then gives $I(T)\to0$. Again we get $\iint V^p=0$, and we reach the same contradiction.

If $\frac{M+N}{2}\le\beta$, we argue in the same way with the second and fourth bounds in \eqref{eq:key}. The exponent becomes $\frac{M+N}{2}+1-\frac{q(p+1)}{pq-1}=\frac{M+N}{2}-\beta$, because $q\alpha=1+\beta$, and therefore $J(T)\le CT^{\frac{M+N}{2}-\beta}$. In the subcritical case we conclude that $U=0$ almost everywhere. In the critical case $\frac{M+N}2=\beta$, we have $U^q\in L^1(\R^{M+N}\times(0,\infty))$ and $\Sigma_x\subset\{T\le t\le2T\}\cup\{\sqrt T\le|x|\le\sqrt{2T}\}$. Hence $J^\sharp\to0$, and the fourth bound gives $J(T)\to0$. In both cases $U=0$ almost everywhere, which contradicts Lemma~\ref{lem:trivial}.
\end{proof}

\subsection{The slaving mechanism}
We next prove Theorem~\ref{thm:B}. The cut-off is now kept at a fixed size in the variables in which one component does not diffuse. This captures the slaving mechanism described in Remark~\ref{rem:slaving}. We then compare the regions of Theorems~\ref{thm:A} and~\ref{thm:B}, and we extend the argument to diffusion along general subspaces.

\begin{proof}[Proof of Theorem~\ref{thm:B}]
Suppose that $(U,V)$ is a global mild solution with nontrivial data and that $pq<1+\frac2M$. We fix $y_0\in\R^N$ and take $x_0=0$, $R_1=\sqrt T$ and $R_2=1$ in \eqref{eq:testfn}, with $T\ge1$. The $y$-cut-off now has a fixed size, and Lemma~\ref{lem:cutoff} gives
\begin{equation*}
K_1\le CT^{-1}\big(T^{\frac{M+2}{2}}\big)^{1/q'},\qquad K_2\le C(T^{-1}+1)\big(T^{\frac{M+2}{2}}\big)^{1/p'}\le C\big(T^{\frac{M+2}{2}}\big)^{1/p'} .
\end{equation*}
The exponent of $T$ in $K_2^{1/q}K_1$ is $\frac{M+2}{2}\big(1-\frac1{pq}\big)-1$. After multiplication by $\frac{pq}{pq-1}$, the first bound in \eqref{eq:key} becomes
\begin{equation*}
I(T)\le C\,T^{\frac M2-\frac1{pq-1}} ,
\end{equation*}
and the exponent is negative precisely because $pq<1+\frac2M$. Since $\varphi=1$ on $\{|x|\le\sqrt T,\ |y-y_0|\le1,\ 0<t\le T\}$, monotone convergence gives $\iint_{\{|y-y_0|<1\}}V^p=0$. As $y_0$ is arbitrary, we conclude that $V=0$ almost everywhere, and Lemma~\ref{lem:trivial} gives a contradiction.

If $pq<1+\frac2N$, we take instead $R_1=1$, $R_2=\sqrt T$, $y_0=0$ and an arbitrary center $x_0\in\R^M$. Then $K_1\le C(T^{\frac{N+2}{2}})^{1/q'}$ and $K_2\le CT^{-1}(T^{\frac{N+2}{2}})^{1/p'}$, and the second bound in \eqref{eq:key} gives $J(T)\le CT^{\frac N2-\frac1{pq-1}}$. This leads to $U=0$ almost everywhere and to the same contradiction.
\end{proof}

\begin{remark}\label{rem:slaving}
The proof hides a simple mechanism, which we now describe at a formal level, assuming that the solution is smooth. Let $B\subset\R^N$ be a ball, let $\chi$ be its first Dirichlet eigenfunction, normalized by $\chi>0$ in $B$ and $\int_B\chi=1$, and let $\lambda_B$ be the corresponding eigenvalue. Set $\bar U(x,t)=\int_BU\chi\dd y$ and $\bar V(x,t)=\int_BV\chi\dd y$. Since the $U$-equation contains no $y$-derivatives, Jensen's inequality gives $\bar U_t=\Delta_x\bar U+\int_BV^p\chi\dd y\ge\Delta_x\bar U+\bar V^p$. In the $V$-equation, Green's formula gives $\int_B\Delta_yV\,\chi\dd y=-\lambda_B\bar V-\int_{\partial B}V\partial_\nu\chi\ge-\lambda_B\bar V$, because $\chi=0$ and $\partial_\nu\chi\le0$ on $\partial B$. Hence $\bar V_t\ge-\lambda_B\bar V+\bar U^q$. Thus the loss of $\bar V$ through $\partial B$ is controlled by a linear damping term, while $\bar V$ is permanently fed by $\bar U^q$. Over time scales longer than $1/\lambda_B$ one therefore expects $\bar V\gtrsim\bar U^q/\lambda_B$, and $\bar U$ to satisfy a Fujita-type inequality on $\R^M$ with exponent $pq$. The threshold $pq=1+2/M$ is precisely the Fujita exponent of this scalar problem. In the nondegenerate Escobedo--Herrero system, both components diffuse in all directions and no such trapping is available. The proof of Theorem~\ref{thm:Bcrit} below turns this mechanism into a rigorous argument.
\end{remark}

\begin{remark}\label{rem:BinA}
If $M=N=n$, the region of Theorem~\ref{thm:B} is contained in that of Theorem~\ref{thm:A}. Indeed, $pq<1+2/n$ gives $\alpha=\frac{p+1}{pq-1}>\frac{n(p+1)}{2}>n=\frac{M+N}2$. On the other hand, if $M<N$, the region of Theorem~\ref{thm:B} is \emph{not} contained in that of Theorem~\ref{thm:A}. To see this, let $p_0:=\sqrt{1+2/M}$. For $p=q=p_0$ we have $\alpha=\beta=\frac1{p_0-1}=\frac{(p_0+1)M}{2}$, and $(p_0+1)M<M+N$ because $p_0M=\sqrt{M^2+2M}<M+1\le N$. By continuity, for $p=q$ slightly smaller than $p_0$ we still have $\max\{\alpha,\beta\}<\frac{M+N}{2}$, while $pq<1+\frac2M$. The case $N<M$ is symmetric. Thus Theorem~\ref{thm:B} provides blow-up exponents outside the region of Theorem~\ref{thm:A} exactly when the two dimensions differ.
\end{remark}

\begin{remark}\label{rem:Bcrit}
When $pq=1+2/\min\{M,N\}$, the proof of Theorem~\ref{thm:B} only shows that $I(T)$ (or $J(T)$) remains bounded. The refinement used in the critical case of Theorem~\ref{thm:A} does not apply. Indeed, the term $\Delta_y\varphi$ now lives in the fixed shell $\{1\le|y-y_0|\le\sqrt2\}$, for all $|x|\le\sqrt{2T}$ and $0<t<2T$. Hence $\Sigma_y$ is not contained in a region that escapes to infinity as $T\to\infty$, and $I^\sharp$ need not tend to zero. The critical case is nevertheless in the blow-up range, as stated in Theorem~\ref{thm:Bcrit}, which is proved below by a different argument.
\end{remark}

\begin{remark}\label{rem:subspaces}
The proof of Theorem~\ref{thm:B} uses only the fact that $U$ does not diffuse in the directions in which the cut-off is kept fixed. Consequently, let $E_1,E_2$ be linear subspaces of $\R^d$, let $\Delta_{E_i}$ denote the Laplacian in the directions of $E_i$, and consider $U_t=\Delta_{E_1}U+V^p$, $V_t=\Delta_{E_2}V+U^q$ in $\R^d$. Let $m:=\dim E_1$. We take a cut-off of size $\sqrt T$ on $E_1$ and of size $1$ on $E_1^\perp$, centered at an arbitrary point of $E_1^\perp$. Then $|\Delta_{E_2}\varphi|\le C\varphi^{1-2/\ell}$ uniformly in $T\ge1$, and Lemmas~\ref{lem:lwp}, \ref{lem:weak} and~\ref{lem:trivial} hold for this system with the same proofs, the partial semigroups being replaced by the heat semigroups in the directions of $E_1$ and $E_2$. Hence the proof of Theorem~\ref{thm:B} carries over verbatim. It shows that no nontrivial nonnegative global mild solution exists when $pq<1+2/m$, with the convention $2/0=\infty$. In particular, if $E_1=\{0\}$, so that $U$ does not diffuse at all, every nontrivial nonnegative solution blows up in finite time for all $p,q>1$. When $E_2=\R^d$, this recovers, for $p,q>1$, the result of Fila, Levine and Uda for $\delta=0$, which they proved for all $p,q>0$ with $pq>1$ \cite[Theorem~1.1(a),(h)]{FilaLevineUda1994}. The partially degenerate example of Fila, Levine and Uda recalled in Section~\ref{sec:intro} corresponds to $d=2$, $E_1=\R\times\{0\}$ and $E_2=\R^2$, so that $m=1$. In this case the condition $pq<3$ gives nothing new. Indeed, $pq<3$ implies $\alpha=\frac{p+1}{pq-1}>\frac{p+1}2>1$, which lies in the blow-up range $\max\{\alpha,\beta\}\ge1$ already obtained in \cite[p.~812]{FilaLevineUda1994}. The complete answer for this example is given in Theorem~\ref{thm:FLU}. The argument above allows any subspace $E_2$. Systems of this type appear naturally in Remark~\ref{rem:shear} below. When $E_1$ and $E_2$ are coordinate subspaces, this is the model system considered by Levine \cite[(1.5)]{Levine1996}, in which both components diffuse along the overlap $E_1\cap E_2$.
\end{remark}

\subsection{Limits of the product test-function method}
The next proposition shows that Theorems~\ref{thm:A} and~\ref{thm:B} exhaust what can be obtained from Lemmas~\ref{lem:cutoff} and~\ref{lem:key} with product cut-offs at power-law scales, however anisotropic these scales may be.

\begin{proposition}\label{prop:testlimit}
For $a,b\ge0$, take $R_1=T^{a/2}$ and $R_2=T^{b/2}$ in \eqref{eq:testfn}. Let $e_1(a,b)$ and $e_2(a,b)$ be the exponents of $T$, as $T\to\infty$, in the bounds of Lemma~\ref{lem:cutoff} for $(K_2^{1/q}K_1)^{pq/(pq-1)}$ and $(K_1^{1/p}K_2)^{pq/(pq-1)}$, respectively. Then
\begin{equation*}
\inf_{a,b\ge0}\min\{e_1(a,b),e_2(a,b)\}<0\iff \frac{M+N}{2}<\max\{\alpha,\beta\}\ \ \text{or}\ \ pq<1+\frac2{\min\{M,N\}} .
\end{equation*}
\end{proposition}

\begin{proof}
Write $\bar a=\min\{1,a\}$, $\bar b=\min\{1,b\}$ and $W=1+\frac{aM+bN}{2}$. For $T\ge1$ we have $T^{-1}+R_1^{-2}\simeq T^{-\bar a}$ and $T^{-1}+R_2^{-2}\simeq T^{-\bar b}$. Hence Lemma~\ref{lem:cutoff} and the identity $\frac1{p'q}+\frac1{q'}=\frac{pq-1}{pq}$ give
\begin{equation*}
e_1(a,b)=W-\frac{p\bar b+pq\bar a}{pq-1},\qquad e_2(a,b)=W-\frac{q\bar a+pq\bar b}{pq-1}.
\end{equation*}
For $a\ge1$ both functions increase in $a$, with slope $M/2$, and the same holds in $b$, with slope $N/2$. Therefore the infimum is attained on $[0,1]^2$. On this square $e_1$ and $e_2$ are affine, so the minimum of each is attained at a vertex. At $(0,0)$ both exponents equal $1$. At $(1,1)$ we find $e_1=\frac{M+N}{2}+1-\frac{p(q+1)}{pq-1}=\frac{M+N}{2}-\alpha$ and $e_2=\frac{M+N}{2}-\beta$. At $(1,0)$ we find $e_1=\frac M2+1-\frac{pq}{pq-1}=\frac M2-\frac1{pq-1}$ and $e_2=\frac M2-\frac{q-pq+1}{pq-1}\ge e_1$, since $q-pq+1<1$. At $(0,1)$ we obtain symmetrically $\min\{e_1,e_2\}=e_2=\frac N2-\frac1{pq-1}$. We conclude that the minimum is negative exactly under the stated condition.
\end{proof}

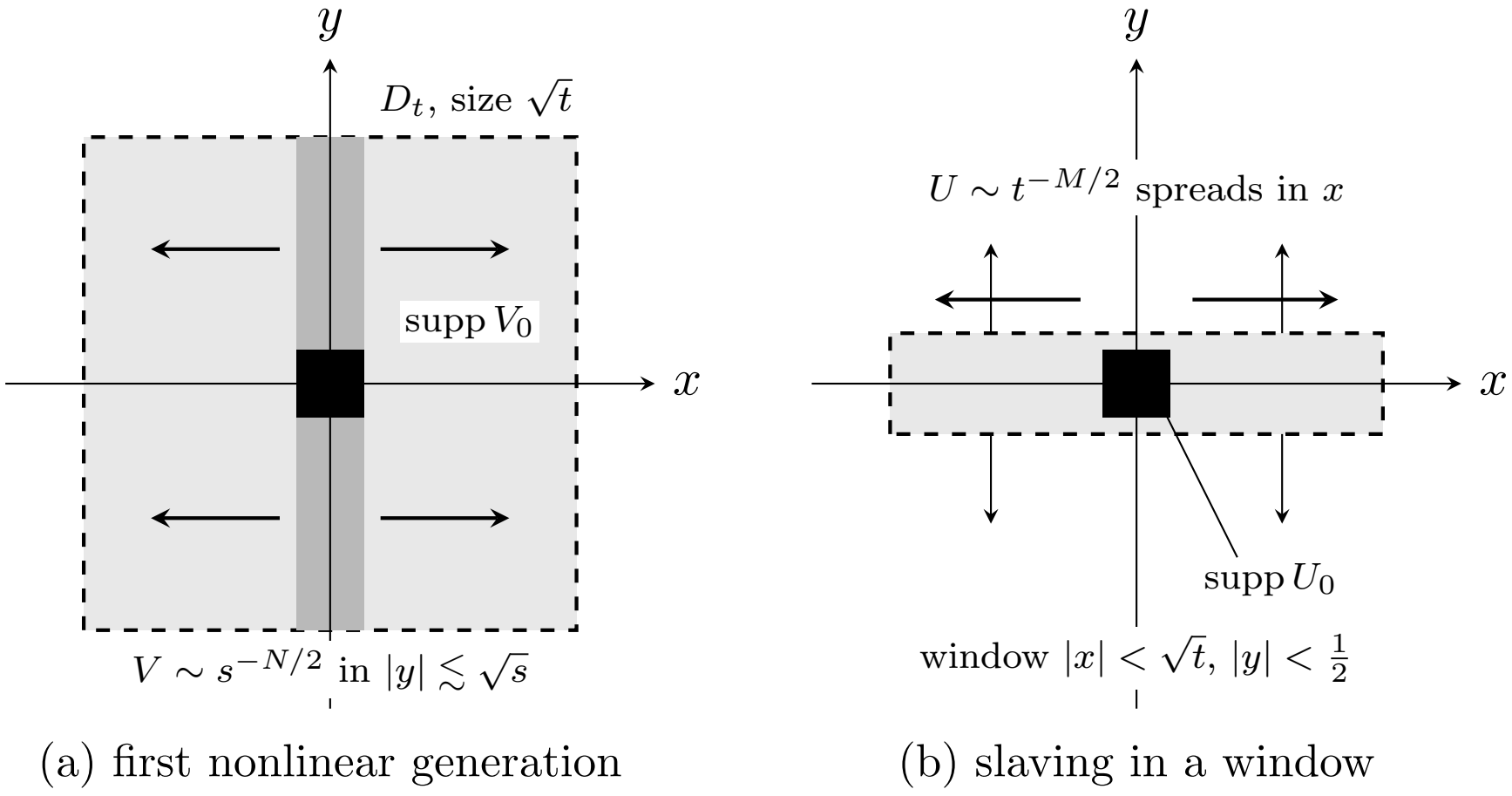
\begin{figure}[htbp]
\centering
\begin{tikzpicture}[scale=0.85,>=stealth]
\begin{scope}
\fill[gray!18] (-2.2,-2.2) rectangle (2.2,2.2);
\draw[dashed,thick] (-2.2,-2.2) rectangle (2.2,2.2);
\fill[gray!55] (-0.3,-2.2) rectangle (0.3,2.2);
\fill[black] (-0.3,-0.3) rectangle (0.3,0.3);
\draw[->] (-2.9,0)--(2.9,0) node[right]{$x$};
\draw[->] (0,-2.9)--(0,2.9) node[above]{$y$};
\draw[->,thick] (0.45,1.2)--(1.6,1.2);
\draw[->,thick] (-0.45,1.2)--(-1.6,1.2);
\draw[->,thick] (0.45,-1.2)--(1.6,-1.2);
\draw[->,thick] (-0.45,-1.2)--(-1.6,-1.2);
\node[font=\scriptsize,fill=white,inner sep=1pt] at (1.25,0.55) {$\operatorname{supp}V_0$};
\node[font=\scriptsize,fill=white,inner sep=1.5pt] at (0,-2.55) {$V\sim s^{-N/2}$ in $|y|\lesssim\sqrt s$};
\node[font=\scriptsize,fill=white,inner sep=1.5pt] at (1.3,2.55) {$D_t$, size $\sqrt t$};
\node[font=\small] at (0,-3.4) {(a) first nonlinear generation};
\end{scope}
\begin{scope}[xshift=7.2cm]
\fill[gray!18] (-2.2,-0.45) rectangle (2.2,0.45);
\draw[dashed,thick] (-2.2,-0.45) rectangle (2.2,0.45);
\fill[black] (-0.3,-0.3) rectangle (0.3,0.3);
\draw[->] (-2.9,0)--(2.9,0) node[right]{$x$};
\draw[->] (0,-2.9)--(0,2.9) node[above]{$y$};
\draw[->,thick] (0.5,0.75)--(1.8,0.75);
\draw[->,thick] (-0.5,0.75)--(-1.8,0.75);
\draw[->,thin] (1.3,0.45)--(1.3,1.25);
\draw[->,thin] (-1.3,0.45)--(-1.3,1.25);
\draw[->,thin] (1.3,-0.45)--(1.3,-1.25);
\draw[->,thin] (-1.3,-0.45)--(-1.3,-1.25);
\node[font=\scriptsize,fill=white,inner sep=1pt] at (1.2,-1.75) {$\operatorname{supp}U_0$};
\draw[thin] (0.25,-0.25)--(0.9,-1.55);
\node[font=\scriptsize,fill=white,inner sep=1.5pt] at (0,1.75) {$U\sim t^{-M/2}$ spreads in $x$};
\node[font=\scriptsize,fill=white,inner sep=1.5pt] at (0,-2.45) {window $|x|<\sqrt t$, $|y|<\frac12$};
\node[font=\small] at (0,-3.4) {(b) slaving in a window};
\end{scope}
\end{tikzpicture}
\caption{The two blow-up mechanisms of Section~\ref{sec:blowup}, drawn for $M=N=1$. (a) The component $V$ spreads only in $y$ and stays in the dark strip $|x|<1$. The source $V^p$ then creates, through $\Sx$, a first generation of $U$ that fills the whole parabolic box $D_t$ (light gray) with amplitude of order $t^{1-M/2-Np/2}$, see \eqref{eq:Ulow}. Kaplan's argument on $D_t$ concludes when this amplitude exceeds $t^{-\alpha}$ (Theorem~\ref{thm:farfield}). (b) The component $U$ spreads only in $x$. In the window $|y|<\frac12$, the component $V$ is permanently regenerated by $U^q$, while its losses through $|y|=\frac12$ (thin arrows) act as a bounded damping. Hence $V$ is slaved to $U$, and $U$ behaves like a solution of a scalar Fujita problem in $\R^M$ with exponent $pq$ (Theorems~\ref{thm:B} and~\ref{thm:Bcrit}).}
\label{fig:geometry}
\end{figure}

At the boundary of these regions the optimal exponent vanishes. For \eqref{eq:regA}, the critical case is recovered by the refinement in the proof of Theorem~\ref{thm:A}, whereas for \eqref{eq:regB} this refinement fails (Remark~\ref{rem:Bcrit}). The reason behind Proposition~\ref{prop:testlimit} is that H\"older's inequality in Lemma~\ref{lem:key} treats $U$ and $V$ as if they were spread uniformly over the support of $\varphi$. In reality, $V^p$ is concentrated near the $x$-support of $V_0$, and $U^q$ near the $y$-support of $U_0$. The next subsection exploits this concentration. Figure~\ref{fig:geometry} illustrates the two mechanisms involved.

\subsection{Beyond product test functions: a Kaplan-type argument}
We now replace the averaging over a box by explicit pointwise lower bounds, which we feed into Lemmas~\ref{lem:ode} and~\ref{lem:average}. We first prove Theorem~\ref{thm:farfield}, which uses the first nonlinear generation on the parabolic box. We then prove Theorem~\ref{thm:Bcrit}, in which the slaving mechanism produces a logarithmic gain, and Kaplan's argument is applied in a window through a doubling procedure.

\begin{proof}[Proof of Theorem~\ref{thm:farfield}]
Suppose that $(U,V)$ is a global mild solution with nontrivial data, and assume first that $\frac N2+\frac M{2p}<\beta$. By Lemma~\ref{lem:positivity} and the restart identity \eqref{eq:restart}, we may replace $(U,V)$ by $(U(t_0+\cdot),V(t_0+\cdot))$ for some $t_0>0$. Hence we may assume that $V_0\ge c_0$ almost everywhere in $B^M_1\times B^N_1$, for some $c_0>0$. All the constants $c_1,c_2,\dots$ below are positive and depend only on $M,N,p,q,c_0$.

\emph{Lower bound for $V$.} For $s\ge1$ and $|y|\le\sqrt s$ we have $(|y|+1)^2\le4s$, and therefore
\begin{equation*}
\Sy(s)\mathbf 1_{B^N_1}(y)\ge|B^N_1|(4\pi s)^{-N/2}e^{-(|y|+1)^2/(4s)}\ge|B^N_1|(4\pi)^{-N/2}e^{-1}s^{-N/2} .
\end{equation*}
Since $V(s)\ge\Sy(s)V_0\ge c_0\mathbf 1_{B^M_1}(x)\,\Sy(s)\mathbf 1_{B^N_1}(y)$ by \eqref{eq:duhamel}, we obtain
\begin{equation}\label{eq:Vlow}
V(x,y,s)\ge c_1s^{-N/2}\qquad\text{for }|x|<1,\ |y|\le\sqrt s,\ s\ge1 .
\end{equation}

\emph{Lower bound for the first generation of $U$.} Let $t\ge4$ and set $D_t:=B^M_{\sqrt t/2}\times B^N_{\sqrt t/2}$. For $s\in[t/4,t/2]$ and $|y|\le\sqrt t/2$ we have $s\ge1$ and $|y|\le\sqrt s$, so that \eqref{eq:Vlow} gives $V(s)^p\ge c_1^ps^{-Np/2}\mathbf 1_{B^M_1}(x)$ whenever $|y|\le\sqrt t/2$. Moreover, for $|x|\le\sqrt t/2$ and $t-s\in[t/2,3t/4]$ we have $|x|+1\le\sqrt t$, because $\sqrt t/2\ge1$. We deduce that
\begin{equation*}
\Sx(t-s)\mathbf 1_{B^M_1}(x)\ge|B^M_1|(4\pi(t-s))^{-M/2}e^{-(|x|+1)^2/(4(t-s))}\ge|B^M_1|(4\pi t)^{-M/2}e^{-1/2}.
\end{equation*}
Keeping only $s\in[t/4,t/2]$ in the first formula of \eqref{eq:duhamel}, and using $s^{-Np/2}\ge(t/2)^{-Np/2}$, we infer that
\begin{equation}\label{eq:Ulow}
U(x,y,t)\ge\int_{t/4}^{t/2}\Sx(t-s)V(s)^p\dd s\ge c_2\,t^{a_1}\qquad\text{for }(x,y)\in D_t,\ t\ge4,\qquad a_1:=1-\frac M2-\frac{Np}2 .
\end{equation}

\emph{Kaplan's argument.} Fix $t\ge4$ and apply Lemma~\ref{lem:average} at time $t$ with $R_1=R_2=\sqrt t/2$. Then $\lambda_1,\lambda_2\le\Lambda:=4\lambda_*/t$, where $\lambda_*:=\max\{\lambda^{(M)},\lambda^{(N)}\}$. Taking $\tau'=0$ in \eqref{eq:average}, using $e^{-\lambda_i(\tau-\sigma)}\ge e^{-\Lambda(\tau-\sigma)}$, and dropping the term $e^{-\lambda_2\tau}g(0)\ge0$, we see that $(f,g)$ satisfies \eqref{eq:odeineq}. Moreover, $\phi\chi$ is a probability density supported in $\overline{D_t}$, so that $f(0)\ge c_2t^{a_1}$ by \eqref{eq:Ulow}. Lemma~\ref{lem:ode} now gives
\begin{equation*}
c_2t^{a_1}\le f(0)<K_*\Lambda^\alpha=K_*(4\lambda_*)^\alpha\,t^{-\alpha},\qquad\text{that is,}\qquad t^{a_1+\alpha}<\frac{K_*(4\lambda_*)^\alpha}{c_2}\quad\text{for all }t\ge4 .
\end{equation*}
However, using $1+\alpha=p\beta$, we find
\begin{equation}\label{eq:a1alpha}
a_1+\alpha=p\beta-\frac M2-\frac{Np}2=p\Big(\beta-\frac N2-\frac M{2p}\Big)>0 ,
\end{equation}
and letting $t\to\infty$ we reach a contradiction.

If $\frac M2+\frac N{2q}<\alpha$, we argue in the same way with the roles of $(U,x,M,p)$ and $(V,y,N,q)$ exchanged. By Lemma~\ref{lem:positivity} we may assume that $U_0\ge c_0$ in $B^M_1\times B^N_1$. As above, we obtain $V(x,y,t)\ge c_2t^{b_1}$ on $D_t$ for $t\ge4$, with $b_1:=1-\frac N2-\frac{Mq}{2}$. The second part of Lemma~\ref{lem:ode} gives $c_2t^{b_1}\le g(0)<K_*(q,p)\Lambda^\beta$, and this contradicts
\begin{equation*}
b_1+\beta=q\alpha-\frac N2-\frac{Mq}2=q\Big(\alpha-\frac M2-\frac N{2q}\Big)>0 .
\end{equation*}
This completes the proof.
\end{proof}

\begin{remark}\label{rem:farfield}
Several comments are in order.

(i) Theorem~\ref{thm:farfield} contains Theorem~\ref{thm:A}. Indeed, if $\frac{M+N}2\le\alpha$, then $\frac M2+\frac N{2q}<\frac{M+N}2\le\alpha$ because $q>1$, and similarly for $\beta$. The test-function proof of Theorem~\ref{thm:A} remains of interest, since it is short and does not rely on positivity.

(ii) There is no contradiction with Proposition~\ref{prop:testlimit}. The proof above does not average $V^p$ over a box. It uses the explicit lower bound \eqref{eq:Ulow} for the first nonlinear generation, which is created by $V^p$ near the $x$-support of $V_0$ and then spread in $x$ by $\Sx$. The linear part $\Sx(t)U_0$ would be useless here, because it remains localized in $y$.

(iii) By \eqref{eq:Gamma}, we have $a_1+\alpha=\Gamma_1/(pq-1)$ and $b_1+\beta=\Gamma_2/(pq-1)$. Indeed, $\Gamma_1=p(q+1)-\frac{(pq-1)(M+pN)}{2}$, which is $(pq-1)$ times the right-hand side of \eqref{eq:a1alpha}, and the computation for $\Gamma_2$ is similar. The same quantities govern the heuristic iteration \eqref{eq:iter} of Appendix~\ref{sec:heur} (Lemma~\ref{lem:iter}). Thus the first nonlinear generation beats the Kaplan threshold exactly when the heuristic iteration diverges.

(iv) When $\max\{M,N\}\le2$, the region of Theorem~\ref{thm:B}, and even its closure $\{pq\le1+2/\min\{M,N\}\}$, is contained in that of Theorem~\ref{thm:farfield}. This follows from the strict inequalities obtained in Remark~\ref{rem:lowdim}. When $M=N$, the same inclusion holds in every dimension. Indeed, the computation in Remark~\ref{rem:BinA} shows that $pq\le1+2/n$ implies $\alpha\ge n(p+1)/2>n$, so that the closed region lies inside that of Theorem~\ref{thm:A}, and hence, by (i), inside that of Theorem~\ref{thm:farfield}. On the contrary, when $\max\{M,N\}\ge3$ and $M\ne N$, the slaving mechanism may dominate (Remark~\ref{rem:M1}).
\end{remark}

\begin{proof}[Proof of Theorem~\ref{thm:Bcrit}]
Suppose that $(U,V)$ is a global mild solution with nontrivial data, and assume that $pq=1+\frac2M$, that is, $\frac{M(pq-1)}2=1$. By Lemma~\ref{lem:positivity} and \eqref{eq:restart}, we may assume that $U_0\ge c_0$ almost everywhere in $B^M_1\times B^N_1$. The constants $c_1,c_2,\dots$ below are positive and depend only on $M,N,p,q,c_0$.

\emph{Lower bound for $U$.} For $s\ge1$, the inequality $(|x|+1)^2\le2|x|^2+2$ gives $\Sx(s)\mathbf 1_{B^M_1}(x)\ge|B^M_1|(4\pi s)^{-M/2}e^{-(|x|^2+1)/(2s)}$. We deduce that
\begin{equation}\label{eq:Ulin}
U(x,y,s)\ge\Sx(s)U_0(x,y)\ge c_1s^{-M/2}e^{-|x|^2/(2s)}\mathbf 1_{B^N_1}(y),\qquad s\ge1 .
\end{equation}

\emph{Slaving of $V$ in a window.} Let $\kappa_N:=\int_{B^N_{1/2}}G^{(N)}_1(w)\dd w>0$. For $0<\tau\le1$ and $|y|\le1/2$, we have $B^N_{1/2}(y)\subset B^N_1$, and the scaling of the heat kernel gives
\begin{equation*}
\Sy(\tau)\mathbf 1_{B^N_1}(y)\ge\int_{B^N_{1/2}}G^{(N)}_\tau(z)\dd z=\int_{B^N_{1/(2\sqrt\tau)}}G^{(N)}_1(w)\dd w\ge\kappa_N .
\end{equation*}
Let $s\ge2$ and $\sigma\in[s-1,s]$. Then $1\le\sigma\le s$ and $\sigma\ge s/2$, so that \eqref{eq:Ulin} gives $U(\sigma)^q\ge c_1^qs^{-Mq/2}e^{-q|x|^2/s}\mathbf 1_{B^N_1}(y)$. Keeping only $\sigma\in[s-1,s]$ in the second formula of \eqref{eq:duhamel}, we obtain
\begin{equation}\label{eq:Vslave}
V(x,y,s)\ge\int_{s-1}^s\Sy(s-\sigma)U(\sigma)^q\dd\sigma\ge c_2\,s^{-Mq/2}e^{-q|x|^2/s}\qquad\text{for }|y|\le\tfrac12,\ s\ge2 .
\end{equation}

\emph{A logarithmic gain for $U$.} We recall the identity $\Sx(\tau)e^{-a|\cdot|^2}(x)=(1+4a\tau)^{-M/2}e^{-a|x|^2/(1+4a\tau)}$ for $a,\tau>0$. Let $t\ge8$, $|x|\le\sqrt t$, $|y|\le\frac12$, and $s\in[2,t/2]$. We apply this identity with $a=pq/s$ and $\tau=t-s$. Since $t/s\ge2$, we have $1+4a\tau\le(1+4pq)\,t/s$. We also have $\frac{a|x|^2}{1+4a\tau}\le\frac{|x|^2}{4(t-s)}\le\frac{|x|^2}{2t}\le\frac12$. Using \eqref{eq:Vslave} and keeping only $s\in[2,t/2]$ in the first formula of \eqref{eq:duhamel}, we get
\begin{equation*}
U(x,y,t)\ge c_2^p\int_2^{t/2}s^{-\frac{Mpq}2}\big(\Sx(t-s)e^{-pq|\cdot|^2/s}\big)(x)\dd s\ge c_3\,t^{-M/2}\int_2^{t/2}s^{-\frac{M(pq-1)}2}\dd s .
\end{equation*}
Since $M(pq-1)/2=1$, we conclude that
\begin{equation}\label{eq:Ulog}
U(x,y,t)\ge c_3\,t^{-M/2}\log\frac t4\qquad\text{for }|x|\le\sqrt t,\ |y|\le\tfrac12,\ t\ge8 .
\end{equation}

\emph{Kaplan's argument in a window.} Fix $t\ge8$, and apply Lemma~\ref{lem:average} at time $t$ with $R_1=\sqrt t$ and $R_2=\frac12$. We write $\lambda:=\lambda_1=\lambda^{(M)}/t$ and $\mu:=\lambda_2=4\lambda^{(N)}$. We take $t$ so large that $\lambda\le\min\{1,\mu\}$. By \eqref{eq:Ulog}, we have
\begin{equation*}
f(0)\ge A_0:=c_3\,t^{-M/2}\log\frac t4 .
\end{equation*}
First, \eqref{eq:average} without its integral term gives $f(\tau)\ge e^{-\lambda(\tau-\tau')}f(\tau')$ for $\tau\ge\tau'\ge0$, so that $\hat F(\tau):=e^{\lambda\tau}f(\tau)$ is nondecreasing. Next, for $\tau\ge1$ the second inequality in \eqref{eq:average} with $\tau'=\tau-1$ gives
\begin{equation*}
g(\tau)\ge\int_{\tau-1}^\tau e^{-\mu(\tau-\sigma)}f(\sigma)^q\dd\sigma\ge e^{-\mu}\int_{\tau-1}^{\tau}\big(e^{-\lambda(\sigma-\tau+1)}f(\tau-1)\big)^q\dd\sigma\ge c_4f(\tau-1)^q,
\end{equation*}
with $c_4:=e^{-\mu-q}$. Let $T_1:=1/\lambda=t/\lambda^{(M)}$. For $1\le\tau'\le\tau\le T_1$, the first inequality in \eqref{eq:average}, multiplied by $e^{\lambda\tau}$, yields
\begin{equation*}
\hat F(\tau)\ge\hat F(\tau')+c_4^p\int_{\tau'}^\tau e^{\lambda\sigma-pq\lambda(\sigma-1)}\hat F(\sigma-1)^{pq}\dd\sigma\ge\hat F(\tau')+c_5\int_{\tau'}^\tau\hat F(\sigma-1)^{pq}\dd\sigma,
\end{equation*}
where $c_5:=c_4^pe^{1-pq}$. Here we used $\lambda\sigma-pq\lambda(\sigma-1)\ge-(pq-1)\lambda\sigma\ge1-pq$ for $\sigma\le T_1$.

We now show that $\hat F$ doubles in a controlled time. Let $A\ge A_0$ and $\tau_0\ge0$ satisfy $\hat F(\tau_0)\ge A$, put $\delta:=A^{1-pq}/c_5$, and assume that $\tau_0+1+\delta\le T_1$. Since $\hat F$ is nondecreasing, we have $\hat F(\sigma-1)\ge A$ for $\sigma\ge\tau_0+1$. Applying the last inequality with $\tau'=\tau_0+1$ and $\tau=\tau_0+1+\delta$, we get $\hat F(\tau_0+1+\delta)\ge A+c_5\delta A^{pq}=2A$. Starting from $\tau_0=0$ and $A=A_0$, and iterating $k$ times, we obtain $\hat F(\tau_k)\ge2^kA_0$ at the time
\begin{equation*}
\tau_k=\sum_{j=0}^{k-1}\Big(1+\frac{(2^jA_0)^{1-pq}}{c_5}\Big)\le k+\frac{A_0^{1-pq}}{c_5(1-2^{1-pq})},
\end{equation*}
provided that $\tau_k\le T_1$. Let $L:=eK_*\mu^\alpha$, with $K_*=K_*(p,q)$ from Lemma~\ref{lem:ode}, and let $k$ be the smallest nonnegative integer with $2^kA_0\ge L$. Then $k\le1+\log_2^+(L/A_0)=O(\log t)$, since $A_0^{-1}\le c_3^{-1}t^{M/2}$ for $t\ge8$. We also have $A_0^{1-pq}=c_3^{-2/M}\,t\,(\log\frac t4)^{-2/M}$, because $pq-1=2/M$. We infer that
\begin{equation*}
\tau_k\le C\log t+C\,t\Big(\log\frac t4\Big)^{-2/M}\le\frac{t}{\lambda^{(M)}}=T_1
\end{equation*}
for $t$ large enough, which we assume from now on. Since every intermediate time $\tau_j$, $j\le k$, is at most $\tau_k$, the doubling step was legitimate at each stage. We obtain $f(\tau_k)=e^{-\lambda\tau_k}\hat F(\tau_k)\ge e^{-1}L=K_*\mu^\alpha$.

Finally, we restart at $\tau_k$. The functions $F(\tau):=f(\tau_k+\tau)$ and $G(\tau):=g(\tau_k+\tau)$ satisfy \eqref{eq:odeineq} with $\Lambda:=\mu$. This follows from \eqref{eq:average} with $\tau'=\tau_k$, from $\lambda\le\mu$, and from dropping the nonnegative term $e^{-\mu\tau}g(\tau_k)$. Lemma~\ref{lem:ode} gives $F(0)<K_*\mu^\alpha$, which contradicts $F(0)=f(\tau_k)\ge K_*\mu^\alpha$.

If $pq=1+\frac2N$, the same argument applies with the roles of $(U,x,M,p)$ and $(V,y,N,q)$ exchanged. One starts from $V_0\ge c_0$, uses a window of fixed size in $x$ and of size $\sqrt t$ in $y$, and concludes with the second part of Lemma~\ref{lem:ode}.
\end{proof}

The argument also gives a second proof of Theorem~\ref{thm:B}. Indeed, if $pq<1+2/M$, the linear lower bound \eqref{eq:Ulin} alone gives $f(0)\ge A_0:=c\,t^{-M/2}$ in the window. In this case, $A_0^{1-pq}=c'\,t^{M(pq-1)/2}$ is much smaller than $T_1=t/\lambda^{(M)}$, and the doubling argument applies without any logarithmic gain.

\subsection{The critical curves \texorpdfstring{$\Gamma_1=0$ and $\Gamma_2=0$}{Gamma1=0 and Gamma2=0}}
On the curve $\Gamma_1=0$, the lower bound \eqref{eq:Ulow} is exactly of order $t^{-\alpha}$, by \eqref{eq:a1alpha} and Remark~\ref{rem:farfield}(iii), and Lemma~\ref{lem:ode} gives no contradiction. We therefore follow the solution through two more nonlinear generations. The first generation of $U$ is not only present on the parabolic box. It also has a power-law tail in $y$, which is created at the times $s\ge|y|^2$ at which $V$ has reached the point $y$. This tail is transferred to the second generation of $V$, which then acquires a tail in $x$. When $\Gamma_1=0$, the latter is exactly such that $V^p$ fails to be integrable in $x$ at the diffusive scale, and this produces the logarithm. We write $|\mathbb S^{d-1}|$ for the surface measure of the unit sphere of $\R^d$, with $|\mathbb S^0|=2$, and $D_t:=B^M_{\sqrt t/2}\times B^N_{\sqrt t/2}$ as in the proof of Theorem~\ref{thm:farfield}.

\begin{lemma}\label{lem:generations}
Let $(U,V)$ be a mild solution of \eqref{eq:system} on $(0,T)$, {where $0<T\le\infty$}, such that $V_0\ge c_0$ almost everywhere in $B^M_1\times B^N_1$, for some $c_0>0$, and put $e:=1+\theta_U-\frac{Mq}2$. There exists $c>0$, depending only on $M,N,p,q$, such that the following bounds hold with {$c_1:=c\,c_0^p$, $c_2:=c\,c_0^{pq}$ and $c_3:=c\,c_0^{p^2q}$}, for almost every $(x,y)$ in the indicated sets {and for $s,t<T$}:
\begin{align}
U(x,y,s)&\ge c_1\,s^{-M/2}(1+|y|)^{2-Np} &&\text{if } |x|\le\sqrt s,\ |y|\le\tfrac{\sqrt s}2,\ s\ge4,\label{eq:gen1}\\
V(x,y,t)&\ge c_2\,t^{-N/2}|x|^{2e} &&\text{if } 2\le|x|\le\tfrac{\sqrt t}2,\ |y|\le\sqrt t,\ t\ge16,\label{eq:gen2}\\
U(x,y,t)&\ge c_3\,t^{1-\frac M2-\frac{Np}2}\int_{\{2\le|\xi|\le\sqrt t/4\}}|\xi|^{2ep}\dd\xi &&\text{if } (x,y)\in D_t,\ t\ge64.\label{eq:gen3}
\end{align}
\end{lemma}

\begin{proof}
The constants $c$ below are positive and depend only on $M,N,p,q$. The derivation of \eqref{eq:Vlow} in the proof of Theorem~\ref{thm:farfield} used only the second formula in \eqref{eq:duhamel} and the assumption $V_0\ge c_0$ in $B^M_1\times B^N_1$. Hence $V(x,y,\sigma)\ge c\,c_0\,\sigma^{-N/2}$ for $|x|<1$, $|y|\le\sqrt\sigma$ and $1\le\sigma<T$.

We first prove \eqref{eq:gen1}. Let $s\ge4$, $|x|\le\sqrt s$ and $|y|\le\sqrt s/2$, and set $\sigma_0:=\max\{1,|y|^2\}$, so that $2\sigma_0\le s/2$. For $\sigma\in[\sigma_0,2\sigma_0]$ we have $\sigma\ge1$ and $|y|\le\sqrt\sigma$, whence $V(\sigma)^p\ge c\,c_0^p\,\sigma^{-Np/2}\mathbf 1_{B^M_1}(x)$ at the points $(\cdot,y)$. Moreover $s-\sigma\in[s/2,s]$ and $(|x|+1)^2\le4s$, so that $\Sx(s-\sigma)\mathbf 1_{B^M_1}(x)\ge|B^M_1|(4\pi s)^{-M/2}e^{-2}$. Keeping only $\sigma\in[\sigma_0,2\sigma_0]$ in the first formula of \eqref{eq:duhamel}, we obtain
\begin{equation*}
U(x,y,s)\ge c\,c_0^p\,s^{-M/2}\int_{\sigma_0}^{2\sigma_0}\sigma^{-Np/2}\dd\sigma\ge c\,c_0^p\,s^{-M/2}\sigma_0^{1-Np/2}.
\end{equation*}
Since $\sigma_0\le(1+|y|)^2\le4\sigma_0$, this gives \eqref{eq:gen1}, whatever the sign of $2-Np$.

Next, let $t\ge16$, $2\le|x|\le\sqrt t/2$ and $|y|\le\sqrt t$. For $s\in[|x|^2,2|x|^2]$ we have $4\le s\le t/2$ and $|x|\le\sqrt s$. By \eqref{eq:gen1}, $U(x,y',s)^q\ge c_1^q\,s^{-Mq/2}(1+|y'|)^{q(2-Np)}$ for $|y'|\le\sqrt s/2$. We keep only the annulus $A_s:=\{\sqrt s/4\le|y'|\le\sqrt s/2\}$, on which $\sqrt s/4\le1+|y'|\le\sqrt s$, so that $(1+|y'|)^{q(2-Np)}\ge c\,s^{q(2-Np)/2}$. Since $t-s\in[t/2,t]$ and $|y|+\sqrt s/2\le\frac32\sqrt t$, the heat kernel satisfies $G^{(N)}_{t-s}(y-y')\ge(4\pi t)^{-N/2}e^{-9/8}$ for $y'\in A_s$. Recalling that $N+q(2-Np)=2\theta_U$, we infer that
\begin{equation*}
\Sy(t-s)U(s)^q(x,y)\ge c\,c_1^q\,t^{-N/2}s^{-Mq/2}s^{q(2-Np)/2}|A_s|\ge c\,c_1^q\,t^{-N/2}s^{\theta_U-\frac{Mq}2}.
\end{equation*}
Keeping only $s\in[|x|^2,2|x|^2]$ in the second formula of \eqref{eq:duhamel}, we arrive at
\begin{equation*}
V(x,y,t)\ge c\,c_1^q\,t^{-N/2}\int_{|x|^2}^{2|x|^2}s^{\theta_U-\frac{Mq}2}\dd s\ge c\,c_1^q\,t^{-N/2}|x|^{2(1+\theta_U-\frac{Mq}2)},
\end{equation*}
which is \eqref{eq:gen2}, since $c_1^q$ is a multiple of $c_0^{pq}$.

Finally, let $t\ge64$ and $(x,y)\in D_t$. For $s\in[t/4,t/2]$ we have $s\ge16$, $|y|\le\sqrt t/2\le\sqrt s$ and $\sqrt t/4\le\sqrt s/2$. Hence \eqref{eq:gen2} gives $V(x',y,s)^p\ge c_2^p\,t^{-Np/2}|x'|^{2ep}$ for $2\le|x'|\le\sqrt t/4$. Moreover $t-s\in[t/2,3t/4]$ and $|x-x'|\le\frac34\sqrt t$ for such $x'$, so that $G^{(M)}_{t-s}(x-x')\ge(4\pi t)^{-M/2}e^{-9/32}$. We deduce that
\begin{equation*}
\Sx(t-s)V(s)^p(x,y)\ge c\,c_2^p\,t^{-\frac M2-\frac{Np}2}\int_{\{2\le|\xi|\le\sqrt t/4\}}|\xi|^{2ep}\dd\xi ,
\end{equation*}
and \eqref{eq:gen3} follows by keeping only $s\in[t/4,t/2]$ in the first formula of \eqref{eq:duhamel}, since $c_2^p$ is a multiple of $c_0^{p^2q}$.
\end{proof}

\begin{proof}[Proof of Theorem~\ref{thm:critical}]
Suppose that $(U,V)$ is a global mild solution with nontrivial data, and assume first that $\Gamma_1=0$. By Lemma~\ref{lem:positivity} and \eqref{eq:restart}, we may assume that $V_0\ge c_0$ almost everywhere in $B^M_1\times B^N_1$, for some $c_0>0$. With $e$ as in Lemma~\ref{lem:generations}, the definitions \eqref{eq:Gamma} give
\begin{equation*}
2ep+M=2p\,\theta_U+2p-M(pq-1)=2p\,\theta_U+2\theta_V=2\Gamma_1=0 .
\end{equation*}
It follows that the integral in \eqref{eq:gen3} equals $\int_{\{2\le|\xi|\le\sqrt t/4\}}|\xi|^{-M}\dd\xi=|\mathbb S^{M-1}|\log\frac{\sqrt t}8$. In addition, $1-\frac M2-\frac{Np}2=a_1=-\alpha$, by \eqref{eq:a1alpha} and $\Gamma_1=0$. We conclude that
\begin{equation}\label{eq:Ucrit}
U(x,y,t)\ge c_4\,t^{-\alpha}\log t\qquad\text{for }(x,y)\in D_t,\ t\ge t_0,
\end{equation}
for some $c_4>0$ and $t_0\ge64$. We now argue exactly as in the proof of Theorem~\ref{thm:farfield}. Applying Lemma~\ref{lem:average} at time $t\ge t_0$ with $R_1=R_2=\sqrt t/2$, and then Lemma~\ref{lem:ode} with $\Lambda=4\lambda_*/t$, we get
\begin{equation*}
c_4\,t^{-\alpha}\log t\le f(0)<K_*(4\lambda_*)^\alpha\,t^{-\alpha}\qquad\text{for all }t\ge t_0,
\end{equation*}
which is impossible for $t$ large.

If $\Gamma_2=0$, we exchange the roles of $(U,x,M,p,\theta_U)$ and $(V,y,N,q,\theta_V)$, which exchanges $\Gamma_1$ and $\Gamma_2$. Starting from $U_0\ge c_0$ in $B^M_1\times B^N_1$, the same three steps give $V(x,y,t)\ge c\,t^{1-\frac N2-\frac{Mq}2}\log t=c\,t^{-\beta}\log t$ on $D_t$ for $t$ large, and the second part of Lemma~\ref{lem:ode} gives a contradiction.
\end{proof}

\begin{remark}\label{rem:critical}
(i) Lemma~\ref{lem:generations} holds without any sign condition on $\theta_U$ or $\Gamma_1$. If $\Gamma_1>0$, it gives $U\ge c\,t^{a_1+\Gamma_1}$ on $D_t$, which improves \eqref{eq:Ulow}. In the language of Heuristic~\ref{heur:reduced}, the exponent $2e$ is the tail exponent of $P_V$. Accordingly, $\int_{\{|x|<\sqrt t\}}P_V^p\dd x$ grows like $t^{(2ep+M)/2}=t^{\Gamma_1}$, which is the value $E_V=\theta_V+p\,\theta_U=\Gamma_1$ produced by one step of the iteration \eqref{eq:iter} when $\theta_U>0$.

(ii) The proof does not distinguish between the cases $\theta_U>0$, $\theta_U=0$ and $\theta_U<0$. In particular, it covers the doubly critical point $\theta_U=\theta_V=0$, where $\Gamma_1=\Gamma_2=0$. When $M=N=n$ and $p=q$, this is the point $p=q=p_c(n)$ of Appendix~\ref{sec:heur}.

(iii) Again there is no contradiction with Proposition~\ref{prop:testlimit}. The logarithm in \eqref{eq:Ucrit} comes from the scales $1\ll|x|\ll\sqrt t$, which contribute equally to the integral in \eqref{eq:gen3}, and a single product cut-off cannot see this structure.
\end{remark}

\begin{proof}[Proof of Corollary~\ref{cor:blowup}]
If $pq<1+2/\min\{M,N\}$, we apply Theorem~\ref{thm:B}. If $pq=1+2/\min\{M,N\}$, we apply Theorem~\ref{thm:Bcrit}. If $\Gamma_1>0$ or $\Gamma_2>0$, we apply Theorem~\ref{thm:farfield}, and if $\Gamma_1=0$ or $\Gamma_2=0$, we apply Theorem~\ref{thm:critical}. By \eqref{eq:Gamma}, these cases exhaust \eqref{eq:conj-intro}.
\end{proof}

The mechanisms behind Corollary~\ref{cor:blowup} can be described in a unified way. In each case, a pointwise lower bound for one component on a suitable region is fed into Lemma~\ref{lem:average}, and blow-up follows as soon as this lower bound beats the Kaplan threshold of the region.

For the slaving mechanism, the region is the window $\{|x|<\sqrt t,\ |y|<\frac12\}$. The threshold is then the amplitude $t^{-1/(pq-1)}$ above which the doubling argument in the proof of Theorem~\ref{thm:Bcrit} reaches a size of order one before the time $t/\lambda^{(M)}$. The linear part of $U$ is of order $t^{-M/2}$ in this window, by \eqref{eq:Ulin}, and it beats the threshold exactly when $pq<1+\frac2M$ (Theorem~\ref{thm:B}). When $pq=1+\frac2M$, the two orders coincide, and the logarithmic factor in \eqref{eq:Ulog} is exactly what is needed (Theorem~\ref{thm:Bcrit}). Exchanging the roles of $(U,x,M,p)$ and $(V,y,N,q)$ gives the conditions $pq<1+\frac2N$ and $pq=1+\frac2N$.

For the far-field mechanisms, the region is the parabolic box $D_t$, and Lemma~\ref{lem:ode} with $\Lambda\simeq1/t$ gives the thresholds $t^{-\alpha}$ for $U$ and $t^{-\beta}$ for $V$. On $D_t$, the first nonlinear generation of $U$ is of order $t^{1-\frac M2-\frac{Np}2}$, by \eqref{eq:Ulow}, and that of $V$ is of order $t^{1-\frac N2-\frac{Mq}2}$. By Remark~\ref{rem:farfield}(iii), they beat the thresholds exactly when $\Gamma_1>0$ and $\Gamma_2>0$, respectively (Theorem~\ref{thm:farfield}). On the curves $\Gamma_1=0$ and $\Gamma_2=0$, the third nonlinear generations carry an additional logarithmic factor, see \eqref{eq:Ucrit}, and this factor is again exactly what is needed (Theorem~\ref{thm:critical}).

\section{Global existence and the critical curve}\label{sec:global}

This section is devoted to global existence and to the identification of the critical curve. We prove Theorem~\ref{thm:E}, for small localized data, by comparison with explicit envelopes. The proofs of Theorem~\ref{thm:C}, for small data in $X$, and of Theorem~\ref{thm:D}, which uses simpler envelopes in a smaller region, are given in Appendix~\ref{app:proofs}. Next, we show by means of diagonal data that the localization cannot be dropped in general (Proposition~\ref{prop:diagonal}). Finally, we combine these results with those of Section~\ref{sec:blowup} and prove Corollaries~\ref{cor:curve}, \ref{cor:sharp}, \ref{cor:diag} and~\ref{cor:levine}.

\subsection{Two elementary estimates}
The proofs of Theorems~\ref{thm:D} and~\ref{thm:E} are comparison arguments with explicit envelopes. They rely on two elementary estimates, which we prove first. In the first one, the heat semigroup acts on a power-law weight.

\begin{lemma}\label{lem:heatpower}
Let $d\ge1$ and $m>d$, and put $h(\xi):=(1+|\xi|)^{-m}$ for $\xi\in\R^d$. There exists $C=C(d,m)$ such that, for all $\tau>0$ and $\xi\in\R^d$,
\begin{equation*}
\big(e^{\tau\Delta}h\big)(\xi)\le C(1+\tau)^{-d/2}\Big(1+\frac{|\xi|^2}{1+\tau}\Big)^{-m/2}.
\end{equation*}
\end{lemma}

\begin{proof}
Up to a constant factor, the right-hand side equals $(1+\tau)^{-d/2}$ if $|\xi|^2\le1+\tau$, and $(1+\tau)^{(m-d)/2}|\xi|^{-m}$ if $|\xi|^2\ge1+\tau$. Since $0\le h\le1$ and $h\in L^1(\R^d)$, we have $e^{\tau\Delta}h\le\min\{1,(4\pi\tau)^{-d/2}\|h\|_{L^1}\}\le C(1+\tau)^{-d/2}$, which settles the case $|\xi|^2\le1+\tau$. Assume now that $|\xi|^2\ge1+\tau$, so that $|\xi|\ge1$. We split the convolution integral according to whether $|\eta|\ge|\xi|/2$ or $|\eta|<|\xi|/2$. In the first region $h(\eta)\le(1+|\xi|/2)^{-m}\le2^m|\xi|^{-m}$, and since the heat kernel has integral one, this region contributes at most $2^m|\xi|^{-m}\le2^m(1+\tau)^{(m-d)/2}|\xi|^{-m}$. In the second region $|\xi-\eta|>|\xi|/2$, so that, with $r:=|\xi|^2/(16\tau)$,
\begin{equation*}
G^{(d)}_\tau(\xi-\eta)\le(4\pi\tau)^{-d/2}e^{-r}\le C\tau^{-d/2}r^{-m/2}=C\tau^{(m-d)/2}|\xi|^{-m}.
\end{equation*}
Hence this region contributes at most $C\|h\|_{L^1}(1+\tau)^{(m-d)/2}|\xi|^{-m}$, and the proof is complete.
\end{proof}

The second estimate concerns a time integral that appears repeatedly below.

\begin{lemma}\label{lem:timeint}
Let $d\ge1$, $c>1$ and $\ell>c-1$. There exists $C=C(c,\ell)$ such that, for all $t>0$ and $z\in\R^d$,
\begin{equation*}
\int_0^t(1+s)^{-c}\Big(1+\frac{|z|^2}{1+s}\Big)^{-\ell}\dd s\le C(1+|z|)^{2-2c}.
\end{equation*}
\end{lemma}

\begin{proof}
If $|z|\le1$, the integral is at most $\int_0^\infty(1+s)^{-c}\dd s=\frac1{c-1}$, and $(1+|z|)^{2-2c}\ge2^{2-2c}$. If $|z|\ge1$, we split the integral at $1+s=|z|^2$. For $1+s\le|z|^2$ the integrand is at most $(1+s)^{\ell-c}|z|^{-2\ell}$, and since $\ell-c>-1$, this part is at most $C|z|^{2(\ell-c+1)}|z|^{-2\ell}=C|z|^{2-2c}$. For $1+s\ge|z|^2$ the integrand is at most $(1+s)^{-c}$, and this part is at most $\frac1{c-1}|z|^{2-2c}$. Since $|z|\ge\frac12(1+|z|)$, the claim follows.
\end{proof}

\subsection{Heavy tails and the near field: proof of Theorem~\ref{thm:E}}\label{subsec:E}
We now prove Theorem~\ref{thm:E}. The method is a comparison with explicit envelopes, as for Theorem~\ref{thm:D} (Appendix~\ref{app:proofs}). Here each envelope consists of two terms, and the fixed tail of one of the components is cut off at the diffusive scale. We need four more elementary estimates. As before we write $T=1+t$ and $S=1+s$, and for a real number $r$ we put $r_+:=\max\{r,0\}$. The first estimate is a scaled version of Lemma~\ref{lem:heatpower}.

\begin{lemma}\label{lem:heatscaled}
Let $d\ge1$ and $r>d/2$. There exists $C=C(d,r)$ such that, for all $S>0$, $\tau\ge0$ and $\xi\in\R^d$,
\begin{equation*}
\Big(e^{\tau\Delta}\Big(1+\frac{|\cdot|^2}{S}\Big)^{-r}\Big)(\xi)\le C\Big(\frac{S}{S+\tau}\Big)^{d/2}\Big(1+\frac{|\xi|^2}{S+\tau}\Big)^{-r}.
\end{equation*}
\end{lemma}

\begin{proof}
Put $h(\eta):=(1+|\eta|)^{-2r}$. Since $(1+|\eta|)^2\le2(1+|\eta|^2)$, we have $(1+|\eta|^2)^{-r}\le2^rh(\eta)$. By the scaling of the heat kernel, $e^{\tau\Delta}[g(\cdot/\sqrt S)](\xi)=(e^{(\tau/S)\Delta}g)(\xi/\sqrt S)$ for every bounded function $g$. Lemma~\ref{lem:heatpower} with $m=2r>d$ then gives
\begin{equation*}
\big(e^{(\tau/S)\Delta}h\big)\Big(\frac{\xi}{\sqrt S}\Big)\le C\Big(1+\frac\tau S\Big)^{-d/2}\Big(1+\frac{|\xi|^2/S}{1+\tau/S}\Big)^{-r},
\end{equation*}
which is the claim.
\end{proof}

In the second estimate, the heat semigroup acts on a power-law weight that may fail to be integrable and that is cut off at the scale $\sqrt S$. Two regimes appear. For long times the mass of the weight has spread, whereas for short times the weight is essentially preserved.

\begin{lemma}\label{lem:heatmixed}
Let $d\ge1$, $a\ge0$ and $b\ge0$ with $a\neq d$ and $a+2b>d$, and for $S\ge1$ put
\begin{equation*}
f_S(\xi):=(1+|\xi|)^{-a}\Big(1+\frac{|\xi|^2}{S}\Big)^{-b},\qquad\xi\in\R^d .
\end{equation*}
There exists $C=C(d,a,b)$ such that, for all $S\ge1$, $\tau\ge0$ and $\xi\in\R^d$, the following hold.
\begin{enumerate}
\item[(i)] If $1+\tau\ge S$, then
\begin{equation*}
\big(e^{\tau\Delta}f_S\big)(\xi)\le C\,S^{\frac{(d-a)_+}2}(1+\tau)^{-\frac d2}\Big(1+\frac{|\xi|^2}{1+\tau}\Big)^{-(\frac a2+b)}.
\end{equation*}
\item[(ii)] If $\tau\le S$, then
\begin{equation*}
\big(e^{\tau\Delta}f_S\big)(\xi)\le C\,(1+\tau)^{\frac{(a-d)_+}2}\big(1+\tau+|\xi|^2\big)^{-\frac a2}\Big(1+\frac{|\xi|^2}{S}\Big)^{-b}.
\end{equation*}
\end{enumerate}
\end{lemma}

\begin{proof}
We first record three facts. Clearly $0\le f_S\le1$. Next,
\begin{equation}\label{eq:massfS}
\|f_S\|_{L^1(\R^d)}\le C\,S^{\frac{(d-a)_+}2}.
\end{equation}
If $a>d$, this follows from $f_S\le(1+|\xi|)^{-a}$. If $a<d$, we use $f_S(\xi)\le|\xi|^{-a}$ for $|\xi|\le\sqrt S$ and $f_S(\xi)\le S^b|\xi|^{-a-2b}$ for $|\xi|>\sqrt S$, together with $a+2b>d$. Finally, if $\tau>0$ and $|\eta|<|\xi|/2$, then $|\xi-\eta|>|\xi|/2$, and therefore, for every $k\ge0$,
\begin{equation}\label{eq:gausstail}
G^{(d)}_\tau(\xi-\eta)\le(4\pi\tau)^{-\frac d2}e^{-\frac{|\xi|^2}{16\tau}}\le C_k\,\tau^{-\frac d2}\Big(\frac{\tau}{|\xi|^2}\Big)^{k}.
\end{equation}
The statements are obvious for $\tau=0$, so we assume that $\tau>0$.

We prove (i). Let $1+\tau\ge S$, and assume first that $|\xi|^2\le1+\tau$. If $\tau\ge1$, then $e^{\tau\Delta}f_S\le(4\pi\tau)^{-d/2}\|f_S\|_{L^1}\le C\,S^{(d-a)_+/2}(1+\tau)^{-d/2}$ by \eqref{eq:massfS}. If $\tau<1$, then $e^{\tau\Delta}f_S\le1\le2^{d/2}(1+\tau)^{-d/2}$. In both cases the claim follows, since the last factor in (i) is at least $2^{-(a/2+b)}$. Assume now that $|\xi|^2>1+\tau$, so that $|\xi|>1$ and $|\xi|^2>S$. We split the convolution integral according to whether $|\eta|\ge|\xi|/2$ or $|\eta|<|\xi|/2$. In the first region, $f_S(\eta)\le S^b|\eta|^{-a-2b}\le2^{a+2b}S^b|\xi|^{-a-2b}$, and the heat kernel has integral one. In the second region we use \eqref{eq:gausstail} with $k=\frac a2+b$ and \eqref{eq:massfS}. We obtain
\begin{equation*}
\big(e^{\tau\Delta}f_S\big)(\xi)\le C\Big(S^b+S^{\frac{(d-a)_+}2}\tau^{\frac{a+2b-d}2}\Big)|\xi|^{-a-2b}.
\end{equation*}
Since $a+2b>d$ and $S\le1+\tau$, we have $S^b=S^{\frac{d-a}2}S^{\frac{a+2b-d}2}\le S^{\frac{(d-a)_+}2}(1+\tau)^{\frac{a+2b-d}2}$. We infer that the right-hand side is at most $C\,S^{(d-a)_+/2}(1+\tau)^{(a+2b-d)/2}|\xi|^{-a-2b}$, and (i) follows from $1+|\xi|^2/(1+\tau)\le2|\xi|^2/(1+\tau)$.

We turn to (ii), and we begin with the estimate
\begin{equation}\label{eq:heatsub}
\big(e^{\tau\Delta}(1+|\cdot|)^{-a}\big)(\xi)\le C\,(1+\tau)^{\frac{(a-d)_+}2}\big(1+\tau+|\xi|^2\big)^{-\frac a2},\qquad\tau>0 .
\end{equation}
If $a>d$, this is Lemma~\ref{lem:heatpower} with $m=a$. Let $a<d$. The left-hand side is at most $1$. We also have $(1+|\eta|)^{-a}\le|\eta|^{-a}$, and, by scaling, $e^{\tau\Delta}|\cdot|^{-a}(\xi)=\tau^{-a/2}(e^{\Delta}|\cdot|^{-a})(\xi/\sqrt\tau)$, where $e^{\Delta}|\cdot|^{-a}$ is bounded because $|\cdot|^{-a}\in L^1+L^\infty$. Hence the left-hand side of \eqref{eq:heatsub} is at most $C(1+\tau)^{-a/2}$, which settles the case $|\xi|^2\le1+\tau$. If $|\xi|^2>1+\tau$, we split as above. The region $|\eta|\ge|\xi|/2$ contributes at most $2^a|\xi|^{-a}$. In the region $|\eta|<|\xi|/2$ we use the first inequality in \eqref{eq:gausstail} and $\int_{\{|\eta|<|\xi|/2\}}|\eta|^{-a}\dd\eta=C|\xi|^{d-a}$. This region contributes at most $C(|\xi|^2/\tau)^{d/2}e^{-|\xi|^2/(16\tau)}|\xi|^{-a}\le C|\xi|^{-a}$. Since $1+\tau+|\xi|^2\le2|\xi|^2$, this proves \eqref{eq:heatsub}.

Let now $\tau\le S$. If $|\xi|^2\le S$, then (ii) follows from $f_S\le(1+|\cdot|)^{-a}$ and \eqref{eq:heatsub}, since the last factor in (ii) is at least $2^{-b}$. Assume that $|\xi|^2>S$, so that $|\xi|>1$ and $\tau<|\xi|^2$. In the region $|\eta|\ge|\xi|/2$ we have $f_S(\eta)\le S^b|\eta|^{-a-2b}\le C|\xi|^{-a}(S/|\xi|^2)^b$. In the region $|\eta|<|\xi|/2$ we use \eqref{eq:gausstail} with $k=b+\frac12\max\{a,d\}$ and \eqref{eq:massfS}. Since $\max\{a,d\}-d=(a-d)_+$ and $\max\{a,d\}=a+(d-a)_+$, this region contributes at most
\begin{equation*}
C\,S^{\frac{(d-a)_+}2}\tau^{b+\frac{(a-d)_+}2}|\xi|^{-2b-a-(d-a)_+}\le C\,(1+\tau)^{\frac{(a-d)_+}2}|\xi|^{-a}\Big(\frac{S}{|\xi|^2}\Big)^{b},
\end{equation*}
where we used $\tau\le S$ and $S<|\xi|^2$. Altogether, $(e^{\tau\Delta}f_S)(\xi)\le C(1+\tau)^{(a-d)_+/2}|\xi|^{-a}(S/|\xi|^2)^b$, and (ii) follows from $1+\tau+|\xi|^2\le3|\xi|^2$ and $1+|\xi|^2/S\le2|\xi|^2/S$.
\end{proof}

Integrating the short-time estimate, we obtain a bound for the truncated Newtonian potential of $f_T$. It describes the near field.

\begin{lemma}\label{lem:potential}
Let $d,a,b$ and $f_S$ be as in Lemma~\ref{lem:heatmixed}, put $m:=\min\{a,d\}$, let $\delta\in(0,1]$, and define
\begin{equation}\label{eq:sigmamu}
(\sigma,\mu):=\begin{cases}\big(0,\ \tfrac m2-1\big)&\text{if }m>2,\\[1mm] \big(1-\tfrac m2,\ 0\big)&\text{if }m<2,\\[1mm] (\delta,\ 0)&\text{if }m=2.\end{cases}
\end{equation}
There exists $C=C(d,a,b,\delta)$ such that, for all $T\ge1$ and $\xi\in\R^d$,
\begin{equation*}
\int_0^T\big(e^{\tau\Delta}f_T\big)(\xi)\dd\tau\le C\,T^{\sigma}(1+|\xi|)^{-2\mu}\Big(1+\frac{|\xi|^2}{T}\Big)^{-(\frac a2+b-\mu)}.
\end{equation*}
\end{lemma}

\begin{proof}
Note that $\mu\le\frac a2$ in all cases. By Lemma~\ref{lem:heatmixed}(ii) with $S=T$, it suffices to show that
\begin{equation*}
J:=\int_0^T(1+\tau)^{\frac{(a-d)_+}2}\big(1+\tau+|\xi|^2\big)^{-\frac a2}\dd\tau\le C\,T^{\sigma}(1+|\xi|)^{-2\mu}\Big(1+\frac{|\xi|^2}{T}\Big)^{-(\frac a2-\mu)}.
\end{equation*}
Observe that $(a-d)_+-a=-m$. Assume first that $|\xi|^2>T$. The integrand is at most $(1+\tau)^{(a-d)_+/2}|\xi|^{-a}$, and therefore
\begin{equation*}
J\le C\,T^{1+\frac{(a-d)_+}2}|\xi|^{-a}=C\,T^{1-\frac m2}\Big(\frac{T}{|\xi|^2}\Big)^{\frac a2}.
\end{equation*}
On the other hand, since $1+|\xi|\le2|\xi|$ and $1+|\xi|^2/T\le2|\xi|^2/T$, the right-hand side of the claim is at least $c\,T^{\sigma}|\xi|^{-2\mu}(T/|\xi|^2)^{a/2-\mu}=c\,T^{\sigma-\mu}(T/|\xi|^2)^{a/2}$, and $\sigma-\mu\ge1-\frac m2$ by \eqref{eq:sigmamu}. Assume now that $|\xi|^2\le T$, and put $\rho:=(1+|\xi|^2)^{1/2}$, so that $\rho^2\le2T$. For $1+\tau\le\rho^2$ the integrand is at most $(1+\tau)^{(a-d)_+/2}\rho^{-a}$, and this part of $J$ is at most $C\rho^{2+(a-d)_+-a}=C\rho^{2-m}$. For $1+\tau>\rho^2$ the integrand is at most $(1+\tau)^{-m/2}$, and this part of $J$ is at most $C\rho^{2-m}$ if $m>2$, at most $C\,T^{1-m/2}$ if $m<2$, and at most $\log(1+T)\le C\,T^{\delta}$ if $m=2$. Since $\rho^{2-m}\le C\,T^{1-m/2}$ when $m<2$, we conclude that $J\le C\,T^{\sigma}\rho^{-2\mu}$ in all cases. This gives the claim, because $1+|\xi|\le\sqrt2\rho$ and $1+|\xi|^2/T\le2$.
\end{proof}

The last estimate refines Lemma~\ref{lem:timeint}. It keeps track of the cut-off, and it allows integrands that are not integrable in time.

\begin{lemma}\label{lem:timeint2}
Let $d\ge1$, $c\in\R$ and $\ell\ge0$, and for $t>0$ and $z\in\R^d$ put
\begin{equation*}
I(z,t):=\int_0^t(1+s)^{-c}\Big(1+\frac{|z|^2}{1+s}\Big)^{-\ell}\dd s .
\end{equation*}
There exists a constant $C$, independent of $t$ and $z$, such that the following hold, with $T=1+t$.
\begin{enumerate}
\item[(i)] If $c>1$ and $\ell>c-1$, then $I(z,t)\le C(1+|z|)^{2-2c}\big(1+|z|^2/T\big)^{-(\ell-c+1)}$.
\item[(ii)] If $\sigma>0$ and $\sigma\ge1-c$, then $I(z,t)\le C\,T^{\sigma}\big(1+|z|^2/T\big)^{-\ell}$, with $C$ depending also on $\sigma$.
\item[(iii)] If $c>1$, $0\le\lambda\le\ell$ and $\lambda<c-1$, then $I(z,t)\le C(1+|z|)^{-2\lambda}$, with $C$ depending also on $\lambda$.
\end{enumerate}
\end{lemma}

\begin{proof}
We write $S=1+s$. For (i), if $|z|^2\le T$ the bound follows from Lemma~\ref{lem:timeint}, because the last factor is at least $2^{-(\ell-c+1)}$. If $|z|^2>T$, then $S\le T<|z|^2$ in the integral, the integrand is at most $S^{\ell-c}|z|^{-2\ell}$, and $\ell-c>-1$. We get $I\le C\,T^{\ell-c+1}|z|^{-2\ell}=C|z|^{2-2c}(T/|z|^2)^{\ell-c+1}$, and we conclude with $|z|\ge\frac12(1+|z|)$ and $T/|z|^2\le2(1+|z|^2/T)^{-1}$.

For (ii), we have $S^{-c}\le S^{\sigma-1}$, since $\sigma-1+c\ge0$. If $|z|^2\le T$, then $I\le\int_0^tS^{\sigma-1}\dd s\le T^{\sigma}/\sigma$. If $|z|^2>T$, the integrand is at most $S^{\sigma-1+\ell}|z|^{-2\ell}$, and $I\le T^{\sigma+\ell}|z|^{-2\ell}/(\sigma+\ell)=C\,T^{\sigma}(T/|z|^2)^{\ell}$.

For (iii), we first use $(1+|z|^2/S)^{-\ell}\le(1+|z|^2/S)^{-\lambda}$. If $|z|\le1$, then $I\le\frac1{c-1}$. If $|z|>1$, the part of the integral where $S\le|z|^2$ is at most $|z|^{-2\lambda}\int_0^\infty S^{\lambda-c}\dd s=|z|^{-2\lambda}/(c-1-\lambda)$, and the part where $S>|z|^2$ is at most $\int_{\{S>|z|^2\}}S^{-c}\dd s=|z|^{2-2c}/(c-1)\le|z|^{-2\lambda}/(c-1)$.
\end{proof}

\begin{proof}[Proof of Theorem~\ref{thm:E}]
\emph{Reduction.} Recall the numbers $\theta_U,\theta_V,\Gamma_1,\Gamma_2$ defined in \eqref{eq:Gamma}. As observed there, \eqref{eq:globalregion} means that $pq>1+2/\min\{M,N\}$, $\Gamma_1<0$ and $\Gamma_2<0$. If $\theta_V\ge0$, then $\theta_U<0$, because $\Gamma_2=\theta_U+q\,\theta_V<0$. The system \eqref{eq:system}, the hypothesis \eqref{eq:globalregion} and the conclusion of the theorem are invariant under the exchange of $(U,x,M,p)$ and $(V,y,N,q)$, which exchanges $\theta_U$ and $\theta_V$, and $\Gamma_1$ and $\Gamma_2$. Hence we may assume that $\theta_V<0$. From now on we shall only use the three inequalities
\begin{equation}\label{eq:Ehyp}
M(pq-1)>2p,\qquad\Gamma_1<0,\qquad N(pq-1)>2 .
\end{equation}
The first one is $\theta_V<0$. The third one follows from the first one when $N\ge M$, and from $pq>1+\frac2N$ when $N<M$. The inequality $\Gamma_1<0$ will be used in the two equivalent forms
\begin{equation}\label{eq:G1forms}
\frac M{2p}<\frac{Mq}2-1-\theta_U\qquad\text{and}\qquad\alpha-\frac M2<\frac{Np}2-1 .
\end{equation}
Indeed, $\frac{Mq}2-1-\frac M{2p}=-\frac{\theta_V}p$, so that the difference of the two sides of the first inequality is $-\Gamma_1/p$. Moreover, $\frac{Np}2-1+\frac M2-\alpha=\frac{Np+M}2-p\beta=-\frac{\Gamma_1}{pq-1}$, by $\alpha+1=p\beta$ and the formula for $\Gamma_1$ given after \eqref{eq:Gamma}.

\emph{Choice of the exponents.} Put $\kappa_*:=\frac{Np}2-1$, so that $\frac N2-q\kappa_*=\theta_U$. By \eqref{eq:gen1}, the first nonlinear generation of $U$ has the tail $(1+|y|)^{-2\kappa_*}$ when $\kappa_*>0$, and by \eqref{eq:Ulow} the partial mass of $U$ grows like $t^{-\kappa_*}$ when $\kappa_*<0$. Accordingly, we choose two numbers $\gamma\ge0$ and $\kappa\ge0$ as follows. If $\kappa_*>0$, we take $\gamma=0$ and $\kappa\in(0,\kappa_*)$. If $\kappa_*\le0$, which happens only when $N=1$ and $p\le2$, we take $\kappa=0$ and $\gamma>-\kappa_*$. In both cases
\begin{equation*}
\vartheta:=\kappa_*-(\kappa-\gamma)>0,
\end{equation*}
and $\vartheta$ can be taken as small as we wish. We also consider a parameter $\delta\in(0,\frac12]$, to be fixed below, and we set
\begin{equation*}
E_U:=q\gamma+\Big(\frac N2-q\kappa\Big)_+,\qquad\beta_V:=\frac{M(pq-1)}2-pq\gamma-p\,\sigma_V,
\end{equation*}
where $(\sigma_V,\mu_V)$ is the pair \eqref{eq:sigmamu} associated with $d=N$ and $a=2q\kappa$, that is, with $m=\min\{2q\kappa,N\}$. We claim that $\gamma$, $\kappa$ and $\delta$ can be chosen in such a way that
\begin{gather}
2q\kappa\notin\{2,N\}\quad\text{if }\kappa>0,\label{eq:P1}\\
\frac M{2p}<\frac{Mq}2-1-E_U,\label{eq:P2}\\
\beta_V>1\ \text{ and }\ p\mu_V+\beta_V-1\ge\kappa\quad\text{if }\gamma=0,\qquad\beta_V\ge1-\gamma\quad\text{if }\gamma>0 .\label{eq:P3}
\end{gather}
Condition \eqref{eq:P1} excludes at most two values of $\kappa$. Next, $E_U\to(\theta_U)_+$ as $\vartheta\to0$. Indeed, if $\gamma=0$, then $E_U=(\frac N2-q\kappa)_+$ and $\kappa\to\kappa_*$, while if $\kappa=0$, then $E_U=q\gamma+\frac N2\to\frac N2-q\kappa_*=\theta_U$, which is positive in this case. In the limit, \eqref{eq:P2} becomes $\frac M{2p}<\frac{Mq}2-1-(\theta_U)_+$. This is the first inequality in \eqref{eq:Ehyp} if $\theta_U\le0$, and the first inequality in \eqref{eq:G1forms} if $\theta_U>0$. Hence \eqref{eq:P2} holds for $\vartheta$ small. For \eqref{eq:P3} we distinguish three cases.

(a) Let $\gamma=0$ and $\theta_U<0$. Then $2q\kappa_*>N$, and we take $\kappa$ so close to $\kappa_*$ that $2q\kappa>N$. Thus $m=N$, and \eqref{eq:sigmamu} gives $p\mu_V-p\,\sigma_V=p(\frac N2-1)$ if $N\ne2$, and $p\mu_V-p\,\sigma_V=-p\delta$ if $N=2$. Since $\kappa<\kappa_*$, we infer that
\begin{equation*}
p\mu_V+\beta_V-1-\kappa\ge\frac{M(pq-1)}2+p\Big(\frac N2-1\Big)-1-\kappa-p\delta>\frac{M(pq-1)}2-p-p\delta=-\theta_V-p\delta,
\end{equation*}
which is positive as soon as $\delta<-\theta_V/p$. Moreover, $\beta_V=\frac{M(pq-1)}2>p>1$ if $N\ge3$, while $\mu_V=0$ and hence $\beta_V-1>\kappa>0$ if $N\le2$.

(b) Let $\gamma=0$ and $\theta_U\ge0$. Then $2q\kappa<2q\kappa_*\le N$, so that $m=2q\kappa\ne2$ by \eqref{eq:P1}, and \eqref{eq:sigmamu} gives $\mu_V-\sigma_V=q\kappa-1$. Therefore
\begin{equation*}
p\mu_V+\beta_V-1-\kappa=\frac{M(pq-1)}2+p(q\kappa-1)-1-\kappa=(pq-1)\Big(\kappa+\frac M2-\alpha\Big),
\end{equation*}
and this is positive for $\vartheta$ small, by the second inequality in \eqref{eq:G1forms}. Moreover, $\beta_V=\frac{M(pq-1)}2>p>1$ if $2q\kappa>2$, while $\mu_V=0$ and hence $\beta_V-1>\kappa>0$ if $2q\kappa<2$.

(c) Let $\gamma>0$. Then $\kappa=0$, so that $a=0$ and $(\sigma_V,\mu_V)=(1,0)$. We find
\begin{equation*}
\beta_V-(1-\gamma)=\frac{M(pq-1)}2-p-1-(pq-1)\gamma=(pq-1)\Big(\frac M2-\alpha-\gamma\Big),
\end{equation*}
which tends to $(pq-1)(\frac M2-\alpha+\kappa_*)>0$ as $\gamma\to-\kappa_*$, again by \eqref{eq:G1forms}. In particular, in this case $\gamma<\frac M2-\alpha<\frac M2$ for $\vartheta$ small, so that in all cases $0\le\gamma<\frac M2$. This will be used in the proof of \eqref{eq:E2} below.

This proves the claim. More precisely, we first fix $\gamma$ and $\kappa$, that is, $\vartheta$, such that \eqref{eq:P1}, \eqref{eq:P2} and the conditions in \eqref{eq:P3} that depend on $\vartheta$ hold. We then fix $\delta\in(0,\frac12]$ with $\delta\le\vartheta$ and, in case (a), $\delta<-\theta_V/p$. With this choice, \eqref{eq:P1}--\eqref{eq:P3} hold and $\delta\le\vartheta$. By \eqref{eq:P2} we may then fix $\kappa_V$ with
\begin{equation}\label{eq:kappaV}
\frac M{2p}<\kappa_V<\frac{Mq}2-1-E_U .
\end{equation}
In particular $2p\kappa_V>M$. Finally, we set $(\sigma_U,\mu_U):=(0,\frac M2-1)$ if $M\ge3$, $(\sigma_U,\mu_U):=(\frac12,0)$ if $M=1$ and $(\sigma_U,\mu_U):=(\delta,0)$ if $M=2$, which is the pair \eqref{eq:sigmamu} with $m=M$, and $\beta_U:=\frac{N(pq-1)}2-q\,\sigma_U$. We claim that
\begin{equation}\label{eq:P4}
\beta_U>1\qquad\text{and}\qquad\kappa_V<q\mu_U+\beta_U-1 .
\end{equation}
Indeed, in the three cases a direct computation gives $q\mu_U+\beta_U-1\ge\frac{Mq}2-1-\theta_U-q\delta$. On the other hand,
\begin{equation*}
E_U-\theta_U=q\gamma+\Big(\frac N2-q\kappa\Big)_+-\Big(\frac N2-q\kappa_*\Big)\ge q(\kappa_*-\kappa+\gamma)=q\vartheta\ge q\delta .
\end{equation*}
Hence \eqref{eq:kappaV} yields $\kappa_V<\frac{Mq}2-1-\theta_U-q\delta\le q\mu_U+\beta_U-1$. If $M\ge3$, then $\beta_U=\frac{N(pq-1)}2>1$ by \eqref{eq:Ehyp}. If $M\le2$, then $\mu_U=0$, and $\beta_U-1>\kappa_V>0$.

\emph{The envelopes.} We fix $L>\frac N2$ so large that $p(pq-1)L\ge p\mu_V+\beta_V$. For $t\ge0$ we define
\begin{equation}\label{eq:envelopes}
\begin{aligned}
F_U(x,y,t)&:=T^{\gamma-\frac M2}\Big(1+\frac{|x|^2}T\Big)^{-p\kappa_V}(1+|y|)^{-2\kappa}\Big(1+\frac{|y|^2}T\Big)^{-(pL-\kappa)},\\
N_U(x,y,t)&:=T^{\sigma_U-\frac{Np}2}(1+|x|)^{-2\mu_U}\Big(1+\frac{|x|^2}T\Big)^{-(p\kappa_V-\mu_U)}\Big(1+\frac{|y|^2}T\Big)^{-pL},\\
F_V(x,y,t)&:=T^{-\frac N2}(1+|x|)^{-2\kappa_V}\Big(1+\frac{|y|^2}T\Big)^{-L},\\
N_V(x,y,t)&:=T^{q\gamma+\sigma_V-\frac{Mq}2}\Big(1+\frac{|x|^2}T\Big)^{-pq\kappa_V}(1+|y|)^{-2\mu_V}\Big(1+\frac{|y|^2}T\Big)^{-(pqL-\mu_V)},
\end{aligned}
\end{equation}
and we put $\Phi_U:=F_U+N_U$ and $\Phi_V:=F_V+N_V$. The exponents $pL-\kappa$, $p\kappa_V-\mu_U$ and $pqL-\mu_V$ are positive, because $\kappa<\frac{Np}2<pL$, $p\kappa_V>\frac M2>\mu_U$ and $\mu_V<\frac N2<L$. The terms $F_U$ and $F_V$ are the far-field terms. The term $F_V$ is the envelope of $V$ used in Theorem~\ref{thm:D}, and $F_U$ differs from the envelope of $U$ used there by the factor $T^\gamma$ and by the cut-off of the tail $(1+|y|)^{-2\kappa}$ at the scale $|y|\simeq\sqrt T$. The terms $N_U$ and $N_V$ are the near-field terms. We denote by $C$ constants depending only on $M,N,p,q$ and on the parameters fixed above, and we use freely the elementary fact that $\tau^{-a}(1+|\xi|^2/\tau)^{-b}\le2^aT^{-a}(1+|\xi|^2/T)^{-b}$ for $a,b\ge0$ and $\tau\in[T/2,T]$. We shall prove that, for all $t>0$,
\begin{align}
\int_0^t\Sx(t-s)F_V(s)^p\dd s&\le C\big(F_U(t)+N_U(t)\big),\label{eq:E1}\\
\int_0^t\Sy(t-s)F_U(s)^q\dd s&\le C\big(F_V(t)+N_V(t)\big),\label{eq:E2}\\
\int_0^t\Sx(t-s)N_V(s)^p\dd s&\le C\,F_U(t),\label{eq:E3}\\
\int_0^t\Sy(t-s)N_U(s)^q\dd s&\le C\,F_V(t).\label{eq:E4}
\end{align}

\emph{Proof of \eqref{eq:E1}.} We have $F_V(s)^p=S^{-Np/2}(1+|x|)^{-2p\kappa_V}(1+|y|^2/S)^{-pL}$. By Lemma~\ref{lem:heatpower} with $d=M$ and $m=2p\kappa_V>M$,
\begin{equation*}
\Sx(t-s)F_V(s)^p\le C\,S^{-\frac{Np}2}\Big(1+\frac{|y|^2}S\Big)^{-pL}(1+t-s)^{-\frac M2}\Big(1+\frac{|x|^2}{1+t-s}\Big)^{-p\kappa_V}.
\end{equation*}
For $s\in(0,t/2)$ we have $1+t-s\in[T/2,T]$, and the $x$-dependent factor is at most $C\,T^{-M/2}(1+|x|^2/T)^{-p\kappa_V}$. We claim that
\begin{equation}\label{eq:yprofile}
\int_0^tS^{-\frac{Np}2}\Big(1+\frac{|y|^2}S\Big)^{-pL}\dd s\le C\,T^{\gamma}(1+|y|)^{-2\kappa}\Big(1+\frac{|y|^2}T\Big)^{-(pL-\kappa)}.
\end{equation}
If $\kappa_*>0$, Lemma~\ref{lem:timeint2}(i) with $c=\frac{Np}2>1$ and $\ell=pL>c-1$ shows that the left-hand side is at most $C(1+|y|)^{-2\kappa_*}(1+|y|^2/T)^{-(pL-\kappa_*)}$. This is at most the right-hand side of \eqref{eq:yprofile} with $\gamma=0$, because the quotient of the two expressions equals $\big((1+|y|^2/T)(1+|y|)^{-2}\big)^{\kappa_*-\kappa}\le1$. If $\kappa_*\le0$, then $\kappa=0$ and $\gamma>0$, $\gamma\ge1-\frac{Np}2$, and \eqref{eq:yprofile} is Lemma~\ref{lem:timeint2}(ii) with $c=\frac{Np}2$ and $\sigma=\gamma$. We infer that the contribution of $(0,t/2)$ to \eqref{eq:E1} is at most $C\,F_U(t)$. For $s\in(t/2,t)$ we have $S\in[T/2,T]$, the $y$-dependent factor is at most $C\,T^{-Np/2}(1+|y|^2/T)^{-pL}$, and it remains to bound $\int_{t/2}^t(1+t-s)^{-M/2}(1+|x|^2/(1+t-s))^{-p\kappa_V}\dd s$. After the substitution $\tau=t-s$, this integral is at most the integral $I(x,t)$ of Lemma~\ref{lem:timeint2} with $c=\frac M2$ and $\ell=p\kappa_V$. If $M\ge3$, part (i) of that lemma applies, since $\ell>\frac M2>c-1$, and it gives $I(x,t)\le C(1+|x|)^{2-M}(1+|x|^2/T)^{-(p\kappa_V-\frac M2+1)}$. If $M\le2$, part (ii) applies with $\sigma=\sigma_U\ge1-\frac M2$, and it gives $I(x,t)\le C\,T^{\sigma_U}(1+|x|^2/T)^{-p\kappa_V}$. In all cases, $I(x,t)\le C\,T^{\sigma_U}(1+|x|)^{-2\mu_U}(1+|x|^2/T)^{-(p\kappa_V-\mu_U)}$. Hence the contribution of $(t/2,t)$ is at most $C\,N_U(t)$, and \eqref{eq:E1} is proved.

\emph{Proof of \eqref{eq:E2}.} We have $F_U(s)^q=S^{q(\gamma-\frac M2)}(1+|x|^2/S)^{-pq\kappa_V}f_S(y)$, where
\begin{equation*}
f_S(y):=(1+|y|)^{-2q\kappa}\Big(1+\frac{|y|^2}S\Big)^{-q(pL-\kappa)}
\end{equation*}
is the function of Lemma~\ref{lem:heatmixed} with $d=N$, $a=2q\kappa$ and $b=q(pL-\kappa)$. Its assumptions hold, since $a\ne N$ (by \eqref{eq:P1} if $\kappa>0$, and because $a=0$ if $\kappa=0$) and $\frac a2+b=pqL>\frac N2$. Note also that $\frac{(N-a)_+}2=(\frac N2-q\kappa)_+$. Let $s\in(0,t/2)$. Then $1+t-s\ge S$ and $1+t-s\in[T/2,T]$, and Lemma~\ref{lem:heatmixed}(i) gives
\begin{equation*}
\Sy(t-s)f_S\le C\,S^{(\frac N2-q\kappa)_+}\,T^{-\frac N2}\Big(1+\frac{|y|^2}T\Big)^{-pqL}.
\end{equation*}
Since $q(\gamma-\frac M2)+(\frac N2-q\kappa)_+=E_U-\frac{Mq}2$, the contribution of $(0,t/2)$ to \eqref{eq:E2} is at most
\begin{equation*}
C\,T^{-\frac N2}\Big(1+\frac{|y|^2}T\Big)^{-pqL}\int_0^tS^{-(\frac{Mq}2-E_U)}\Big(1+\frac{|x|^2}S\Big)^{-pq\kappa_V}\dd s .
\end{equation*}
By \eqref{eq:kappaV}, the number $c:=\frac{Mq}2-E_U$ satisfies $c-1>\kappa_V$, and $\kappa_V\le pq\kappa_V$. Lemma~\ref{lem:timeint2}(iii) with $\lambda=\kappa_V$ shows that the last integral is at most $C(1+|x|)^{-2\kappa_V}$. Since $pqL\ge L$, the contribution of $(0,t/2)$ is at most $C\,F_V(t)$. Let now $s\in(t/2,t)$. Then $S\in[T/2,T]$, so that $\gamma<\frac M2$ gives $S^{q(\gamma-\frac M2)}(1+|x|^2/S)^{-pq\kappa_V}\le C\,T^{q(\gamma-\frac M2)}(1+|x|^2/T)^{-pq\kappa_V}$ and $f_S\le f_T$. Since $\Sy$ preserves the order, the contribution of $(t/2,t)$ is at most
\begin{equation*}
C\,T^{q(\gamma-\frac M2)}\Big(1+\frac{|x|^2}T\Big)^{-pq\kappa_V}\int_0^{T}\big(e^{\tau\Delta_y}f_T\big)(y)\dd\tau .
\end{equation*}
By Lemma~\ref{lem:potential} and the definition of $(\sigma_V,\mu_V)$, the last integral is at most $C\,T^{\sigma_V}(1+|y|)^{-2\mu_V}(1+|y|^2/T)^{-(pqL-\mu_V)}$. Hence the contribution of $(t/2,t)$ is at most $C\,N_V(t)$, and \eqref{eq:E2} is proved.

\emph{Proof of \eqref{eq:E3}.} We have
\begin{equation*}
N_V(s)^p=S^{p(q\gamma+\sigma_V)-\frac{Mpq}2}\Big(1+\frac{|x|^2}S\Big)^{-p^2q\kappa_V}(1+|y|)^{-2p\mu_V}\Big(1+\frac{|y|^2}S\Big)^{-\ell_3},\qquad\ell_3:=p(pqL-\mu_V).
\end{equation*}
Since $p^2q\kappa_V>p\kappa_V>\frac M2$ and $S+(t-s)=T$, Lemma~\ref{lem:heatscaled} gives
\begin{equation*}
\Sx(t-s)\Big(1+\frac{|\cdot|^2}S\Big)^{-p^2q\kappa_V}\le C\Big(\frac ST\Big)^{\frac M2}\Big(1+\frac{|x|^2}T\Big)^{-p^2q\kappa_V}\le C\,S^{\frac M2}T^{-\frac M2}\Big(1+\frac{|x|^2}T\Big)^{-p\kappa_V}.
\end{equation*}
Since $p(q\gamma+\sigma_V)-\frac{Mpq}2+\frac M2=-\beta_V$, we infer that
\begin{equation*}
\int_0^t\Sx(t-s)N_V(s)^p\dd s\le C\,T^{-\frac M2}\Big(1+\frac{|x|^2}T\Big)^{-p\kappa_V}(1+|y|)^{-2p\mu_V}\int_0^tS^{-\beta_V}\Big(1+\frac{|y|^2}S\Big)^{-\ell_3}\dd s .
\end{equation*}
By the choice of $L$, we have $\ell_3=pL+p(pq-1)L-p\mu_V\ge pL+\beta_V$. If $\gamma=0$, then $\beta_V>1$ by \eqref{eq:P3}, and Lemma~\ref{lem:timeint2}(i) with $c=\beta_V$ and $\ell=\ell_3$ shows that the last integral is at most $C(1+|y|)^{2-2\beta_V}(1+|y|^2/T)^{-(pL-\kappa)}$. By \eqref{eq:P3}, $2p\mu_V+2\beta_V-2\ge2\kappa$, and we obtain the bound $C\,F_U(t)$. If $\gamma>0$, then $\kappa=\mu_V=0$ and $\beta_V\ge1-\gamma$ by \eqref{eq:P3}, and Lemma~\ref{lem:timeint2}(ii) with $c=\beta_V$ and $\sigma=\gamma$ shows that the last integral is at most $C\,T^{\gamma}(1+|y|^2/T)^{-\ell_3}\le C\,T^{\gamma}(1+|y|^2/T)^{-pL}$. Again we obtain the bound $C\,F_U(t)$, and \eqref{eq:E3} is proved.

\emph{Proof of \eqref{eq:E4}.} We have
\begin{equation*}
N_U(s)^q=S^{q(\sigma_U-\frac{Np}2)}(1+|x|)^{-2q\mu_U}\Big(1+\frac{|x|^2}S\Big)^{-q(p\kappa_V-\mu_U)}\Big(1+\frac{|y|^2}S\Big)^{-pqL}.
\end{equation*}
Since $pqL>\frac N2$, Lemma~\ref{lem:heatscaled} with $d=N$ gives $\Sy(t-s)(1+|\cdot|^2/S)^{-pqL}\le C\,S^{N/2}T^{-N/2}(1+|y|^2/T)^{-L}$. Since $q(\sigma_U-\frac{Np}2)+\frac N2=-\beta_U$, we infer that
\begin{equation*}
\int_0^t\Sy(t-s)N_U(s)^q\dd s\le C\,T^{-\frac N2}\Big(1+\frac{|y|^2}T\Big)^{-L}(1+|x|)^{-2q\mu_U}\int_0^tS^{-\beta_U}\Big(1+\frac{|x|^2}S\Big)^{-q(p\kappa_V-\mu_U)}\dd s .
\end{equation*}
Put $\lambda:=(\kappa_V-q\mu_U)_+$. By \eqref{eq:P4}, $\beta_U>1$ and $\lambda<\beta_U-1$. Moreover, $\lambda\le q(p\kappa_V-\mu_U)$, because $pq>1$. Lemma~\ref{lem:timeint2}(iii) shows that the last integral is at most $C(1+|x|)^{-2\lambda}$. Since $q\mu_U+\lambda\ge\kappa_V$, we obtain the bound $C\,F_V(t)$, and \eqref{eq:E4} is proved.

\emph{Comparison.} Let $m:=\max\{2p\kappa_V,2pL\}$, and let $C_1$ be a constant for which \eqref{eq:E1}--\eqref{eq:E4} hold. The assumption on $U_0$ gives $U_0\le\varepsilon(1+|x|)^{-2p\kappa_V}(1+|y|)^{-2pL}$. By Lemma~\ref{lem:heatpower}, applied in $x$ for almost every $y$, we get $\Sx(t)U_0\le C\varepsilon\,T^{-M/2}(1+|x|^2/T)^{-p\kappa_V}(1+|y|)^{-2pL}$. Since $1+|y|^2/T\le(1+|y|)^2$, we have $(1+|y|)^{-2pL}\le(1+|y|)^{-2\kappa}(1+|y|^2/T)^{-(pL-\kappa)}$, and $T^\gamma\ge1$. Hence $\Sx(t)U_0\le C_0\varepsilon\,F_U(t)$. In the same way, $V_0\le\varepsilon(1+|x|)^{-2\kappa_V}(1+|y|)^{-2L}$, and Lemma~\ref{lem:heatpower}, applied in $y$ with $m=2L>N$, gives $\Sy(t)V_0\le C_0\varepsilon\,F_V(t)$. We put $A:=2C_0$, and we choose $\varepsilon_0>0$ so small that $2^{p+1}C_1(A\varepsilon_0)^{p-1}\le1$ and $2^{q+1}C_1(A\varepsilon_0)^{q-1}\le1$. Let $\Gamma$ be the map defined by the right-hand sides of \eqref{eq:duhamel}, and set $(\bar U,\bar V):=A\varepsilon(\Phi_U,\Phi_V)$ for $0<\varepsilon\le\varepsilon_0$. Using $(F_V+N_V)^p\le2^{p-1}(F_V^p+N_V^p)$, \eqref{eq:E1} and \eqref{eq:E3}, we find
\begin{equation*}
\Gamma(\bar U,\bar V)_1\le C_0\varepsilon\,\Phi_U+2^{p-1}(A\varepsilon)^p\,2C_1\Phi_U\le\Big(\frac A2+\frac A2\Big)\varepsilon\,\Phi_U=\bar U,
\end{equation*}
and likewise $\Gamma(\bar U,\bar V)_2\le\bar V$, by \eqref{eq:E2} and \eqref{eq:E4}. Since $\Gamma$ is order preserving on nonnegative pairs, the iterates $\Gamma^k(0,0)$ are nondecreasing in $k$ and bounded by $(\bar U,\bar V)$, by induction. By monotone convergence, their limit is a mild solution of \eqref{eq:system} on $(0,\infty)$, and by the uniqueness part of Lemma~\ref{lem:lwp} it is the solution of \eqref{eq:system}. Hence $T_{\max}=\infty$, and
\begin{equation}\label{eq:Ebounds}
U(t)\le A\varepsilon\,\Phi_U(t),\qquad V(t)\le A\varepsilon\,\Phi_V(t)\qquad\text{for almost every }t>0 .
\end{equation}

\emph{Decay.} By \eqref{eq:envelopes}, $\Phi_U\le T^{\gamma-M/2}+T^{\sigma_U-Np/2}$ and $\Phi_V\le T^{-N/2}+T^{q\gamma+\sigma_V-Mq/2}$. The four exponents are negative. Indeed, $\gamma<\frac M2$, as observed after case (c). Next, $\sigma_U\le\frac12<\frac{Np}2$. Finally, $\sigma_V\le1$, while \eqref{eq:kappaV} gives $\frac{Mq}2-q\gamma>1+\kappa_V>1$. Therefore the decay estimate of the theorem holds with
\begin{equation*}
\varrho:=\min\Big\{\frac M2-\gamma,\ \frac{Np}2-\sigma_U,\ \frac N2,\ \frac{Mq}2-q\gamma-\sigma_V\Big\}>0 .
\end{equation*}
All the parameters were chosen in terms of $M,N,p,q$ only, and the proof is complete.
\end{proof}

\subsection{Diagonal data}
The space $X$ allows data that are spread along subspaces that are not coordinate subspaces. Proposition~\ref{prop:diagonal} shows that this has a genuine effect on the global existence problem.

\begin{proof}[Proof of Proposition~\ref{prop:diagonal}]
The value of the $X$-norm follows from $\Mx(g(x-y))=\sup_y\int g(x-y)\dd x=\|g\|_{L^1}$ and, likewise, $\My(g(x-y))=\|g\|_{L^1}$. Let $(u,v)$ be the solution of the Escobedo--Herrero system $u_t=\Delta u+v^p$, $v_t=\Delta v+u^q$ in $\R^n$ with data $(\varepsilon g,\varepsilon g)$, defined on its maximal interval $(0,T_{\mathrm{EH}})$, and set $U(x,y,t):=u(x-y,t)$ and $V(x,y,t):=v(x-y,t)$. For a bounded function $w$ on $\R^n$, we have $\Sx(t)[w(x-y)]=(G^{(n)}_t*w)(x-y)$. Moreover, the substitution $y'=y-z$ and the evenness of $G^{(n)}_t$ give
\begin{equation*}
\Sy(t)[w(x-y)]=\int G^{(n)}_t(y-y')w(x-y')\dd y'=\int G^{(n)}_t(z)w(x-y+z)\dd z=(G^{(n)}_t*w)(x-y).
\end{equation*}
Applying these identities to the data and to the nonlinear terms in the Duhamel formula of $(u,v)$, we see that $(U,V)$ satisfies \eqref{eq:duhamel} on $(0,T_{\mathrm{EH}})$. Clearly $(U,V)$ is bounded on $\R^{2n}\times(0,T')$ for every $T'<T_{\mathrm{EH}}$. By the uniqueness part of Lemma~\ref{lem:lwp}, $(U,V)$ is the solution of \eqref{eq:system} on $(0,T_{\mathrm{EH}})$, and its $L^\infty$ norm coincides with that of $(u,v)$. Since $\frac n2\le\max\{\alpha,\beta\}$, every nontrivial nonnegative solution of the Escobedo--Herrero system blows up in finite time \cite{EscobedoHerrero1991}. It follows that $T_{\mathrm{EH}}<\infty$ and $\|u\|_\infty+\|v\|_\infty$ is unbounded near $T_{\mathrm{EH}}$. We conclude that the solution of \eqref{eq:system} blows up at $T_{\max}=T_{\mathrm{EH}}$.
\end{proof}

\begin{remark}\label{rem:shear}
Proposition~\ref{prop:diagonal} has the following consequences.

(i) Let $M=N=n$ and $p=q$. By Corollary~\ref{cor:diag}, the critical exponent for localized data is $p_c(n)=(1+\sqrt{1+n^2})/n$, which is smaller than $1+2/n$. For $p\in(p_c(n),1+2/n]$, arbitrarily small data in $X$ blow up. For $n=1$ this is the interval $(1+\sqrt2,3]$. On the other hand, small localized data give global solutions in the same interval, in every dimension $n$ (Corollary~\ref{cor:diag}). Hence the critical curve for data that are small in $X$ differs from the critical curve for localized data, and Theorem~\ref{thm:E} cannot be extended to all small data in $X$.

(ii) For $M=N=n$, the set of exponents for which all sufficiently small data in $X$ give global solutions is contained in the Escobedo--Herrero global region $\{\frac n2>\max\{\alpha,\beta\}\}$. By Theorem~\ref{thm:C}, it contains $\{p>1+\frac2n,\ q>1+\frac2n\}$. These two regions do not coincide. For $n=1$, for instance, $(p,q)=(2.9,10)$ satisfies $\max\{\alpha,\beta\}=\frac{11}{28}<\frac12$, but $p<3$. The exact threshold for data in $X$ is an open problem.

(iii) The same construction works in general. Let $1\le k\le\min\{M,N\}$, and write $x=(x',x'')$ and $y=(y',y'')$ with $x',y'\in\R^k$. Data of the form $g(x'-y')a(x'')b(y'')$, with nonnegative $g,a,b\in L^1\cap L^\infty$, belong to $X$. Moreover, solutions of the form $U=u(x'-y',x'',y'',t)$ and $V=v(x'-y',x'',y'',t)$ reduce \eqref{eq:system} to the system $u_t=\Delta_\xi u+\Delta_{x''}u+v^p$, $v_t=\Delta_\xi v+\Delta_{y''}v+u^q$ on $\R^{M+N-k}$, where $\xi=x'-y'$. This reduction holds at the level of mild solutions, by the same computation as in the proof of Proposition~\ref{prop:diagonal}, applied in the variables $x'$ and $y'$. This is the setting of Remark~\ref{rem:subspaces} with $\dim E_1=M$, $\dim E_2=N$ and $\dim(E_1\cap E_2)=k$. The case $k=0$ is \eqref{eq:system} itself, and the case $k=M=N$ is the Escobedo--Herrero system.
\end{remark}

\subsection{Comparison and the critical curve}
We show that the global set $\mathcal G$ is upward closed, by comparison and scaling, and we deduce the existence of a critical curve. Combined with Corollary~\ref{cor:blowup} and Theorem~\ref{thm:E}, this gives the explicit form of the critical curve, its value on the diagonal, and the failure of the blow-up part of Levine's conjecture.

\begin{lemma}\label{lem:consistent}
The blow-up region \eqref{eq:conj-intro} of Corollary~\ref{cor:blowup} contains the regions of Theorems~\ref{thm:A}, \ref{thm:B}, \ref{thm:farfield}, \ref{thm:Bcrit} and~\ref{thm:critical}. Moreover, it is disjoint from the set $\{\theta_U<0,\ \theta_V<0\}$, which contains every pair $(p,q)$ with $p>1+2/N$ and $q>1+2/M$, and the regions of Theorems~\ref{thm:C} and~\ref{thm:D}.
\end{lemma}

\begin{proof}
If $\frac{M+N}2\le\alpha$, then $\frac M2+\frac N{2q}\le\frac{M+N}2\le\alpha$, and if $\frac{M+N}2\le\beta$, then $\frac N2+\frac M{2p}\le\beta$. The regions of Theorems~\ref{thm:B} and~\ref{thm:Bcrit} are contained in the first condition of \eqref{eq:conj-intro}, and those of Theorems~\ref{thm:farfield} and~\ref{thm:critical} are contained in the union of the last two. Now let $\theta_U<0$ and $\theta_V<0$. Then $\Gamma_1,\Gamma_2<0$, and the last two conditions in \eqref{eq:conj-intro} fail, by the formulas for $\Gamma_1$ and $\Gamma_2$ given after \eqref{eq:Gamma}. Moreover, if $M\le N$, then $\theta_V<0$ gives $M(pq-1)>2p>2$, and if $N\le M$, then $\theta_U<0$ gives $N(pq-1)>2q>2$. In both cases $pq>1+2/\min\{M,N\}$, so that the first condition fails as well. Let $p>1+2/N$ and $q>1+2/M$. Then $N(pq-1)=N(p-1)q+N(q-1)>2q$, so that $\theta_U<0$. Similarly, $M(pq-1)=M(q-1)p+M(p-1)>2p$ gives $\theta_V<0$. Finally, the region of Theorem~\ref{thm:D} lies in $\{\theta_U<0,\ \theta_V<0\}$ by Remark~\ref{rem:D}(i).
\end{proof}

\begin{proposition}\label{prop:monotone}
Let $(\bar U,\bar V)$ be a global mild solution of \eqref{eq:system} with exponents $(p,q)$ and data $(U_0,V_0)$, such that $\bar U\le1$ and $\bar V\le1$ on $\R^{M+N}\times(0,\infty)$. Then, for all $\tilde p\ge p$ and $\tilde q\ge q$, the solution of \eqref{eq:system} with exponents $(\tilde p,\tilde q)$ and the same data is global and satisfies $U\le\bar U$ and $V\le\bar V$.
\end{proposition}

\begin{proof}
Let $\tilde\Gamma$ be the Duhamel map with exponents $(\tilde p,\tilde q)$. It is order preserving on nonnegative pairs. Since $0\le\bar V\le1$, we have $\bar V^{\tilde p}\le\bar V^p$, and likewise $\bar U^{\tilde q}\le\bar U^q$. It follows that $\tilde\Gamma(\bar U,\bar V)\le(\bar U,\bar V)$. We define $(U^{(0)},V^{(0)})=(0,0)$ and $(U^{(k+1)},V^{(k+1)})=\tilde\Gamma(U^{(k)},V^{(k)})$. By induction, $0\le(U^{(k)},V^{(k)})\le(U^{(k+1)},V^{(k+1)})\le(\bar U,\bar V)$ for all $k$. By monotone convergence, the limit is a mild solution of the problem with exponents $(\tilde p,\tilde q)$ on $(0,\infty)$, and it is bounded by $(\bar U,\bar V)$. By the uniqueness of mild solutions (Lemma~\ref{lem:lwp}), it is the solution.
\end{proof}

\begin{proof}[Proof of Corollary~\ref{cor:curve}]
For (i), let $(\bar U,\bar V)$ be a bounded global solution with exponents $(p,q)$. The scaling \eqref{eq:scaling} maps mild solutions to mild solutions, as follows from the identities
\begin{equation*}
\Sx(t)[f(\lambda\,\cdot)]=(\Sx(\lambda^2t)f)(\lambda\,\cdot),\qquad \Sy(t)[f(\lambda\,\cdot)]=(\Sy(\lambda^2t)f)(\lambda\,\cdot).
\end{equation*} Choosing $\lambda$ small, we may therefore assume that $\bar U,\bar V\le1$, and Proposition~\ref{prop:monotone} applies. Item (ii) follows from Theorems~\ref{thm:C},~\ref{thm:D} and~\ref{thm:E}, since the solutions constructed there are bounded, and (iii) follows from Corollary~\ref{cor:blowup}. Next, (i) shows that $q_*$ is nonincreasing. Let $p>1+\frac2N$. If $N>\max\{M,2\}$, then $M(p-1)(q-\frac2N)\to\infty$ as $q\to\infty$. If $M>\max\{N,2\}$, then $p-\frac2M>0$ because $M\ge3$, so that $N(q-1)(p-\frac2M)\to\infty$ as $q\to\infty$. In all cases, \eqref{eq:H} and $q>1+\frac2M$ hold for $q$ large enough, and (ii) shows that $q_*(p)<\infty$. Finally, if $q>q_*(p)$, then by definition there is $q'<q$ with $(p,q')\in\mathcal G$, and (i) gives $(p,q)\in\mathcal G$. The second inclusion in \eqref{eq:sandwich} is the definition of $q_*$.
\end{proof}

\begin{proof}[Proof of Corollary~\ref{cor:sharp}]
Part (i) is Corollary~\ref{cor:blowup}, and part (ii) is Theorem~\ref{thm:E}. The solutions of part (ii) are bounded on $\R^{M+N}\times(0,\infty)$, and their data may be taken nontrivial. We deduce that $(p,q)\in\mathcal G$ if and only if \eqref{eq:globalregion} holds. It remains to rewrite \eqref{eq:globalregion}. Its first condition is $q>\mathfrak q_0(p)$. By the formula for $\Gamma_1$ given after \eqref{eq:Gamma}, the second condition is equivalent to $2p(q+1)<(pq-1)(M+Np)$, that is, to $pq(M+Np-2)>M+(N+2)p$. Since $M+Np>2$, this means $q>\mathfrak q_1(p)$. In the same way, the third condition is equivalent to $2q(p+1)<(pq-1)(Mq+N)$, that is, to
\begin{equation*}
Mp\,q^2-(2p+2+M-Np)\,q-N>0 .
\end{equation*}
This quadratic polynomial in $q$ has one negative and one positive root, and the positive root is $\mathfrak q_2(p)$. Hence, for $q>0$, the third condition means $q>\mathfrak q_2(p)$. We conclude that $\mathcal G=\{(p,q)\in(1,\infty)^2:\ q>q_*(p)\}$ with $q_*$ given by \eqref{eq:qstar}, in agreement with the definition of $q_*$ in Corollary~\ref{cor:curve}. {Since $M+Np>2$ for $p>1$, the functions $\mathfrak q_0,\mathfrak q_1,\mathfrak q_2$ are finite and continuous on $(1,\infty)$, and so is $q_*$. It is nonincreasing by Corollary~\ref{cor:curve}.} Hence $\mathcal G$ is open. Finally, if $q=q_*(p)>1$, then $q=\mathfrak q_j(p)$ for some $j\in\{0,1,2\}$, so that one of the conditions \eqref{eq:conj-intro} holds with equality, and (i) applies.
\end{proof}

\begin{proof}[Proof of Corollary~\ref{cor:diag}]
Let $M=N=n\ge1$ and $p=q$. Then $\theta_U=\theta_V=p-\frac n2(p^2-1)$, and $\Gamma_1=\Gamma_2=(1+p)\theta_U$. In addition, $\theta_U\ge0$ if and only if $np^2-2p-n\le0$, that is, $p\le p_c(n)$. If $p\le p_c(n)$, then $\Gamma_1\ge0$, and Corollary~\ref{cor:blowup} gives blow-up. If $p>p_c(n)$, then $\theta_U=\theta_V<0$, and by Lemma~\ref{lem:consistent} none of the conditions \eqref{eq:conj-intro} holds. Theorem~\ref{thm:E} gives global solutions, which are bounded and have nontrivial data. In particular $(p_c,p_c)\notin\mathcal G$, where $p_c:=p_c(n)$. Now let $q>p_c$. Then $\theta_V=p_c-\frac n2(p_cq-1)<p_c-\frac n2(p_c^2-1)=0$. Furthermore, $q\mapsto\theta_U=q-\frac n2(p_cq-1)$ is affine with slope $1-\frac{np_c}2=\frac{1-\sqrt{1+n^2}}2<0$, and it vanishes at $q=p_c$, so that $\theta_U<0$. Hence $(p_c,q)$ satisfies \eqref{eq:globalregion}, again by Lemma~\ref{lem:consistent}, and $(p_c,q)\in\mathcal G$ by Theorem~\ref{thm:E}. This shows that $q_*(p_c)\le p_c$. Conversely, if $q<p_c$ and $(p_c,q)\in\mathcal G$, then $(p_c,p_c)\in\mathcal G$ by Corollary~\ref{cor:curve}(i), which is impossible. We conclude that $q_*(p_c)=p_c$.
\end{proof}

\begin{proof}[Proof of Corollary~\ref{cor:levine}]
We begin with (i). Let $1\le M<N$. Since $N\ge2$, we have $(N-M)(N-2)\ge0$, that is, $N^2\ge MN+2N-2M$, which gives $p_\flat\ge1+\frac2N$. The inequality $p_\flat<1+\frac2M$, on the other hand, is equivalent to $MN<MN+2N-2M$, that is, to $M<N$. Set $Q(p):=\frac{2p+2+M}{Mp}$. The inequality $\alpha>\frac M2$ means $2(p+1)>M(pq-1)$, that is, $q<Q(p)$. Furthermore, $Q(p)>1+\frac2M$ if and only if $2+M>Mp$, that is, $p<1+\frac2M$. Hence the interval for $q$ is nonempty.

Let $p\in(p_\flat,1+\frac2M)$ and $q\in(1+\frac2M,Q(p))$. Then $p>1+\frac2N$ and $q>1+\frac2M$. Since $M<N$, the first condition in \eqref{eq:H} is void. If $N\le2$, then $(M,N)=(1,2)$ and the second condition is void as well. If $N\ge3$, we use $p-1>\frac{2N}{MN+2N-2M}$ and $q-\frac2N>1+\frac2M-\frac2N=\frac{MN+2N-2M}{MN}$, and we obtain
\begin{equation*}
M(p-1)\Big(q-\frac2N\Big)>M\cdot\frac{2N}{MN+2N-2M}\cdot\frac{MN+2N-2M}{MN}=2 .
\end{equation*}
Hence Theorem~\ref{thm:C} applies, and it gives global solutions that are bounded on $\R^{M+N}\times(0,\infty)$ for all sufficiently small nonnegative data in $X$. These data may be taken nontrivial, so that $(p,q)\in\mathcal G(M,N)$. The case $M>N$ follows by exchanging the roles of $(U,x,M,p)$ and $(V,y,N,q)$, which exchanges $\alpha$ and $\beta$.

We turn to (ii). Let $M=N=n$ and $p=q$. Then $\alpha=\beta=\frac1{p-1}$, so that $\alpha\ge\frac n2$ if and only if $p\le1+\frac2n$. We also have $p_c(n)<1+\frac2n$, because $\sqrt{1+n^2}<n+1$. Hence the interval $(p_c(n),1+\frac2n]$ is nonempty, and by Corollary~\ref{cor:diag} small localized data give global bounded solutions for every $p$ in it. The last assertion follows from (i) and (ii).
\end{proof}

\begin{remark}\label{rem:notMN}
For the Escobedo--Herrero system in $\R^n$, the critical curve depends only on $n$. For \eqref{eq:system} this is no longer true. Take $(M,N)=(4,4)$ and $(M,N)=(1,7)$, so that $M+N=8$ in both cases, and let $p=q=\frac85$. Since $\frac85>1+\frac24$ and $M=N$, Theorem~\ref{thm:C} gives $(\frac85,\frac85)\in\mathcal G(4,4)$. On the other hand, $pq=\frac{64}{25}<3=1+\frac2{\min\{1,7\}}$, so Theorem~\ref{thm:B} gives $(\frac85,\frac85)\notin\mathcal G(1,7)$. We conclude that $\mathcal G(4,4)\neq\mathcal G(1,7)$.

The critical curve is not given by scaling either. The scaling \eqref{eq:scaling} is the same as for the Escobedo--Herrero system in $\R^{M+N}$, and the usual scaling heuristics would therefore predict the threshold $\frac{M+N}2=\max\{\alpha,\beta\}$. However, the blow-up region of Corollary~\ref{cor:blowup} strictly contains \eqref{eq:regA} for every $M,N\ge1$. Indeed, if $\frac{M+N}2=\alpha\ge\beta$, then $\frac M2+\frac N{2q}<\alpha$, and by continuity this strict inequality persists in a neighborhood of $(p,q)$. Since $\alpha$ and $\beta$ are decreasing in $p$ and in $q$, this neighborhood contains points with $\max\{\alpha,\beta\}<\frac{M+N}2$, that is, points outside \eqref{eq:regA}. The case $\frac{M+N}2=\beta\ge\alpha$ is symmetric. A heat equation whose Fujita exponent is not given by scaling was exhibited by Cazenave, Dickstein and Weissler \cite{CDW2008}, for a nonlinearity that is nonlocal in time. Fino and Torebek \cite{FinoTorebek2026} recently exhibited another class of parabolic problems with the same feature. In their case the reason is a nonlocal nonlinearity, whereas here it is the partial diffusion.
\end{remark}

\section{The partially degenerate example of Fila, Levine and Uda}\label{sec:FLU}

In this section we prove Theorem~\ref{thm:FLU} and Corollary~\ref{cor:FLUlevine}. The blow-up part combines the test-function argument of Theorem~\ref{thm:A} with the generation estimates and the Kaplan-type argument of Sections~\ref{subsec:kaplan} and~\ref{sec:blowup}. In the critical case $\beta=\frac{q-1}2$, the third nonlinear generation provides a logarithmic gain, as in Theorem~\ref{thm:critical}. The global part is proved by comparison with explicit envelopes, as in Theorem~\ref{thm:E}. Here a single term for each component suffices, because $u$ is concentrated in one variable only, which is one-dimensional, so that the near field and the far field of $v$ are of the same order.

\subsection{Setting}
We write $\Sx(t)$ for the heat semigroup in the variable $x\in\R$, acting on functions of $(x,y)$, which is the partial semigroup of Section~\ref{subsec:notation} with $M=1$. We write $\mathbb S(t)$ for the heat semigroup of $\R^2$. Then $\mathbb S(t)=\Sx(t)\Sy(t)$, where $\Sy$ is the partial semigroup with $N=1$. A \emph{mild solution} of \eqref{eq:FLU} on $(0,T)$ is a pair of nonnegative measurable functions, bounded on $\R^2\times(0,T')$ for every $T'<T$, such that, for almost every $t\in(0,T)$,
\begin{equation*}
u(t)=\Sx(t)u_0+\int_0^t\Sx(t-s)v(s)^p\dd s,\qquad v(t)=\mathbb S(t)v_0+\int_0^t\mathbb S(t-s)u(s)^q\dd s .
\end{equation*}
This is the setting of Remark~\ref{rem:subspaces} with $d=2$, $E_1=\R\times\{0\}$ and $E_2=\R^2$. In particular, Lemmas~\ref{lem:lwp}, \ref{lem:weak} and~\ref{lem:trivial} hold for \eqref{eq:FLU}, and so does the identity \eqref{eq:restart}, with the same proofs. As before, we may assume that the integral identities hold for every $t\in(0,T)$. We also use the boxes $D_t:=B^1_{\sqrt t/2}\times B^1_{\sqrt t/2}$ of Section~\ref{sec:blowup}, with $M=N=1$.

\begin{lemma}\label{lem:FLUpos}
Let $(u,v)$ be a mild solution of \eqref{eq:FLU} on $(0,T)$ with nonnegative bounded data, not both equal to zero almost everywhere. Then, for every $t_0\in(0,T)$ and every $\rho>0$, there exists $c>0$ such that $u(t_0)\ge c$ and $v(t_0)\ge c$ almost everywhere in $B^1_\rho\times B^1_\rho$.
\end{lemma}

\begin{proof}
Assume first that $v_0\not\equiv0$. Then $\iint_{B^1_R\times B^1_R}v_0=:m_0>0$ for some $R\ge1$. For $s\in[t_0/2,t_0]$ and $|x|,|y|\le2\rho$, every point $(x',y')\in B^1_R\times B^1_R$ satisfies $|x-x'|^2+|y-y'|^2\le2(2\rho+R)^2$. Hence
\begin{equation*}
v(x,y,s)\ge(\mathbb S(s)v_0)(x,y)\ge(4\pi s)^{-1}e^{-(2\rho+R)^2/(2s)}m_0\ge\kappa_0>0 ,
\end{equation*}
where $\kappa_0$ depends only on $t_0,\rho,R,m_0$. In particular $v(t_0)\ge\kappa_0$ in $B^1_\rho\times B^1_\rho$. Next, for $|x|\le\rho$ and $0<\tau\le t_0/2$ we have $B^1_\rho(x)\subset B^1_{2\rho}$, and therefore
\begin{equation*}
\Sx(\tau)\mathbf 1_{B^1_{2\rho}}(x)\ge\int_{B^1_\rho}G^{(1)}_\tau(z)\dd z=\int_{B^1_{\rho/\sqrt\tau}}G^{(1)}_1(w)\dd w\ge\int_{B^1_{\rho\sqrt{2/t_0}}}G^{(1)}_1(w)\dd w=:\kappa_1>0 .
\end{equation*}
Keeping only $s\in[t_0/2,t_0]$ in the integral identity for $u$, we obtain $u(t_0)\ge\frac{t_0}2\kappa_0^p\kappa_1$ almost everywhere in $B^1_\rho\times B^1_\rho$.

Assume now that $v_0\equiv0$, so that $u_0\not\equiv0$. If $v(t_0/2)=0$ almost everywhere, then $\int_0^{t_0/2}\mathbb S(t_0/2-s)u(s)^q\dd s=0$ almost everywhere. We integrate over $\R^2$ and use $\int\mathbb S(\tau)g=\int g$ for $g\ge0$. We obtain $u=0$ almost everywhere in $\R^2\times(0,t_0/2)$. As in the proof of Lemma~\ref{lem:trivial}, the identity $0=u(s)\ge\Sx(s)u_0\ge0$ then forces $u_0=0$, a contradiction. Hence $v(t_0/2)\not\equiv0$. By \eqref{eq:restart}, $(u(t_0/2+\cdot),v(t_0/2+\cdot))$ is a mild solution with data $(u(t_0/2),v(t_0/2))$, and the first case, applied at the time $t_0/2$, gives the claim.
\end{proof}

\begin{lemma}\label{lem:FLUavg}
Let $(u,v)$ be a mild solution of \eqref{eq:FLU} on $(0,T)$, where $0<T\le\infty$. Let $0\le t<T$ and $R>0$, put $\phi:=\phi^{(1)}_R$ and $\lambda:=\lambda^{(1)}R^{-2}$, and define
\begin{equation*}
f(\tau):=\iint u(x,y,t+\tau)\phi(x)\phi(y)\dd x\dd y,\qquad g(\tau):=\iint v(x,y,t+\tau)\phi(x)\phi(y)\dd x\dd y,
\end{equation*}
for $0\le\tau<T-t$. Then $f$ and $g$ are measurable and bounded on $[0,\tau_1]$ for every $\tau_1<T-t$, and for $0\le\tau'\le\tau<T-t$,
\begin{equation*}
\begin{aligned}
f(\tau)&\ge e^{-\lambda(\tau-\tau')}f(\tau')+\int_{\tau'}^\tau e^{-\lambda(\tau-\sigma)}g(\sigma)^p\dd\sigma,\\
g(\tau)&\ge e^{-2\lambda(\tau-\tau')}g(\tau')+\int_{\tau'}^\tau e^{-2\lambda(\tau-\sigma)}f(\sigma)^q\dd\sigma .
\end{aligned}
\end{equation*}
\end{lemma}

\begin{proof}
The inequality for $f$ is proved exactly as the first inequality of \eqref{eq:average}. For $g$, we use $\mathbb S(\tau)=\Sx(\tau)\Sy(\tau)$ and apply \eqref{eq:dirichlet} twice. For $0\le h\in L^\infty(\R^2)$, we first apply it in $x$, for almost every $y$, to the function $\Sy(\tau)h\ge0$, and then in $y$, for almost every $x$, to $h$. We obtain
\begin{equation*}
\iint(\mathbb S(\tau)h)\,\phi(x)\phi(y)\dd x\dd y\ge e^{-\lambda\tau}\iint(\Sy(\tau)h)\,\phi(x)\phi(y)\dd x\dd y\ge e^{-2\lambda\tau}\iint h\,\phi(x)\phi(y)\dd x\dd y .
\end{equation*}
The rest of the proof of Lemma~\ref{lem:average} applies without change, Jensen's inequality included.
\end{proof}

\subsection{Blow-up}
We first establish lower bounds for the first two nonlinear generations created by the core of $u$.

\begin{lemma}\label{lem:FLUgen}
Let $1<q<3$, and let $(u,v)$ be a mild solution of \eqref{eq:FLU} on $(0,T)$, where $0<T\le\infty$, such that $u_0\ge c_0$ almost everywhere in $B^1_1\times B^1_1$ for some $c_0>0$. Put $\gamma_*:=\frac32-\frac{p(q-1)}2$. There exist $c>0$ and $s_1\ge4$, depending only on $p,q,c_0$, such that, for almost every $(x,y)$ in the indicated sets,
\begin{align}
v(x,y,s)&\ge c\,s^{\frac{1-q}2} &&\text{if }(x,y)\in D_s,\ s_1\le s<T,\label{eq:FLUgen1}\\
u(x,y,t)&\ge c\,t^{-\frac12}|y|^{2\gamma_*} &&\text{if }|x|\le\sqrt t,\ \sqrt{s_1}\le|y|\le\tfrac{\sqrt t}8,\ 4\le t<T.\label{eq:FLUgen2}
\end{align}
\end{lemma}

\begin{proof}
The constants $c$ below are positive and depend only on $p,q,c_0$. For $\sigma\ge1$ and $|x|\le\sqrt\sigma$ we have $(|x|+1)^2\le4\sigma$, so that $\Sx(\sigma)\mathbf 1_{B^1_1}(x)\ge2(4\pi\sigma)^{-1/2}e^{-1}$. Since $u_0\ge c_0\mathbf 1_{B^1_1}(x)\mathbf 1_{B^1_1}(y)$, we obtain
\begin{equation*}
u(x,y,\sigma)\ge\Sx(\sigma)u_0(x,y)\ge c\,\sigma^{-1/2}\mathbf 1_{B^1_1}(y)\qquad\text{for }|x|\le\sqrt\sigma,\ \sigma\ge1 .
\end{equation*}

\emph{Proof of \eqref{eq:FLUgen1}.} Let $4\le s<T$ and $(x,y)\in D_s$. For $\sigma\in[1,s/2]$, $|x'|\le\sqrt\sigma$ and $|y'|\le1$, we have $|x-x'|\le\frac{\sqrt s}2+\sqrt{s/2}\le\frac54\sqrt s$ and $|y-y'|\le\frac{\sqrt s}2+1\le\sqrt s$, so that $|x-x'|^2+|y-y'|^2\le\frac{41}{16}s$. Since $s-\sigma\in[s/2,s]$, the heat kernel of $\R^2$ satisfies $G^{(2)}_{s-\sigma}(x-x',y-y')\ge(4\pi s)^{-1}e^{-41/32}$. The set of such $(x',y')$ has measure $4\sqrt\sigma$. Keeping only $\sigma\in[1,s/2]$ in the integral identity for $v$, we infer that
\begin{equation*}
v(x,y,s)\ge\int_1^{s/2}\mathbb S(s-\sigma)u(\sigma)^q\dd\sigma\ge c\,s^{-1}\int_1^{s/2}\sigma^{\frac{1-q}2}\dd\sigma .
\end{equation*}
Since $q<3$, the last integral equals $\frac2{3-q}\big((s/2)^{\frac{3-q}2}-1\big)$, which is at least $\frac1{3-q}(s/2)^{\frac{3-q}2}$ as soon as $(s/2)^{\frac{3-q}2}\ge2$. This gives \eqref{eq:FLUgen1} for $s\ge s_1$, with $s_1\ge4$ chosen accordingly.

\emph{Proof of \eqref{eq:FLUgen2}.} Let $4\le t<T$, $|x|\le\sqrt t$ and $\sqrt{s_1}\le|y|\le\frac{\sqrt t}8$, and put $\sigma_0:=4|y|^2$. For $\sigma\in[\sigma_0,2\sigma_0]$ we have $\sigma\ge s_1$, $\sigma\le\frac t8$ and $|y|=\frac{\sqrt{\sigma_0}}2\le\frac{\sqrt\sigma}2$. Hence $(x',y)\in D_\sigma$ for $|x'|\le\frac{\sqrt\sigma}2$, and \eqref{eq:FLUgen1} gives $v(x',y,\sigma)^p\ge c\,\sigma^{\frac{p(1-q)}2}$. Moreover, $t-\sigma\ge\frac{7t}8$ and $|x-x'|\le\sqrt t+\frac{\sqrt\sigma}2\le\frac54\sqrt t$, so that $G^{(1)}_{t-\sigma}(x-x')\ge(4\pi t)^{-1/2}e^{-1}$. Keeping only $\sigma\in[\sigma_0,2\sigma_0]$ in the integral identity for $u$, we obtain
\begin{equation*}
u(x,y,t)\ge c\,t^{-1/2}\int_{\sigma_0}^{2\sigma_0}\sigma^{\frac{p(1-q)}2+\frac12}\dd\sigma\ge c\,t^{-1/2}\sigma_0^{\gamma_*},
\end{equation*}
whatever the sign of $\gamma_*$. Since $\sigma_0^{\gamma_*}=4^{\gamma_*}|y|^{2\gamma_*}$, this is \eqref{eq:FLUgen2}.
\end{proof}

\begin{proof}[Proof of Theorem~\ref{thm:FLU}(i)]
\emph{Step 1: the case $\max\{\alpha,\beta\}\ge1$.} The proof of Theorem~\ref{thm:A} applies verbatim with $M=N=1$, the operator $L_y$ being replaced by $\partial_t+\partial_x^2+\partial_y^2$. Indeed, with $R_1=R_2=\sqrt T$, the bounds of Lemma~\ref{lem:cutoff} hold for this operator, because $T^{-1}+R_1^{-2}+R_2^{-2}\le3T^{-1}$. In the critical case, the support of the derivatives of $\varphi$ is contained in $\{T\le t\le2T\}\cup\{\sqrt T\le|x|\le\sqrt{2T}\}\cup\{\sqrt T\le|y|\le\sqrt{2T}\}$, which escapes to infinity as $T\to\infty$. This gives blow-up when $\max\{\alpha,\beta\}\ge1$, as announced in \cite[p.~812]{FilaLevineUda1994}.

It remains to treat the case $\max\{\alpha,\beta\}<1$ and $\alpha\ge\frac{q+1}{2q}$. Since $q\alpha=\beta+1$, the last condition reads $\beta\ge\frac{q-1}2$, and together with $\beta<1$ it gives $q<3$. Suppose that $(u,v)$ is a global mild solution with nontrivial data. By Lemma~\ref{lem:FLUpos} and \eqref{eq:restart}, we may assume that $u_0\ge c_0$ almost everywhere in $B^1_1\times B^1_1$ for some $c_0>0$, so that Lemma~\ref{lem:FLUgen} applies with $T=\infty$.

\emph{Step 2: the case $\beta>\frac{q-1}2$.} Fix $t\ge s_1$, and apply Lemma~\ref{lem:FLUavg} at time $t$ with $R=\sqrt t/2$, so that $\lambda=4\lambda^{(1)}/t$. We take $\tau'=0$, and we drop the term $e^{-\lambda\tau}f(0)$. Then $(f,g)$ satisfies the second system of inequalities of Lemma~\ref{lem:ode} with $\Lambda:=2\lambda=8\lambda^{(1)}/t$. Since $\phi(x)\phi(y)$ is a probability density supported in $\overline{D_t}$, \eqref{eq:FLUgen1} gives $g(0)\ge c\,t^{\frac{1-q}2}$. Lemma~\ref{lem:ode} then yields
\begin{equation*}
c\,t^{\frac{1-q}2}\le g(0)<K_*(q,p)\,(8\lambda^{(1)})^\beta\,t^{-\beta}\qquad\text{for all }t\ge s_1 ,
\end{equation*}
which is impossible for $t$ large, because $\frac{1-q}2+\beta>0$.

\emph{Step 3: the case $\beta=\frac{q-1}2$.} This identity means $2(q+1)=(q-1)(pq-1)$, that is, $pq^2-pq-3q-1=0$. Hence
\begin{equation*}
2q\gamma_*=3q+pq-pq^2=-1 .
\end{equation*}
Put $y_1:=\sqrt{s_1}$, and let $t\ge256\,y_1^2$ and $(x,y)\in D_t$. For $s\in[t/4,t/2]$, we consider the set $A_s:=\{(x',y'):|x'|\le\sqrt s,\ y_1\le|y'|\le\frac{\sqrt s}8\}$, which is nonempty because $s\ge64y_1^2$. By \eqref{eq:FLUgen2}, we have $u(x',y',s)^q\ge c\,s^{-q/2}|y'|^{2q\gamma_*}=c\,s^{-q/2}|y'|^{-1}$ on $A_s$. Moreover, $t-s\in[t/2,3t/4]$, $|x-x'|\le\frac{\sqrt t}2+\sqrt{t/2}\le\frac54\sqrt t$ and $|y-y'|\le\frac{\sqrt t}2+\frac{\sqrt t}{8}$, so that $G^{(2)}_{t-s}(x-x',y-y')\ge(4\pi t)^{-1}e^{-1}$. Since
\begin{equation*}
\iint_{A_s}|y'|^{-1}\dd x'\dd y'=4\sqrt s\,\log\frac{\sqrt s}{8y_1},
\end{equation*}
keeping only $s\in[t/4,t/2]$ in the integral identity for $v$, and using $s^{\frac{1-q}2}\ge(t/2)^{\frac{1-q}2}$, we obtain
\begin{equation*}
v(x,y,t)\ge c\,t^{-1}\int_{t/4}^{t/2}s^{\frac{1-q}2}\log\frac{\sqrt s}{8y_1}\dd s\ge c\,t^{\frac{1-q}2}\log\frac{\sqrt t}{16y_1}=c\,t^{-\beta}\log\frac{\sqrt t}{16y_1}
\end{equation*}
for $(x,y)\in D_t$. Arguing as in Step~2, we get $c\,t^{-\beta}\log\frac{\sqrt t}{16y_1}<K_*(q,p)(8\lambda^{(1)})^\beta t^{-\beta}$ for all large $t$, which is impossible.
\end{proof}

\subsection{Global existence}
We use the envelopes
\begin{equation}\label{eq:FLUenv}
\begin{aligned}
F_v(x,y,t)&:=T^{a-1}\Big(1+\frac{x^2}T\Big)^{-1}\Big(1+\frac{y^2}T\Big)^{-1},\\
F_u(x,y,t)&:=T^{\gamma-\frac12}\Big(1+\frac{x^2}T\Big)^{-1}(1+|y|)^{-2\kappa}\Big(1+\frac{y^2}T\Big)^{-(p-\kappa)},
\end{aligned}
\end{equation}
where $T=1+t$, and where the numbers $a,\gamma,\kappa\ge0$, with $\gamma\kappa=0$, are chosen below. The exponent $a$ measures the growth of the mass of $v$, and $\gamma$ the growth of the partial mass $\int u\dd x$. The factor $(1+|y|)^{-2\kappa}$ is the tail of this partial mass, which $u$ inherits from the source $v^p$, since $u$ does not diffuse in $y$. We set
\begin{equation*}
c:=p(1-a)-\frac12,\qquad E:=q\gamma+2-\frac q2-\min\Big\{q\kappa,\frac12\Big\}.
\end{equation*}

\begin{lemma}\label{lem:FLUparam}
Assume that $\beta<1$ and $\alpha<\frac{q+1}{2q}$. Then there exist numbers $a,\gamma,\kappa$ with $0\le a<1$, $0\le\gamma<\frac12$ and $\kappa\ge0$ such that $E<a$ and one of the following holds:
\begin{enumerate}
\item[(A)] $c\le1$, $\kappa=0$, $\gamma>0$ and $\gamma\ge1-c$;
\item[(B)] $c>1$, $\gamma=0$, $0<\kappa<c-1$ and $2q\kappa\ne1$.
\end{enumerate}
\end{lemma}

\begin{proof}
The assumption $\alpha<\frac{q+1}{2q}$ means $\beta<\frac{q-1}2$, that is, $1-\beta>\frac{3-q}2$. Together with $\beta<1$, we get $1-\beta>\max\{0,\frac{3-q}2\}$. We shall use the identity
\begin{equation}\label{eq:FLUid}
q+2-pq(1-a)=a-(pq-1)(1-\beta-a),
\end{equation}
which follows from $(pq-1)(1-\beta)=pq-q-2$.

\emph{Case $\beta<\frac3{2p}$.} Then $\max\{0,1-\frac3{2p}\}<1-\beta$, and we fix $a$ with $\max\{0,1-\frac3{2p}\}\le a<1-\beta$. Thus $c\le1$. We put $\kappa:=0$ and $\gamma:=1-c+\eta$, with $\eta:=\frac{(pq-1)(1-\beta-a)}{2q}>0$, so that $\gamma>0$ and $\gamma\ge1-c$. By \eqref{eq:FLUid},
\begin{equation*}
E=q\Big(\frac32-p(1-a)+\eta\Big)+2-\frac q2=q+2-pq(1-a)+q\eta=a-\frac{(pq-1)(1-\beta-a)}2<a .
\end{equation*}
Moreover, $E<a<1$ gives $q\gamma<\frac q2-1$, so that $\gamma<\frac12$. Hence (A) holds.

\emph{Case $\beta\ge\frac3{2p}$.} Then $1-\frac3{2p}\ge1-\beta>\max\{0,\frac{3-q}2\}$, and we fix $a$ with $\max\{0,\frac{3-q}2\}<a<1-\beta$. Thus $a>0$ and $a<1-\frac3{2p}$, that is, $c>1$. We put $\gamma:=0$. If $q(c-1)>\frac12$, we choose $\kappa\in(\frac1{2q},c-1)$. Then $\min\{q\kappa,\frac12\}=\frac12$ and $E=\frac{3-q}2<a$. If $q(c-1)\le\frac12$, we put $\kappa_0:=\frac1q(2-\frac q2-a)$. By \eqref{eq:FLUid},
\begin{equation*}
q(c-1)-q\kappa_0=pq(1-a)-\frac{3q}2-2+\frac q2+a=(pq-1)(1-\beta-a)>0,
\end{equation*}
so that $\kappa_0<c-1$, and we choose $\kappa\in(\max\{0,\kappa_0\},c-1)$. Then $q\kappa<q(c-1)\le\frac12$, so that $2q\kappa\ne1$, and $E=2-\frac q2-q\kappa<2-\frac q2-q\kappa_0=a$. In both subcases, (B) holds.
\end{proof}

\begin{lemma}\label{lem:FLUenv}
Let $a,\gamma,\kappa$ be as in Lemma~\ref{lem:FLUparam}. There exists $C$, depending only on $p,q,a,\gamma,\kappa$, such that, for all $t>0$,
\begin{equation*}
\int_0^t\Sx(t-s)F_v(s)^p\dd s\le C\,F_u(t),\qquad \int_0^t\mathbb S(t-s)F_u(s)^q\dd s\le C\,F_v(t).
\end{equation*}
\end{lemma}

\begin{proof}
We write $S=1+s$, and we note that $c-1<p$, so that $p-\kappa>0$ in case (B).

\emph{The first inequality.} We have $F_v(s)^p=S^{p(a-1)}(1+x^2/S)^{-p}(1+y^2/S)^{-p}$. Since $S+(t-s)=T$, Lemma~\ref{lem:heatscaled} with $d=1$ and $r=p>\frac12$ gives $\Sx(t-s)(1+|\cdot|^2/S)^{-p}\le C(S/T)^{1/2}(1+x^2/T)^{-1}$. Hence
\begin{equation*}
\int_0^t\Sx(t-s)F_v(s)^p\dd s\le C\,T^{-1/2}\Big(1+\frac{x^2}T\Big)^{-1}\int_0^tS^{-c}\Big(1+\frac{y^2}S\Big)^{-p}\dd s .
\end{equation*}
In case (A), Lemma~\ref{lem:timeint2}(ii) with $\sigma=\gamma$ bounds the last integral by $C\,T^{\gamma}(1+y^2/T)^{-p}$. In case (B), Lemma~\ref{lem:timeint2}(i), with $c>1$ and $\ell=p>c-1$, bounds it by
\begin{equation*}
C(1+|y|)^{2-2c}\Big(1+\frac{y^2}T\Big)^{-(p-c+1)}\le C(1+|y|)^{-2\kappa}\Big(1+\frac{y^2}T\Big)^{-(p-\kappa)} .
\end{equation*}
Indeed, the quotient of the two sides equals $\big((1+|y|)^{-2}(1+y^2/T)\big)^{c-1-\kappa}\le1$. In both cases we obtain the bound $C\,F_u(t)$.

\emph{The second inequality.} We have $F_u(s)^q=S^{q(\gamma-\frac12)}(1+x^2/S)^{-q}f_S(y)$, where
\begin{equation*}
f_S(y):=(1+|y|)^{-2q\kappa}\Big(1+\frac{y^2}S\Big)^{-q(p-\kappa)}
\end{equation*}
is the function of Lemma~\ref{lem:heatmixed} with $d=1$, $a'=2q\kappa$ and $b'=q(p-\kappa)$ in place of $a$ and $b$. Its assumptions hold, because $a'\neq1$ and $a'+2b'=2pq>1$. Note that $\frac{(1-a')_+}2=(\frac12-q\kappa)_+$ and $\frac{a'}2+b'=pq$. As above, Lemma~\ref{lem:heatscaled} gives $\Sx(t-s)(1+|\cdot|^2/S)^{-q}\le C(S/T)^{1/2}(1+x^2/T)^{-1}$, and $\mathbb S(t-s)F_u(s)^q$ is the product of this function with $S^{q(\gamma-\frac12)}\Sy(t-s)f_S$.

Let $s\in(0,t/2)$. Then $1+t-s\ge S$ and $1+t-s\in[T/2,T]$. Lemma~\ref{lem:heatmixed}(i) gives
\begin{equation*}
\Sy(t-s)f_S\le C\,S^{(\frac12-q\kappa)_+}T^{-1/2}\Big(1+\frac{y^2}T\Big)^{-pq}\le C\,S^{(\frac12-q\kappa)_+}T^{-1/2}\Big(1+\frac{y^2}T\Big)^{-1}.
\end{equation*}
Since $q(\gamma-\frac12)+\frac12+(\frac12-q\kappa)_+=E-1$, the contribution of $(0,t/2)$ is at most
\begin{equation*}
C\,T^{-1}\Big(1+\frac{x^2}T\Big)^{-1}\Big(1+\frac{y^2}T\Big)^{-1}\int_0^tS^{E-1}\dd s\le C\,F_v(t).
\end{equation*}
Indeed, $\int_0^tS^{E-1}\dd s$ is at most $\frac1{|E|}\max\{1,T^E\}$ if $E\ne0$, and at most $\log T$ if $E=0$. Since $E<a$ and $a\ge0$, it is at most $C\,T^a$ in all cases.

Let now $s\in(t/2,t)$. Then $S\in[T/2,T]$, so that $S^{q(\gamma-\frac12)}\le2^{q/2}T^{q(\gamma-\frac12)}$, because $\gamma<\frac12$. Moreover $f_S\le f_T$, and $\Sy$ preserves the order. By Lemma~\ref{lem:potential}, with $m=\min\{2q\kappa,1\}<2$, so that $(\sigma,\mu)=(1-\frac m2,0)$, we have
\begin{equation*}
\int_{t/2}^t\Sy(t-s)f_T\dd s\le\int_0^T\big(e^{\tau\Delta_y}f_T\big)\dd\tau\le C\,T^{1-\frac m2}\Big(1+\frac{y^2}T\Big)^{-pq}.
\end{equation*}
Since $\frac m2=\min\{q\kappa,\frac12\}$, the contribution of $(t/2,t)$ is at most $C\,T^{E-1}(1+x^2/T)^{-1}(1+y^2/T)^{-1}$, which is at most $C\,F_v(t)$ because $E<a$ and $T\ge1$.
\end{proof}

\begin{proof}[Proof of Theorem~\ref{thm:FLU}(ii)]
We fix the numbers $a,\gamma,\kappa$ given by Lemma~\ref{lem:FLUparam}, and we denote by $C_1$ the constant of Lemma~\ref{lem:FLUenv}. We put $m:=2p$, and we assume that the data satisfy
\begin{equation*}
0\le u_0(x,y),\,v_0(x,y)\le\varepsilon(1+|x|)^{-2p}(1+|y|)^{-2p}.
\end{equation*}
By Lemma~\ref{lem:heatpower} with $d=1$, applied in $x$ for almost every $y$, we have
\begin{equation*}
\Sx(t)u_0\le C\varepsilon\,T^{-1/2}\Big(1+\frac{x^2}T\Big)^{-p}(1+|y|)^{-2p}\le C_0\varepsilon\,F_u(t),
\end{equation*}
because $T^\gamma\ge1$ and $(1+|y|)^{-2p}\le(1+|y|)^{-2\kappa}(1+y^2/T)^{-(p-\kappa)}$, which follows from $1+y^2/T\le(1+|y|)^2$. In the same way, Lemma~\ref{lem:heatpower}, applied in $x$ and then in $y$, gives $\mathbb S(t)v_0\le C_0\varepsilon\,F_v(t)$, because $a\ge0$. We put $A:=2C_0$, choose $\varepsilon_0>0$ such that $C_1(A\varepsilon_0)^{p-1}\le\frac12$ and $C_1(A\varepsilon_0)^{q-1}\le\frac12$, and set $(\bar u,\bar v):=A\varepsilon(F_u,F_v)$ for $0<\varepsilon\le\varepsilon_0$. By Lemma~\ref{lem:FLUenv}, the right-hand sides of the integral identities, evaluated at $(\bar u,\bar v)$, are bounded by $(\bar u,\bar v)$. As in the proof of Theorem~\ref{thm:E}, the monotone iterates starting from $(0,0)$ converge to a global mild solution bounded by $(\bar u,\bar v)$, which is the solution of \eqref{eq:FLU} by uniqueness. Finally, $F_u\le T^{\gamma-\frac12}$ and $F_v\le T^{a-1}$, and the decay estimate holds with $\varrho:=\min\{\frac12-\gamma,1-a\}>0$.
\end{proof}

\begin{remark}\label{rem:FLU}
(i) In the proof of Theorem~\ref{thm:FLU}(ii), the mass of $v$ may grow like $T^a$. When $q<3$, Lemma~\ref{lem:FLUparam} requires $a>\frac{3-q}2$. This growth is genuine. Indeed, \eqref{eq:FLUgen1} shows that, for every nontrivial global solution with $q<3$, the integral of $v(t)$ over $D_t$ is at least $c\,t^{\frac{3-q}2}$ for large $t$. In particular $\|v(t)\|_\infty\ge c\,t^{\frac{1-q}2}$, which is slower than the linear rate $t^{-1}$.

(ii) As in Remark~\ref{rem:levine}(i), large data always lead to blow-up for \eqref{eq:FLU}. One applies Lemma~\ref{lem:FLUavg} with $t=0$ and $R=1$, and then Lemma~\ref{lem:ode}.

(iii) The slaving mechanism of Theorem~\ref{thm:B} gives nothing new for \eqref{eq:FLU}, see Remark~\ref{rem:subspaces}. In the proof of Lemma~\ref{lem:FLUenv}, the near-field contribution to $v$, that is, the contribution of the times $s\in(t/2,t)$, has the same order $T^{E-1}$ as the far-field contribution of the times $s\in(0,t/2)$. This reflects the fact that $u$ is concentrated only in the one-dimensional variable $y$. For this reason, the envelopes \eqref{eq:FLUenv} need only a single term for each component, in contrast with \eqref{eq:envelopes}.
\end{remark}

\section{Open problems}\label{sec:open}

We list some questions left open by the present work. They concern the large-time behavior of the solutions, the structure of the critical curve, data that are not localized, the range of exponents, and several extensions of the model.

The first problem concerns the large-time behavior of the global solutions of Theorem~\ref{thm:E}. The envelopes \eqref{eq:envelopes} are sharp up to an arbitrarily small loss in the exponents (Remark~\ref{rem:E}(i)), and one may ask for the exact asymptotic profiles. Heuristic~\ref{heur:reduced} suggests that, in the far field, $U(x,y,t)$ behaves like $P_U(y,t)\,G^{(M)}_t(x)$, where the partial mass $P_U$ has the tail $c|y|^{2-Np}$ for $1\ll|y|\ll\sqrt t$ when $Np>2$, and grows like $t^{1-Np/2}$ when $Np<2$. On the borderline sets, for instance when $\theta_U=0$ or $Np=2$, logarithmic corrections are expected. {In the blow-up region, Proposition~\ref{prop:lifespan} gives upper bounds for the life span of solutions with data of size $\varepsilon$, and Lemma~\ref{lem:lwp} shows that both components become unbounded at the blow-up time. Matching lower bounds for the life span, and the blow-up rates of the two components, remain open.}

The second problem concerns the critical curve itself. Corollary~\ref{cor:sharp} shows that it consists of at most three arcs, which correspond to the slaving mechanism and to the two far-field mechanisms. It would be interesting to know whether the three mechanisms can be distinguished at the level of the blow-up profile, for instance through the location of the blow-up set relative to the supports of the data.

The third problem concerns the class $X$. Proposition~\ref{prop:diagonal} and Remark~\ref{rem:shear} show that, for data that are small in $X$ but not localized, the threshold is governed by reduced systems of the type considered in Remark~\ref{rem:subspaces}, in which the two diffusion subspaces overlap in dimension $k\in\{0,\dots,\min\{M,N\}\}$. One may ask whether the threshold for small data in $X$ is the worst one among these reduced systems. One may also ask for the second critical exponents describing the role of the decay of the data, in the spirit of Lee and Ni \cite{LeeNi1992} and Wang \cite{Wang1993}. Here the decay can be prescribed independently in $x$, in $y$, and along oblique directions. {Theorem~\ref{thm:tails} gives the blow-up half of this question for product tails, at least away from the borderline cases $\min\{a,M\}+\min\{b,\frac Nq\}=2\alpha$ and $\min\{b,N\}+\min\{a,\frac Mp\}=2\beta$. For $(p,q)\in\mathcal G$, it is natural to ask which tails are compatible with small-data global existence. Heavy tails of the data feed the iteration \eqref{eq:iter} from the start, with positive initial values of $E_U$ or $E_V$, so that the answer should involve later generations as well, and not only the first one. Theorem~\ref{thm:E} requires a much faster power-law decay in both variables, and the optimal decay is not known.} The removal of the technical condition \eqref{eq:H} in Theorem~\ref{thm:C}, for data in $X$, is a related question.

The fourth problem concerns the range of exponents. Throughout the paper we assume that $p,q>1$, so that both nonlinearities are locally Lipschitz. For the classical weakly coupled system, Fujita-type results are also available when $pq>1$ and $\min\{p,q\}<1$ \cite{EscobedoHerrero1991} (see also \cite[Theorem~1.1(g)--(j)]{FilaLevineUda1994} and \cite[Remarks~3.2 and~4.2]{Uda1995}). In that range, mild solutions of \eqref{eq:system} need not be unique, and the comparison and fixed-point arguments of Section~\ref{sec:global} must be revisited. We expect the critical curve \eqref{eq:qstar} to persist, but we do not address this question here.

Finally, several extensions seem natural. One may replace $\Delta_x$ and $\Delta_y$ by the fractional Laplacians $-(-\Delta_x)^{s_1}$ and $-(-\Delta_y)^{s_2}$, which makes the scaling genuinely anisotropic, with $|x|\sim t^{1/(2s_1)}$ and $|y|\sim t^{1/(2s_2)}$. Scaling then suggests that the slaving threshold becomes $pq=1+2s_1/M$. Proving this requires test functions adapted to nonlocal operators, or an analog of Lemma~\ref{lem:average} for fractional semigroups. For weakly coupled systems with distinct fractional diffusions acting in the same variables, sufficient conditions for blow-up were obtained by Villa-Morales \cite{VillaMorales2014}. One may also add forcing terms, in the spirit of \cite{Majdoub2021,Majdoub2023,AAAAM2023,BBM2025c,MajdoubTorebek2026}, or Hardy--H\'enon weights, as in \cite{BBM2025b}. For the Escobedo--Herrero system with H\'enon-type weights $|x|^{\sigma_1}$ and $|x|^{\sigma_2}$, the critical exponents were determined only in part \cite[Section~5]{Uda1995}. For \eqref{eq:system}, such terms could shift the critical curve in ways that depend separately on the behavior of the weights in $x$ and in $y$. Lastly, the extension to noncomplementary diffusion subspaces begun in Remark~\ref{rem:subspaces} deserves a systematic study. This is the general setting of Levine's note \cite{Levine1996}. The present paper settles the case in which the two subspaces intersect trivially, and the Escobedo--Herrero theorem is the case in which they coincide. For the intermediate cases the critical curve is not known. The simplest of them is the example \eqref{eq:FLU} of Fila, Levine and Uda, in which $E_1\subset E_2$, and it is settled by Theorem~\ref{thm:FLU}. For general nested or overlapping subspaces, we expect that the methods of Sections~\ref{subsec:E} and~\ref{sec:FLU} apply, with partial masses taken over the two diffusion subspaces. When the subspaces have dimension at least three, near-field effects of the type found in Theorem~\ref{thm:E} should then play a role.

\appendix

\section{Proofs of the complementary results}\label{app:proofs}

This appendix contains the proofs of the results of Section~\ref{sec:intro} that are not needed for the identification of the critical curve. We prove Theorem~\ref{thm:C} for small data in $X$, then Theorem~\ref{thm:D}, whose envelopes are simpler than those of Theorem~\ref{thm:E}, and the results on slowly decaying data and on the life span. We end with some remarks on Theorem~\ref{thm:E}.

\subsection{Small-data global existence}
We prove Theorem~\ref{thm:C} by a contraction argument in a space that controls the $L^\infty$ norms with a decay in time and the four partial masses uniformly in time. The decay rates $(a,b)$ are chosen so that each nonlinearity is integrable in time along the decay of the other component.

\begin{proof}[Proof of Theorem~\ref{thm:C}]
The system \eqref{eq:system}, condition \eqref{eq:H} and the definition of $(a,b)$ are invariant under the exchange of $(U,x,M,p)$ and $(V,y,N,q)$. Hence we may assume that $M\le N$, so that $a=\frac M2$ and $b=\min\{\frac N2,\frac M2(q-\frac2N)\}$. We first collect three properties of $(a,b)$.

First, $\frac M2\le b\le\frac N2$. Indeed, $q-\frac2N>1+\frac2M-\frac2N\ge1$, so that $\frac M2(q-\frac2N)\ge\frac M2$, and $\frac N2\ge\frac M2$. Second, $a(q-1)>1$ and $b(p-1)>1$. The first inequality is $q>1+\frac2M$. For the second one, if $b=\frac N2$ it is $p>1+\frac2N$. Otherwise $\frac M2(q-\frac2N)<\frac N2$, which is impossible when $N=M$ and when $(M,N)=(1,2)$, because then $q-\frac2N\ge\frac NM$. Hence $N>\max\{M,2\}$, and $b(p-1)=\frac M2(p-1)(q-\frac2N)>1$ is exactly \eqref{eq:H}. Third, if $N\ge3$, then $a(q-\frac2N)\ge b$ by the definition of $b$.

Let $E$ be the space of pairs $(U,V)$ of measurable functions on $\R^{M+N}\times(0,\infty)$ such that
\begin{multline*}
|||(U,V)|||:=\operatorname*{ess\,sup}_{t>0}\Big(\jap t^{a}\|U(t)\|_\infty+\jap t^{b}\|V(t)\|_\infty\\
+\Mx(U(t))+\My(U(t))+\Mx(V(t))+\My(V(t))\Big)<\infty ,
\end{multline*}
with the convention of Section~\ref{sec:prelim} on essential suprema of partial masses. Then $E$ is a Banach space. Its completeness follows from Fatou's lemma, which shows that the partial masses are lower semicontinuous under almost everywhere convergence. For $0<r\le1$, let $\mathcal E_r$ be the closed subset of nonnegative pairs with $|||(U,V)|||\le r$, and let $\Gamma$ be the map defined by the right-hand sides of \eqref{eq:duhamel}. We estimate $\Gamma(U,V)$ for $(U,V)\in\mathcal E_r$. We write $\delta:=\|U_0\|_X+\|V_0\|_X$ and denote by $c$ constants depending only on $M,N,p,q$.

\emph{Linear terms.} By Lemma~\ref{lem:semigroup}, we have
\begin{equation*}
\|\Sx(t)U_0\|_\infty\le\min\{\|U_0\|_\infty,(4\pi t)^{-M/2}\Mx(U_0)\}\le c\delta\jap t^{-M/2}=c\delta\jap t^{-a},
\end{equation*}
and the partial masses of $\Sx(t)U_0$ are bounded by those of $U_0$. In the same way, $\|\Sy(t)V_0\|_\infty\le c\delta\jap t^{-N/2}\le c\delta\jap t^{-b}$.

\emph{Partial masses of the Duhamel terms.} Since $\Mx(V^p)\le\|V\|_\infty^{p-1}\Mx(V)$, Lemma~\ref{lem:semigroup} and \eqref{eq:massduhamel} give
\begin{equation*}
\Mx\Big(\int_0^t\Sx(t-s)V(s)^p\dd s\Big)\le\int_0^t\|V(s)\|_\infty^{p-1}\Mx(V(s))\dd s\le r^p\int_0^\infty\jap s^{-b(p-1)}\dd s\le cr^p,
\end{equation*}
and the last integral is finite because $b(p-1)>1$. The same bound holds for $\My$. Using $a(q-1)>1$, we obtain in the same way that both partial masses of $\int_0^t\Sy(t-s)U(s)^q\dd s$ are bounded by $cr^q$.

\emph{Decay of the Duhamel term for $U$.} By Lemma~\ref{lem:semigroup},
\begin{align*}
\|\Sx(t-s)V(s)^p\|_\infty&\le\min\Big\{\|V(s)\|_\infty^p,\ (4\pi(t-s))^{-M/2}\|V(s)\|_\infty^{p-1}\Mx(V(s))\Big\}\\
&\le r^p\min\Big\{\jap s^{-bp},\ (t-s)^{-\frac M2}\jap s^{-b(p-1)}\Big\}.
\end{align*}
For $t\le2$ we use the first term, and we obtain the bound $2r^p\le cr^p\jap t^{-a}$. For $t\ge2$ we split the integral. On $(0,t/2)$ we use the second term and $t-s\ge t/2$, which gives at most $cr^pt^{-M/2}\int_0^\infty\jap s^{-b(p-1)}\dd s\le cr^p\jap t^{-a}$. On $(t/2,t)$ we have $\jap s\simeq\jap t$. With $\tau=t-s$, the integral over $(t/2,t)$ is therefore at most $cr^p\jap t^{-b(p-1)}\,\mathcal J(t)$, where
\begin{equation*}
\mathcal J(t):=\int_0^{t/2}\min\{\jap t^{-b},\tau^{-M/2}\}\dd\tau .
\end{equation*}
If $M=1$, then $\mathcal J(t)\le\int_0^{t/2}\tau^{-1/2}\dd\tau\le c\jap t^{1/2}$, and $\jap t^{\frac12-b(p-1)}\le\jap t^{-\frac12}$ because $b(p-1)>1$. If $M=2$, then $\mathcal J(t)\le\int_0^{t/2}\min\{1,\tau^{-1}\}\dd\tau\le c\log(2+t)$, and $\jap t^{-b(p-1)}\log(2+t)\le c\jap t^{-1}$ because $b(p-1)>1$ strictly. If $M\ge3$, we use $\mathcal J(t)\le\frac t2\jap t^{-b}$, which yields the decay $\jap t^{1-bp}$. Since $1-bp=1-b(p-1)-b<-b\le-\frac M2$, we obtain again the rate $\jap t^{-a}$. In all cases we conclude that $\jap t^{a}\|\int_0^t\Sx(t-s)V(s)^p\dd s\|_\infty\le cr^p$.

\emph{Decay of the Duhamel term for $V$.} In the same way,
\begin{equation*}
\|\Sy(t-s)U(s)^q\|_\infty\le r^q\min\Big\{\jap s^{-aq},\ (t-s)^{-\frac N2}\jap s^{-a(q-1)}\Big\}.
\end{equation*}
For $t\le2$ the bound is trivial. On $(0,t/2)$ we get at most $cr^qt^{-N/2}\int_0^\infty\jap s^{-a(q-1)}\dd s\le cr^q\jap t^{-b}$, since $a(q-1)>1$ and $b\le\frac N2$. On $(t/2,t)$ we get at most $cr^q\jap t^{-a(q-1)}\tilde{\mathcal J}(t)$, where $\tilde{\mathcal J}(t):=\int_0^{t/2}\min\{\jap t^{-a},\tau^{-N/2}\}\dd\tau$. If $N=1$ or $N=2$, the same computations as above give the decay $\jap t^{-N/2}\le\jap t^{-b}$, because $a(q-1)>1$. If $N\ge3$, we use the identity $\int_0^\infty\min\{K,\tau^{-N/2}\}\dd\tau=\frac N{N-2}K^{1-2/N}$ for $K>0$. We obtain $\tilde{\mathcal J}(t)\le c\jap t^{-a(1-\frac2N)}$, hence the decay $\jap t^{-a(q-\frac2N)}\le\jap t^{-b}$ by the third property of $(a,b)$. We conclude that $\jap t^{b}\|\int_0^t\Sy(t-s)U(s)^q\dd s\|_\infty\le cr^q$.

\emph{Contraction.} Let $c_0$ be the constant of the linear terms and $c_1$ the constant of the nonlinear terms. We have shown that $|||\Gamma(U,V)|||\le c_0\delta+c_1(r^p+r^q)$ for $(U,V)\in\mathcal E_r$. For two pairs in $\mathcal E_r$, the inequality $|V^p-W^p|\le p(V^{p-1}+W^{p-1})|V-W|$ yields
\begin{equation*}
\|V^p-W^p\|_\infty\le2pr^{p-1}\jap s^{-b(p-1)}\|V-W\|_\infty,\qquad \Mx(V^p-W^p)\le2pr^{p-1}\jap s^{-b(p-1)}\Mx(V-W),
\end{equation*}
together with the analogous bounds for $\My$ and for $U^q$, with $a$ in place of $b$. These bounds have the same structure as those used above, with $r^p$ replaced by $2pr^{p-1}|||(U,V)-(\tilde U,\tilde V)|||$. Repeating the estimates, we get
\begin{equation*}
|||\Gamma(U,V)-\Gamma(\tilde U,\tilde V)|||\le c_1\big(2pr^{p-1}+2qr^{q-1}\big)|||(U,V)-(\tilde U,\tilde V)||| .
\end{equation*}
We now choose $r_0\le1$ such that $c_1(r_0^{p-1}+r_0^{q-1})\le\frac1{4\max\{p,q\}}$, and we set $\varepsilon_0:=r_0/(2c_0)$. Let $0<r\le r_0$ and $c_0\delta\le r/2$. Then $|||\Gamma(U,V)|||\le\frac r2+r\,c_1(r^{p-1}+r^{q-1})\le\frac r2+\frac r4<r$ on $\mathcal E_r$, and the Lipschitz constant of $\Gamma$ on $\mathcal E_r$ is at most $2\max\{p,q\}\,c_1(r^{p-1}+r^{q-1})\le\frac12$. We conclude that $\Gamma$ is a contraction of $\mathcal E_r$, and it has a unique fixed point there. For $r=r_0$, this fixed point is a mild solution on $(0,\infty)$, bounded on $\R^{M+N}\times(0,\infty)$, and by the uniqueness part of Lemma~\ref{lem:lwp} it is the solution of \eqref{eq:system}. Finally, if $0<\delta\le\varepsilon_0$, we may take $r=2c_0\delta\le r_0$. Since $\mathcal E_r\subset\mathcal E_{r_0}$, the fixed point in $\mathcal E_r$ coincides with the one in $\mathcal E_{r_0}$, and we obtain the stated bounds with $C=2c_0$.
\end{proof}

\begin{remark}\label{rem:H}
The conditions $p>1+2/N$ and $q>1+2/M$ express that each nonlinearity is integrable in time along the linear decay of the \emph{other} component. Assume that $M<N$. The proof measures $U$ with its linear rate $\jap t^{-M/2}$, but it only requires $V$ to decay like $\jap t^{-b}$ with $b=\min\{\frac N2,\frac M2(q-\frac2N)\}$. The rate $\frac M2(q-\frac2N)$ is the natural one for the Duhamel term of $V$. Indeed, this term is fed by $U^q$, which is of order $t^{-Mq/2}$ in $L^\infty$ and has partial masses of order $t^{-M(q-1)/2}$. When $N\ge3$, the smoothing effect of $\Sy$ over the last half of the time interval then gives the bound $t^{-M(q-1)/2}\int_0^{t/2}\min\{t^{-M/2},\tau^{-N/2}\}\dd\tau\simeq t^{-\frac M2(q-\frac2N)}$, as in the proof above. Condition \eqref{eq:H} is then exactly the requirement $b(p-1)>1$, which keeps the partial masses of $U$ bounded. In particular, \eqref{eq:H} holds when $q\ge\frac NM+\frac2N$, and it holds automatically on the diagonal $p=q>1+\frac2M$, since then $M(p-1)>2$ and $q-\frac2N>1$. For localized data, condition \eqref{eq:H} is not necessary. Indeed, by Lemma~\ref{lem:consistent}, every pair with $p>1+2/N$ and $q>1+2/M$ satisfies \eqref{eq:globalregion}, and Theorem~\ref{thm:E} applies. For data that are merely small in $X$, we do not know whether \eqref{eq:H} can be removed.
\end{remark}

\subsection{Single-term envelopes: proof of Theorem~\ref{thm:D}}
The proof is a comparison argument with envelopes consisting of a single term for each component. It uses Lemmas~\ref{lem:heatpower} and~\ref{lem:timeint}.

\begin{proof}[Proof of Theorem~\ref{thm:D}]
By \eqref{eq:nearfield}, we may fix numbers $\kappa_U,\kappa_V$ with
\begin{equation*}
\frac N{2q}<\kappa_U<\frac{Np-\max\{M,2\}}2,\qquad \frac M{2p}<\kappa_V<\frac{Mq-\max\{N,2\}}2 .
\end{equation*}
In particular $Np>2$ and $Mq>2$. We put $\ell_U:=p\kappa_V$ and $\ell_V:=q\kappa_U$, so that $2\ell_U>M$ and $2\ell_V>N$. For $t\ge0$ we write $T:=1+t$, and we define the envelopes
\begin{equation*}
\begin{aligned}
\Phi_U(x,y,t)&:=T^{-M/2}\Big(1+\frac{|x|^2}T\Big)^{-\ell_U}(1+|y|)^{-2\kappa_U},\\
\Phi_V(x,y,t)&:=T^{-N/2}\Big(1+\frac{|y|^2}T\Big)^{-\ell_V}(1+|x|)^{-2\kappa_V}.
\end{aligned}
\end{equation*}
The profile of $U$ in $x$ is a power law spread at the diffusive scale $\sqrt T$, while its profile in $y$ is a fixed tail, since $U$ does not diffuse in $y$. The same holds for $V$ with the roles of $x$ and $y$ exchanged. Note that $\Phi_V^p=T^{-Np/2}(1+|y|^2/T)^{-p\ell_V}(1+|x|)^{-2\ell_U}$, because $p\kappa_V=\ell_U$. Thus the source $\Phi_V^p$ has exactly the fixed $x$-tail that the semigroup $\Sx$ spreads into the $x$-profile of $\Phi_U$. We denote by $C$ constants depending only on $M,N,p,q,\kappa_U,\kappa_V$. We shall use repeatedly the following obvious fact: for $a,b\ge0$ and $\tau\in[T/2,T]$, we have $\tau^{-a}(1+|\xi|^2/\tau)^{-b}\le2^aT^{-a}(1+|\xi|^2/T)^{-b}$.

\emph{The envelope inequality for $U$.} We claim that
\begin{equation}\label{eq:envU}
\int_0^t\Sx(t-s)\Phi_V(s)^p\dd s\le C\,\Phi_U(t)\qquad\text{for all }t>0 .
\end{equation}
By Lemma~\ref{lem:heatpower} with $d=M$ and $m=2\ell_U$, we have, with $S:=1+s$,
\begin{equation*}
\Sx(t-s)\Phi_V(s)^p\le C\,S^{-\frac{Np}2}\Big(1+\frac{|y|^2}S\Big)^{-p\ell_V}(1+t-s)^{-\frac M2}\Big(1+\frac{|x|^2}{1+t-s}\Big)^{-\ell_U}.
\end{equation*}
We split the time integral at $s=t/2$. For $s\in(0,t/2)$ we have $1+t-s\in[T/2,T]$. Hence the $x$-dependent factor is at most $C\,T^{-M/2}(1+|x|^2/T)^{-\ell_U}$, and Lemma~\ref{lem:timeint} with $d=N$, $c=\frac{Np}2>1$ and $\ell=p\ell_V=pq\kappa_U>\frac{Np}2$ shows that the contribution of $(0,t/2)$ is at most
\begin{equation*}
C\,T^{-M/2}\Big(1+\frac{|x|^2}T\Big)^{-\ell_U}(1+|y|)^{2-Np}\le C\,\Phi_U(t),
\end{equation*}
because $2-Np<-2\kappa_U$. For $s\in(t/2,t)$ we have $S\in[T/2,T]$, and the $y$-dependent factor is at most $C\,T^{-Np/2}(1+|y|^2/T)^{-p\ell_V}$. We claim that
\begin{equation*}
T^{-\frac{Np}2}\Big(1+\frac{|y|^2}T\Big)^{-p\ell_V}\le C\,T^{\kappa_U-\frac{Np}2}(1+|y|)^{-2\kappa_U}.
\end{equation*}
Indeed, if $|y|^2\le T$, then $(1+|y|)^{2\kappa_U}\le4^{\kappa_U}T^{\kappa_U}$. If $|y|^2\ge T$, then $(1+|y|^2/T)^{-p\ell_V}\le(T/|y|^2)^{p\ell_V}\le(T/|y|^2)^{\kappa_U}$, because $p\ell_V=pq\kappa_U>\kappa_U$, and $|y|^{-2\kappa_U}\le4^{\kappa_U}(1+|y|)^{-2\kappa_U}$. It remains to bound
\begin{equation*}
\mathcal I(x,t):=\int_0^{t/2}(1+\tau)^{-\frac M2}\Big(1+\frac{|x|^2}{1+\tau}\Big)^{-\ell_U}\dd\tau .
\end{equation*}
We show that $\mathcal I(x,t)\le C\,T^{\frac{Np}2-\kappa_U-\frac M2}(1+|x|^2/T)^{-\ell_U}$, which gives the desired bound $C\Phi_U(t)$ for the contribution of $(t/2,t)$. Set $\delta:=\frac{Np-\max\{M,2\}}2-\kappa_U>0$. If $|x|^2\le T$, the right-hand side is at least $2^{-\ell_U}T^{\delta+\frac{\max\{M,2\}-M}2}$, whereas $\mathcal I(x,t)\le\int_0^T(1+\tau)^{-M/2}\dd\tau$. The latter integral is at most $3T^{1/2}$ if $M=1$, at most $\log(1+T)\le C\,T^{\delta}$ if $M=2$, and at most $\frac2{M-2}$ if $M\ge3$. In the three cases we obtain the claim. If $|x|^2\ge T$, then $1+\tau\le T\le|x|^2$ in the integral, so that $(1+|x|^2/(1+\tau))^{-\ell_U}\le(1+\tau)^{\ell_U}|x|^{-2\ell_U}$. Since $\ell_U>\frac M2$, we get
\begin{equation*}
\mathcal I(x,t)\le|x|^{-2\ell_U}\int_0^T(1+\tau)^{\ell_U-\frac M2}\dd\tau\le C\,T^{1+\ell_U-\frac M2}|x|^{-2\ell_U}.
\end{equation*}
On the other hand, $(1+|x|^2/T)^{-\ell_U}\ge2^{-\ell_U}T^{\ell_U}|x|^{-2\ell_U}$. The claim then reduces to $T^{1}\le C\,T^{\frac{Np}2-\kappa_U}$, which holds because $\kappa_U<\frac{Np-2}2$. This proves \eqref{eq:envU}.

\emph{The envelope inequality for $V$.} The definitions of $\Phi_U$, $\Phi_V$ and the conditions on $\kappa_U,\kappa_V$ are invariant under the exchange of $(x,M,p,\kappa_V,\ell_U)$ and $(y,N,q,\kappa_U,\ell_V)$. Hence the same argument gives
\begin{equation}\label{eq:envV}
\int_0^t\Sy(t-s)\Phi_U(s)^q\dd s\le C\,\Phi_V(t)\qquad\text{for all }t>0 .
\end{equation}

\emph{Comparison.} Let $m:=\max\{2\ell_U,2\ell_V,2\kappa_U,2\kappa_V\}$, and let $C_1$ be a constant for which \eqref{eq:envU} and \eqref{eq:envV} hold. The assumption on $U_0$ gives $U_0\le\varepsilon(1+|x|)^{-2\ell_U}(1+|y|)^{-2\kappa_U}$. By Lemma~\ref{lem:heatpower}, applied in $x$ for almost every $y$, we infer that $\Sx(t)U_0\le C_0\varepsilon\Phi_U(t)$, and in the same way $\Sy(t)V_0\le C_0\varepsilon\Phi_V(t)$, for some constant $C_0$. We put $A:=2C_0$, and we choose $\varepsilon_0>0$ so small that $C_1(A\varepsilon_0)^{p-1}\le\frac12$ and $C_1(A\varepsilon_0)^{q-1}\le\frac12$. Let $\Gamma$ be the map defined by the right-hand sides of \eqref{eq:duhamel}, and set $(\bar U,\bar V):=A\varepsilon(\Phi_U,\Phi_V)$. Then
\begin{equation*}
\Gamma(\bar U,\bar V)_1\le C_0\varepsilon\Phi_U+C_1(A\varepsilon)^p\Phi_U\le\Big(\frac A2+\frac A2\Big)\varepsilon\Phi_U=\bar U,
\end{equation*}
and likewise $\Gamma(\bar U,\bar V)_2\le\bar V$. Since $\Gamma$ is order preserving on nonnegative pairs, the iterates $(U_k,V_k):=\Gamma^k(0,0)$ satisfy $0\le(U_k,V_k)\le(U_{k+1},V_{k+1})\le(\bar U,\bar V)$ for all $k$, by induction. By monotone convergence, their limit is a mild solution of \eqref{eq:system} on $(0,\infty)$, bounded by $(\bar U,\bar V)$. By the uniqueness part of Lemma~\ref{lem:lwp}, it is the solution of \eqref{eq:system}. It follows that $T_{\max}=\infty$, and the decay estimates follow from $\Phi_U\le T^{-M/2}$ and $\Phi_V\le T^{-N/2}$.
\end{proof}

\begin{remark}\label{rem:D}
(i) As observed after Theorem~\ref{thm:D}, condition \eqref{eq:nearfield} implies $\theta_U<0$ and $\theta_V<0$, with equivalence when $\max\{M,N\}\le2$. Hence $\Gamma_1<0$ and $\Gamma_2<0$. Moreover, if $M\le N$, then $\theta_V<0$ gives $M(pq-1)>2p>2$, that is, $pq>1+\frac2{\min\{M,N\}}$, and the case $N\le M$ is symmetric. Thus the region of Theorem~\ref{thm:D} lies in the set where all the conditions of Corollary~\ref{cor:blowup} fail, as it must.

(ii) Along the solutions of Theorem~\ref{thm:D}, the partial masses $\int U\dd x$ and $\int V\dd y$ remain bounded. Indeed, $\int\Phi_U\dd x=c(1+|y|)^{-2\kappa_U}$ and $\int\Phi_V\dd y=c(1+|x|)^{-2\kappa_V}$, because $2\ell_U>M$ and $2\ell_V>N$. The exponent $2\kappa_U$ lies below $Np-2$, which is the decay rate of the tail $|y|^{2-Np}$ of the first nonlinear generation of $U$, see \eqref{eq:gen1}, and above $N/q$, which is the threshold for the integrability of $U^q$ in $y$. The interval between these two numbers is nonempty exactly when $\theta_U<0$. On the other hand, the solutions of Theorem~\ref{thm:D} need not remain bounded in $X$. Indeed, $\Mx(V)$ and $\My(U)$ are not controlled by the envelopes, and they may grow. For instance, let $(M,N)=(1,4)$ and $(p,q)=(\frac65,5)$, which satisfies \eqref{eq:nearfield} (see (iv) below). For every nontrivial {global} solution, Lemma~\ref{lem:positivity}, applied after a shift in time, and \eqref{eq:gen1} give, for $|x|\le1$ and $t$ large,
\begin{equation*}
\int_{\R^N}U(x,y,t)\dd y\ge c\,t^{-\frac M2}\int_{\{|y|\le\sqrt t/2\}}(1+|y|)^{2-Np}\dd y\ge c\,t^{\frac{N+2-Np-M}2}=c\,t^{\frac1{10}} ,
\end{equation*}
so that $\My(U(t))\to\infty$. More generally, this happens whenever $Np+M<N+2$.

(iii) The additional restriction in \eqref{eq:nearfield} when $M\ge3$ comes from the near field. In the proof, it appears in the bound for $\mathcal I(x,t)$ when $|x|^2\le T$, where the integral is dominated by times $t-s$ of order one. In other words, the source $V^p$ remains concentrated near the $x$-support of $V$ at all times. In this region it produces a contribution of order $t^{-Np/2}$ at $|y|\simeq\sqrt t$, and this contribution must be dominated by the envelope value $t^{-M/2-\kappa_U}$. This restriction is removed in Theorem~\ref{thm:E}, where the envelope contains a near-field term of Newtonian type, proportional to $(1+|x|)^{2-M}$, see \eqref{eq:envelopes}. The case $N\ge3$ is symmetric.

(iv) When $\max\{M,N\}\le2$, the region of Theorem~\ref{thm:C} is contained in that of Theorem~\ref{thm:D}, since $p>1+\frac2N$ and $q>1+\frac2M$ imply $\theta_U<0$ and $\theta_V<0$ (see the proof of Lemma~\ref{lem:consistent}). In higher dimensions neither region contains the other. For $(M,N)=(1,4)$, for instance, $(2,\frac72)$ satisfies the hypotheses of Theorem~\ref{thm:C} but not \eqref{eq:nearfield}, which reads $q>4+\frac1p$ in this case, whereas $(\frac65,5)$ satisfies \eqref{eq:nearfield} but $p<1+\frac2N$. Note also that Theorem~\ref{thm:C} applies to data in $X$, which need not be localized, while Theorem~\ref{thm:D} gives the linear decay rates of both components.
\end{remark}

\subsection{Slowly decaying data and life span}\label{subsec:tails}
{The proofs of Theorems~\ref{thm:farfield} and~\ref{thm:critical} only use lower bounds for the solution on the parabolic box $D_t$. We now apply the same strategy to data with slowly decaying tails, and we prove Theorem~\ref{thm:tails}, Corollary~\ref{cor:slowdecay} and Proposition~\ref{prop:lifespan}. Recall the weights $\omega^{(d)}_a$ defined before Theorem~\ref{thm:tails}. We first record an elementary lower bound for the heat flow of these weights.}

\begin{lemma}\label{lem:heatlower}
{Let $d\ge1$ and $a\in[0,\infty]$. There exists $c=c(d,a)>0$ such that
\begin{equation*}
\big(e^{\tau\Delta}\omega^{(d)}_a\big)(\xi)\ge c\,\tau^{-\min\{a,d\}/2}\qquad\text{for all }\tau\ge1\text{ and }|\xi|\le\sqrt\tau .
\end{equation*}}
\end{lemma}

\begin{proof}
{Let $\tau\ge1$ and $|\xi|\le\sqrt\tau$. For $|\eta|\le\sqrt\tau$ we have $|\xi-\eta|^2\le4\tau$, and therefore $G^{(d)}_\tau(\xi-\eta)\ge(4\pi\tau)^{-d/2}e^{-1}$. We infer that
\begin{equation*}
\big(e^{\tau\Delta}\omega^{(d)}_a\big)(\xi)\ge(4\pi\tau)^{-d/2}e^{-1}\int_{B^d_{\sqrt\tau}}\omega^{(d)}_a(\eta)\dd\eta .
\end{equation*}
If $a=\infty$, the last integral equals $|B^d_1|$, since $\tau\ge1$. If $a<\infty$, we restrict the integral either to $B^d_1$ or to the whole ball $B^d_{\sqrt\tau}$, on which $(1+|\eta|)^{-a}\ge(1+\sqrt\tau)^{-a}\ge2^{-a}\tau^{-a/2}$. We obtain that the integral is at least $2^{-a}|B^d_1|\max\{1,\tau^{(d-a)/2}\}=2^{-a}|B^d_1|\,\tau^{(d-\min\{a,d\})/2}$. In both cases the claim follows.}
\end{proof}

\begin{proof}[Proof of Theorem~\ref{thm:tails}]
{Suppose that the solution is global, and assume first that the hypotheses of part~(i) hold. We put $A:=\min\{a,M\}$, and we denote by $c$ positive constants depending only on $M,N,p,q,a,b,c_0$.

\emph{The linear part of $U$.} By the first formula in \eqref{eq:duhamel} and Lemma~\ref{lem:heatlower}, applied in $x$ for almost every $y$, we have
\begin{equation*}
U(x,y,s)\ge\Sx(s)U_0(x,y)\ge c_0\,\omega^{(N)}_b(y)\big(e^{s\Delta_x}\omega^{(M)}_a\big)(x)\ge c\,s^{-A/2}\,\omega^{(N)}_b(y)
\end{equation*}
for $|x|\le\sqrt s$ and $s\ge1$.

\emph{The first generation of $V$.} Let $t\ge4$ and $(x,y)\in D_t$, where $D_t=B^M_{\sqrt t/2}\times B^N_{\sqrt t/2}$ as in the proof of Theorem~\ref{thm:farfield}. For $s\in[t/4,t/2]$ we have $s\ge1$ and $|x|\le\sqrt t/2\le\sqrt s$. Hence, for almost every $y'\in\R^N$,
\begin{equation*}
U(x,y',s)^q\ge c\,s^{-qA/2}\,\omega^{(N)}_b(y')^q\ge c\,t^{-qA/2}\,\omega^{(N)}_{bq}(y'),
\end{equation*}
with the convention $bq=\infty$ if $b=\infty$. Moreover, $\tau:=t-s\in[t/2,3t/4]$, so that $\tau\ge1$ and $|y|\le\sqrt t/2\le\sqrt\tau$. Lemma~\ref{lem:heatlower}, applied in $y$, gives $\big(\Sy(t-s)\,\omega^{(N)}_{bq}\big)(y)\ge c\,\tau^{-\min\{bq,N\}/2}\ge c\,t^{-\min\{bq,N\}/2}$. Keeping only $s\in[t/4,t/2]$ in the second formula of \eqref{eq:duhamel}, we arrive at
\begin{equation}\label{eq:Vtails}
V(x,y,t)\ge c\,t^{b_2}\qquad\text{for }(x,y)\in D_t,\ t\ge4,\qquad b_2:=1-\frac{qA}2-\frac{\min\{bq,N\}}2 .
\end{equation}

\emph{Kaplan's argument.} Fix $t\ge4$, and apply Lemma~\ref{lem:average} at time $t$ with $R_1=R_2=\sqrt t/2$. As in the proof of Theorem~\ref{thm:farfield}, we have $\lambda_1,\lambda_2\le\Lambda:=4\lambda_*/t$. Dropping the term $e^{-\lambda_1\tau}f(0)$ in the first inequality of \eqref{eq:average}, we see that $(f,g)$ satisfies the second system of inequalities in Lemma~\ref{lem:ode}. Since $\phi\chi$ is a probability density supported in $\overline{D_t}$, \eqref{eq:Vtails} gives $g(0)\ge c\,t^{b_2}$, and the second part of Lemma~\ref{lem:ode} yields
\begin{equation*}
c\,t^{b_2}\le g(0)<K_*(q,p)\,(4\lambda_*)^\beta\,t^{-\beta}\qquad\text{for all }t\ge4 .
\end{equation*}
However, $1+\beta=q\alpha$ and $\min\{bq,N\}=q\min\{b,\frac Nq\}$, so that
\begin{equation*}
b_2+\beta=q\alpha-\frac q2\Big(A+\min\Big\{b,\frac Nq\Big\}\Big)>0 .
\end{equation*}
Letting $t\to\infty$, we reach a contradiction.

Under the hypotheses of part~(ii), we argue in the same way with the roles of $(U,x,M,p,a)$ and $(V,y,N,q,b)$ exchanged. We obtain $U(x,y,t)\ge c\,t^{a_2}$ on $D_t$ for $t\ge4$, with $a_2:=1-\frac{p\min\{b,N\}}2-\frac{\min\{ap,M\}}2$. The first part of Lemma~\ref{lem:ode} then contradicts
\begin{equation*}
a_2+\alpha=p\beta-\frac p2\Big(\min\{b,N\}+\min\Big\{a,\frac Mp\Big\}\Big)>0 .
\end{equation*}
This completes the proof.}
\end{proof}

\begin{remark}\label{rem:tails}
{(i) For $a=b=\infty$, the two conditions of Theorem~\ref{thm:tails} read $\frac M2+\frac N{2q}<\alpha$ and $\frac N2+\frac M{2p}<\beta$. By Lemma~\ref{lem:positivity} and \eqref{eq:restart}, every nontrivial solution satisfies, after a shift in time, $U_0\ge c_0\,\omega^{(M)}_\infty\otimes\omega^{(N)}_\infty$ and $V_0\ge c_0\,\omega^{(M)}_\infty\otimes\omega^{(N)}_\infty$. Hence Theorem~\ref{thm:tails} contains Theorem~\ref{thm:farfield}. We have kept the separate proof of the latter, because the lower bounds \eqref{eq:Vlow} and \eqref{eq:Ulow} are used again in Lemma~\ref{lem:generations}.

(ii) The two variables play different roles. The flow $\Sx$ spreads the $x$-profile of $U_0$, so that a decay in $x$ faster than $|x|^{-M}$ does not change the amplitude on $D_t$. On the other hand, $\Sx$ preserves the $y$-profile of $U_0$. This profile is raised to the power $q$ and then spread by $\Sy$, and it increases the amplitude of the first generation of $V$ only as long as $(1+|y|)^{-bq}$ is not integrable, that is, as long as $b<\frac Nq$.

(iii) If $U_0\in X$ is bounded from below by $c_0\,\omega^{(M)}_a\otimes\omega^{(N)}_b$, then $\Mx(U_0)<\infty$ and $\My(U_0)<\infty$ force $a>M$ and $b>N$, so that $\min\{a,M\}=M$ and $\min\{b,\frac Nq\}=\frac Nq$. For such data, Theorem~\ref{thm:tails} gives nothing beyond Theorem~\ref{thm:farfield}. Thus Theorem~\ref{thm:tails} concerns data outside $X$, in contrast with Proposition~\ref{prop:diagonal}.}
\end{remark}

\begin{proof}[Proof of Corollary~\ref{cor:slowdecay}]
{We first assume that $\alpha\ge\beta$. Then $m<\alpha$, so that $\min\{m,M\}+\min\{m,\frac Nq\}\le2m<2\alpha$, and the first part of Theorem~\ref{thm:tails}, with $a=b=m$ and $c_0=\varepsilon$, shows that $T_{\max}<\infty$. If $\beta>\alpha$, then $m<\beta$, and the second part of Theorem~\ref{thm:tails} applies in the same way.}
\end{proof}

\begin{proof}[Proof of Proposition~\ref{prop:lifespan}]
{Throughout the proof, $C$ and $c$ denote positive constants depending only on $M,N,p,q$, and we write $T:=T_{\max}$ and $\Lambda_t:=4\lambda_*/t$, where $\lambda_*=\max\{\lambda^{(M)},\lambda^{(N)}\}$. We first make a general observation. Let $t>0$ be such that $t+1/\Lambda_t<T$, that is, $(1+\frac1{4\lambda_*})t<T$. Apply Lemma~\ref{lem:average} at time $t$ with $R_1=R_2=\sqrt t/2$. Then $f$ and $g$ are bounded on $[0,1/\Lambda_t]$, and, as in the proof of Theorem~\ref{thm:farfield}, they satisfy \eqref{eq:odeineq} on $[0,1/\Lambda_t]$ with $\Lambda=\Lambda_t$, as well as the second system of inequalities in Lemma~\ref{lem:ode}. By Lemma~\ref{lem:ode}, we conclude that
\begin{equation}\label{eq:lifeKaplan}
f(0)<K_*(4\lambda_*)^\alpha\,t^{-\alpha}\qquad\text{and}\qquad g(0)<K_*(q,p)(4\lambda_*)^\beta\,t^{-\beta}\qquad\text{whenever }\Big(1+\frac1{4\lambda_*}\Big)t<T .
\end{equation}

(i) Assume that $\Gamma_1>0$ and $V_0\ge\varepsilon\,\mathbf 1_{B^M_1\times B^N_1}$. The derivation of \eqref{eq:Vlow} uses only the second formula in \eqref{eq:duhamel}, and it gives $V(x,y,s)\ge c\,\varepsilon\,s^{-N/2}$ for $|x|<1$, $|y|\le\sqrt s$ and $1\le s<T$. The derivation of \eqref{eq:Ulow} involves only the times $s\in[t/4,t/2]$, and it gives $U(x,y,t)\ge c\,\varepsilon^p\,t^{a_1}$ for $(x,y)\in D_t$ and $4\le t<T$. Since $\phi\chi$ is a probability density supported in $\overline{D_t}$, we deduce from \eqref{eq:lifeKaplan} that
\begin{equation*}
c\,\varepsilon^p\,t^{a_1}<K_*(4\lambda_*)^\alpha\,t^{-\alpha}\qquad\text{whenever }t\ge4\text{ and }\Big(1+\frac1{4\lambda_*}\Big)t<T .
\end{equation*}
By Remark~\ref{rem:farfield}(iii), $a_1+\alpha=\Gamma_1/(pq-1)>0$. Hence the last inequality fails for $t=t_\varepsilon:=\max\{4,(C\varepsilon^{-p})^{(pq-1)/\Gamma_1}\}$, provided that $C$ is large enough. We conclude that $T\le(1+\frac1{4\lambda_*})\,t_\varepsilon$. Since $\varepsilon\le1$, this gives $T\le C\varepsilon^{-p(pq-1)/\Gamma_1}$.

(ii) Assume that $\Gamma_2>0$ and $U_0\ge\varepsilon\,\mathbf 1_{B^M_1\times B^N_1}$. Exchanging the roles of $(U,x,M,p)$ and $(V,y,N,q)$ in (i), we obtain $V(x,y,t)\ge c\,\varepsilon^q\,t^{b_1}$ on $D_t$ for $4\le t<T$, where $b_1$ is the exponent of the proof of Theorem~\ref{thm:farfield}. Since $b_1+\beta=\Gamma_2/(pq-1)>0$, the second inequality in \eqref{eq:lifeKaplan} gives $T\le C\varepsilon^{-q(pq-1)/\Gamma_2}$ in the same way.

(iii) Assume that $\Gamma_1=0$ and $V_0\ge\varepsilon\,\mathbf 1_{B^M_1\times B^N_1}$. We apply Lemma~\ref{lem:generations} with $c_0=\varepsilon$ on $(0,T)$. As in the proof of Theorem~\ref{thm:critical}, we have $2ep+M=0$ and $1-\frac M2-\frac{Np}2=-\alpha$. We also note that $\log\frac{\sqrt t}8\ge\frac14\log t$ for $t\ge8^4$. We infer from \eqref{eq:gen3} that $U(x,y,t)\ge c\,\varepsilon^{p^2q}\,t^{-\alpha}\log t$ for $(x,y)\in D_t$ and $8^4\le t<T$. By \eqref{eq:lifeKaplan}, we obtain
\begin{equation*}
c\,\varepsilon^{p^2q}\log t<K_*(4\lambda_*)^\alpha\qquad\text{whenever }t\ge8^4\text{ and }\Big(1+\frac1{4\lambda_*}\Big)t<T .
\end{equation*}
This fails for $t=t_\varepsilon:=\max\{8^4,\exp(C\varepsilon^{-p^2q})\}$ with $C$ large, and we conclude that $T\le(1+\frac1{4\lambda_*})\,t_\varepsilon\le\exp(C'\varepsilon^{-p^2q})$. If $\Gamma_2=0$ and $U_0\ge\varepsilon\,\mathbf 1_{B^M_1\times B^N_1}$, the same argument with the roles of the two components exchanged gives $T\le\exp(C\varepsilon^{-q^2p})$.}
\end{proof}

\begin{remark}\label{rem:lifespan}
{(i) The exponents in Proposition~\ref{prop:lifespan}(i) and~(ii) tend to infinity as $\Gamma_1\downarrow0$ or $\Gamma_2\downarrow0$, which is consistent with the exponential bounds of part~(iii). The factor $\varepsilon^p$ in the proof of~(i) reflects the fact that the relevant amplitude of $U$ on $D_t$ is created by the first nonlinear generation, and not by the data.

(ii) We do not know whether the exponents in Proposition~\ref{prop:lifespan} are optimal. For the scalar equation $u_t=\Delta u+u^p$ in $\R^n$ with $p<1+2/n$, the analogous argument gives the life span $\varepsilon^{-(\frac1{p-1}-\frac n2)^{-1}}$, which is sharp for rapidly decaying data \cite{LeeNi1992} (see also \cite{GuiWang1995} for related asymptotics). For the Escobedo--Herrero system, the life span of small solutions was studied in \cite{HuangMochizukiMukai1998,Kobayashi2001}. A matching lower bound for \eqref{eq:system} would require a finite-time version of the envelopes of Section~\ref{subsec:E}. We have not tried to extract a life span estimate from the doubling argument of Theorem~\ref{thm:Bcrit} in the slaving regime.}
\end{remark}

\subsection{Remarks on Theorem~\ref{thm:E}}
We collect some comments on the proof of Theorem~\ref{thm:E} and on the solutions that it provides.

\begin{remark}\label{rem:E}
We comment on the proof, assuming as there that $\theta_V<0$.

(i) \emph{Sharpness of the envelopes.} The far-field term $F_U$ describes a partial mass of $U$ of order $T^\gamma(1+|y|)^{-2\kappa}$ at height $y$, up to $|y|\simeq\sqrt T$, spread over the region $|x|\lesssim\sqrt T$. When $Np>2$, the exponent $2\kappa$ can be taken arbitrarily close to $Np-2$, which is the exponent of the lower bound \eqref{eq:gen1}. In the same way, $2\kappa_V$ can be taken arbitrarily close to $Mq-2-2(\theta_U)_+$. For $\theta_U>0$, this is the exponent $-2e$ of the lower bound \eqref{eq:gen2}. For $\theta_U\le0$, the proof of \eqref{eq:gen2}, with the annulus $A_s$ replaced by the ball $\{|y'|\le1\}$, gives the lower bound $V(x,y,t)\ge c\,t^{-N/2}|x|^{2-Mq}$ in the same range of $(x,y,t)$. Thus the tail exponents of the envelopes are sharp up to an arbitrarily small loss. This loss avoids logarithmic factors at the borderline values of the parameters.

(ii) \emph{The role of $\Gamma_1<0$.} The condition $\Gamma_1<0$ enters the proof exactly twice, through the two inequalities \eqref{eq:G1forms}. The first one makes \eqref{eq:kappaV} compatible with $2p\kappa_V>M$ when $\theta_U>0$. In other words, the tail of $V$ in $x$ induced by the heavy tail of $U$ is such that $V^p$ is still integrable in $x$. This is the mechanism described in Heuristic~\ref{heur:reduced}, and by \eqref{eq:gen3} it fails as soon as $\Gamma_1\ge0$. The second inequality is used in cases (b) and (c) of \eqref{eq:P3}. It expresses that the feedback of the near field of $V$ on the far field of $U$, which is the slaving effect of Remark~\ref{rem:slaving}, is dominated by the tail of the first generation. When $\theta_U<0$, the same feedback is controlled by $\theta_V<0$ alone, see case (a). Finally, the condition $N(pq-1)>2$ is used only in \eqref{eq:P4}, for $M\ge3$. It is the slaving threshold of Theorem~\ref{thm:Bcrit}.

(iii) \emph{Heavy tails.} If $\theta_U\ge0$, then $2q\kappa<N$, so that $U^q$ is not integrable in $y$ along the tail $(1+|y|)^{-2\kappa}$, and $E_U>0$. In this regime the cut-off of the tail at $|y|\simeq\sqrt T$ is indispensable, and the single-term envelopes of Theorem~\ref{thm:D} are not available (Remark~\ref{rem:D}(ii)).

(iv) \emph{Growing partial masses.} Let $N=1$ and $p<2$. This is compatible with \eqref{eq:Ehyp}, for instance when $M=N=1$, $p=\frac95$ and $q=6$, where $\theta_V=-\frac{31}{10}$ and $\Gamma_1=-\frac{28}{25}$. For every nontrivial global solution, Lemma~\ref{lem:positivity} and the lower bound \eqref{eq:Ulow}, applied after a shift in time, give $\int_{\R^M}U(x,y,t)\dd x\ge c\,t^{1-p/2}$ for $|y|\le\sqrt t/2$ and $t$ large. We infer that $\Mx(U(t))\to\infty$ as $t\to\infty$. The solutions of Theorem~\ref{thm:E} are then bounded and decay uniformly, but they are unbounded in $X$. This is reflected by the factor $T^\gamma$ in $F_U$, with $\gamma$ arbitrarily close to $1-\frac p2$. In particular, no argument that keeps the partial masses bounded, such as the proof of Theorem~\ref{thm:C}, can reach these exponents.

(v) \emph{Decay rates.} Let $Np>2$, so that $\gamma=0$. If $M=2$, we recall that $\delta\le\vartheta=\kappa_*-\kappa<\kappa_*$. Then $\Phi_U\le C\,T^{-\min\{M/2,\,Np/2\}}$, and \eqref{eq:Ebounds} gives $\|U(t)\|_\infty\le C\varepsilon\jap t^{-\min\{M/2,Np/2\}}$. This rate is optimal. Indeed, for every nontrivial {global} solution, Lemma~\ref{lem:positivity} gives $U(t_0)\ge c$ on a ball for some $t_0>0$, whence $\|U(t)\|_\infty\ge c\,t^{-M/2}$ for large $t$ by \eqref{eq:restart}. Moreover, after a shift in time, \eqref{eq:Vlow} gives $V(s)\ge c_1s^{-N/2}$ for $|x|<1$, $|y|\le\sqrt s$ and $s\ge1$, and keeping only $s\in(t-1,t)$ in the first formula of \eqref{eq:duhamel} we obtain $U(x,y,t)\ge c\,t^{-Np/2}$ for $|x|\le\frac12$, $|y|\le1$ and $t\ge2$. Here we used that $\Sx(\tau)\mathbf 1_{B^M_1}(x)\ge\kappa_M>0$ for $|x|\le\frac12$ and $0<\tau\le1$, as in the proof of Theorem~\ref{thm:Bcrit}. Consequently, when $2<Np<M$, the component $U$ decays more slowly than its linear flow, at the rate $t^{-Np/2}$ dictated by the near field. Under the assumptions of Theorem~\ref{thm:D} this does not happen, since the first condition in \eqref{eq:nearfield} implies $Np>M$.
\end{remark}

\section{Heuristics for the critical curve}\label{sec:heur}

Everything in this appendix is heuristic unless explicitly stated otherwise. Its purpose is to explain where the conditions \eqref{eq:conj-intro} come from, and why the envelopes \eqref{eq:envelopes} have the form used in the proof of Theorem~\ref{thm:E}. None of the proofs of this paper relies on it. The rigorous statements are the following. Lemma~\ref{lem:iter} is an elementary fact about a piecewise affine iteration. The computations in Remarks~\ref{rem:lowdim} and~\ref{rem:M1}, and in the discussion of the symmetric case, are elementary and complete. Finally, the summary in Appendix~\ref{subsec:status} relies only on results proved in Sections~\ref{sec:blowup} and~\ref{sec:global}.

In this appendix we derive, heuristically, a closed reduced dynamics for the partial masses. It leads to the piecewise affine iteration \eqref{eq:iter}, which stays bounded exactly when $\Gamma_1\le0$ and $\Gamma_2\le0$ (Lemma~\ref{lem:iter}). This explains both the shape of the critical curve and the structure of the envelopes used in the proof of Theorem~\ref{thm:E}. In this picture, the numbers $\theta_U$ and $\theta_V$ measure the growth, over the parabolic box, of the integrals of $U^q$ and $V^p$ along the tails created by the first nonlinear generation. When both are negative, the tails are light and the partial masses saturate. When one of them is nonnegative, say $\theta_U\ge0$, the tail of $U$ in $y$ is heavy, and the component $V$ acquires an induced tail in $x$. Small solutions then remain global as long as this second tail is integrable after it is raised to the power $p$, that is, as long as $\Gamma_1<0$. The slaving threshold $pq=1+2/\min\{M,N\}$ is a near-field effect, which the reduced dynamics does not see. It can be relevant only when $M\ne N$ and $\max\{M,N\}\ge3$ (Remarks~\ref{rem:farfield}(iv) and~\ref{rem:lowdim}). For $M=N=n$ and $p=q$, the critical exponent is $p_c(n)=(1+\sqrt{1+n^2})/n$. When $M=1$ and $N\ge3$, the blow-up region reduces to $\{pq\le3\}$ (Remark~\ref{rem:M1}).

Proposition~\ref{prop:diagonal} shows that Theorem~\ref{thm:E} cannot hold for all small data in the space $X$ used in Theorem~\ref{thm:C}. Indeed, when $M=N=n$, data concentrated along the diagonal $\{x=y\}$ reduce \eqref{eq:system} to the Escobedo--Herrero system in $\R^n$. Hence such data blow up whenever $n/2\le\max\{\alpha,\beta\}$, although they can be taken arbitrarily small in $X$. For this reason Theorem~\ref{thm:E} is formulated for localized data, and the threshold for data that are merely small in $X$ is, in general, a different one. Appendix~\ref{subsec:status} summarizes what is known in both settings.

\subsection{Reduced dynamics of the partial masses}
We derive a closed heuristic dynamics for the partial masses and an associated piecewise affine iteration. Lemma~\ref{lem:iter}, which is rigorous, shows that this iteration stays bounded exactly when $\Gamma_1\le0$ and $\Gamma_2\le0$.

Set $P_U(y,t):=\int U(x,y,t)\dd x$ and $P_V(x,t):=\int V(x,y,t)\dd y$. In the notation \eqref{eq:massfunctions}, $P_U(\cdot,t)=m_x[U(t)]$ is a function of $y$ and $P_V(\cdot,t)=m_y[V(t)]$ is a function of $x$. We also have $\Mx(U(t))=\|P_U(\cdot,t)\|_{L^\infty(\R^N)}$ and $\My(V(t))=\|P_V(\cdot,t)\|_{L^\infty(\R^M)}$. For a mild solution with data in $X$, we integrate \eqref{eq:duhamel} in $x$ (respectively in $y$) and use Tonelli's theorem. We obtain the exact identities
\begin{equation}\label{eq:masses}
P_U(y,t)=P_U(y,0)+\int_0^t\!\!\int V(x,y,s)^p\dd x\dd s,\qquad P_V(x,t)=P_V(x,0)+\int_0^t\!\!\int U(x,y,s)^q\dd y\dd s,
\end{equation}
for almost every $y$ and $x$, respectively. In particular, $P_U$ and $P_V$ are nondecreasing in $t$, and formally $\partial_tP_U=\int V^p\dd x$ and $\partial_tP_V=\int U^q\dd y$.

\begin{heuristic}\label{heur:reduced}
Since $U$ spreads in $x$ and $V$ spreads in $y$, we expect that, at large times,
\begin{equation*}
U(x,y,t)\approx P_U(y,t)\,t^{-M/2}g\big(x/\sqrt t\big),\qquad V(x,y,t)\approx P_V(x,t)\,t^{-N/2}h\big(y/\sqrt t\big),
\end{equation*}
with Gaussian-like profiles $g$ and $h$. Inserting this ansatz into \eqref{eq:masses}, we obtain a closed system, namely
\begin{equation*}
\partial_tP_U(y,t)\approx t^{-\frac{Np}2}h\big(y/\sqrt t\big)^p\int P_V(x,t)^p\dd x,\qquad \partial_tP_V(x,t)\approx t^{-\frac{Mq}2}g\big(x/\sqrt t\big)^q\int P_U(y,t)^q\dd y .
\end{equation*}
Suppose that $\int_{|x|<\sqrt t}P_V^p\dd x\sim t^{E_V}$ with $E_V\ge0$. The value $0$ corresponds to the initial core of $V$, which is localized in $x$. Integrating in time, we find that $P_U(\cdot,t)$ grows like $t^{\gamma}$ on $\{|y|<\sqrt t\}$ when $\gamma:=1-\frac{Np}2+E_V>0$. When $\gamma<0$, it develops instead a tail $P_U(y,t)\simeq|y|^{2\gamma}$ for $1\ll|y|<\sqrt t$. In both cases $\int_{|y|<\sqrt t}P_U^q\dd y\sim t^{E_U}$ with $E_U=\max\{0,q\gamma+\frac N2\}$. Repeating the computation with the roles of the two components exchanged, we arrive at the iteration
\begin{equation}\label{eq:iter}
E_U=\max\{0,\ \theta_U+qE_V\},\qquad E_V=\max\{0,\ \theta_V+pE_U\},
\end{equation}
started from $E_U=E_V=0$, where $\theta_U$ and $\theta_V$ are the numbers defined in \eqref{eq:Gamma}. If the iteration stays bounded, the partial masses saturate, and small solutions should be global. If it diverges, the partial masses grow without bound. Once the amplitudes $P_Ut^{-M/2}$ and $P_Vt^{-N/2}$ decay more slowly than the scaling rates $t^{-\alpha}$ and $t^{-\beta}$, the ODE part of the system takes over and one expects finite-time blow-up. Theorem~\ref{thm:farfield} makes the last step rigorous at the level of the first nonlinear generation (Remark~\ref{rem:farfield}(iii)). Theorem~\ref{thm:critical} does the same in the critical cases $\Gamma_1=0$ and $\Gamma_2=0$, through the third generation (Remark~\ref{rem:critical}(i)). Conversely, when $\theta_U<0$ and $\theta_V<0$, the iteration remains at $E_U=E_V=0$, and Theorems~\ref{thm:D} and~\ref{thm:E} confirm that small localized data then give global solutions. When $\theta_U>0$ and $\Gamma_1<0$, the iteration stabilizes at $E_U=\theta_U$ and $E_V=0$. This is the heavy-tail regime. The number $E_U$ in the proof of Theorem~\ref{thm:E} approximates this limit. In the same way, the exponents $2\kappa$ and $2\kappa_V$ of the envelopes \eqref{eq:envelopes} approximate the tail exponents of $P_U$ and $P_V$ found here and in Remark~\ref{rem:critical}(i).
\end{heuristic}

\begin{lemma}\label{lem:iter}
Let $E_V^{(0)}=0$ and, for $k\ge0$, let $E_U^{(k)}=\max\{0,\theta_U+qE_V^{(k)}\}$ and $E_V^{(k+1)}=\max\{0,\theta_V+pE_U^{(k)}\}$. The two sequences are nondecreasing, and they are bounded if and only if $\Gamma_1\le0$ and $\Gamma_2\le0$, where $\Gamma_1$ and $\Gamma_2$ are defined in \eqref{eq:Gamma}. Moreover, $\Gamma_1\le0$ (respectively $\Gamma_1<0$) if and only if $\frac N2+\frac M{2p}\ge\beta$ (respectively $>\beta$), and $\Gamma_2\le0$ (respectively $\Gamma_2<0$) if and only if $\frac M2+\frac N{2q}\ge\alpha$ (respectively $>\alpha$).
\end{lemma}

\begin{proof}
Both maps are nondecreasing, and the iteration starts at the least admissible value, so the sequences are nondecreasing. Assume first that $\Gamma_1,\Gamma_2\le0$. If $\theta_U,\theta_V\le0$, the sequences vanish identically. If $\theta_U>0$, then $\theta_V\le-p\theta_U<0$. Hence $E_U^{(0)}=\theta_U$ and $E_V^{(1)}=\max\{0,\Gamma_1\}=0$, and the iteration is stationary. The case $\theta_V>0$ is symmetric. Conversely, suppose that the sequences are bounded. Then they converge to a fixed point $(E_U^*,E_V^*)$ of \eqref{eq:iter}. If $E_U^*,E_V^*>0$, we get $(1-pq)E_U^*=\Gamma_2$ and $(1-pq)E_V^*=\Gamma_1$, so that $\Gamma_1,\Gamma_2<0$. If $E_V^*=0$, then $E_U^*=\max\{0,\theta_U\}$ and $0\ge\theta_V+p\max\{0,\theta_U\}$. Hence $\theta_V\le0$ and $\Gamma_1\le0$. Moreover, $\Gamma_2\le\theta_U(1-pq)<0$ if $\theta_U>0$, while $\Gamma_2\le0$ trivially if $\theta_U\le0$. The case $E_U^*=0$ is symmetric. Finally, a direct computation gives $\Gamma_1=p(q+1)-\frac{(pq-1)(M+pN)}2$ and $\Gamma_2=q(p+1)-\frac{(pq-1)(qM+N)}2$. Dividing by $\frac{p(pq-1)}{2}$ and by $\frac{q(pq-1)}{2}$, respectively, we obtain the stated equivalences.
\end{proof}

\subsection{The near field}
Heuristic~\ref{heur:reduced} describes the far field, where both components have spread to the diffusive scale. It misses the slaving effect of Remark~\ref{rem:slaving}. For $N\ge3$, in a bounded neighborhood of the $y$-support of $U$, the component $V$ is quasi-stationary and comparable to $U^q$ itself, which exceeds its far-field value $t^{-N/2}P_V$. This near-field effect produces the threshold $pq=1+2/M$ of Theorems~\ref{thm:B} and~\ref{thm:Bcrit}. For $N=1$, the near-field and far-field contributions have the same order, by recurrence of the one-dimensional heat kernel, and for $N=2$ they differ by a logarithm. In these dimensions no new threshold is expected, in agreement with Remark~\ref{rem:lowdim}. The same discussion applies with the roles of $x$ and $y$ exchanged, and it gives the threshold $pq=1+2/N$ when $M\ge3$. Near-field effects at intermediate scales $1\ll|y|\ll\sqrt t$ interpolate between these two extremes. Since all quantities are powers of $t$ and $|y|$, the extremes should dominate. Combining both mechanisms leads to the conditions
\begin{equation}\label{eq:conj}
pq\le1+\frac2{\min\{M,N\}},\qquad \frac N2+\frac M{2p}\le\beta,\qquad \frac M2+\frac N{2q}\le\alpha .
\end{equation}
These are the conditions \eqref{eq:conj-intro}. By Corollary~\ref{cor:blowup}, if at least one of them holds, every nontrivial nonnegative solution of \eqref{eq:system} blows up in finite time. The heuristic suggests that the converse is true for localized data, and Theorem~\ref{thm:E} shows that this is indeed the case. More precisely, if all the conditions \eqref{eq:conj} fail, then small localized data give global bounded solutions. The proof given in Section~\ref{subsec:E} follows the heuristic closely. The far-field terms $F_U$ and $F_V$ of \eqref{eq:envelopes} implement the ansatz of Heuristic~\ref{heur:reduced}, with the partial masses $T^{\gamma}(1+|y|)^{-2\kappa}$ and $(1+|x|)^{-2\kappa_V}$, and the near-field terms $N_U$ and $N_V$ account for the effects described at the beginning of this subsection.

Together with Corollary~\ref{cor:blowup}, Theorem~\ref{thm:E} shows that $\mathcal G$ is the complement of the region defined by \eqref{eq:conj}, and that the critical curve $q_*$ is its boundary (Corollary~\ref{cor:sharp}).

By Lemma~\ref{lem:iter}, the second and third conditions in \eqref{eq:conj} are the closures of the conditions $\Gamma_1>0$ and $\Gamma_2>0$ under which the iteration \eqref{eq:iter} diverges. The critical cases belong to the blow-up range by Theorem~\ref{thm:critical}, as for the Escobedo--Herrero system \cite{EscobedoHerrero1991}. By Proposition~\ref{prop:diagonal} and Remark~\ref{rem:shear}(i), the global existence statement cannot hold for all small data in $X$, at least when $M=N$. This is why Theorem~\ref{thm:E} is restricted to localized data. The resulting picture differs from the one predicted by Levine's conjecture \eqref{eq:levineconj}. The region \eqref{eq:conj} is strictly contained in the region $\mathcal L$ of Remark~\ref{rem:levine}, and, by Corollary~\ref{cor:levine}, the blow-up part of \eqref{eq:levineconj} fails for all pairs $(M,N)$.

\subsection{Consistency checks and examples}
In this subsection we test the conditions \eqref{eq:conj} in several limiting regimes and in low dimensions, and we work out the critical curve explicitly in some examples.

The conditions \eqref{eq:conj} behave as expected in three limiting regimes. When $N\to\infty$ with $M,p,q$ fixed, the last two conditions in \eqref{eq:conj} fail, and the threshold reduces to $pq=1+2/M$. In this regime the component $V$ disperses so fast in $y$ that only the slaving mechanism survives, and $U$ effectively solves $U_t=\Delta_xU+cU^{pq}$ in $\R^M$. In the formal limit $M=0$, in which $U$ does not diffuse at all, the first condition holds for all $p,q$, with the convention $2/0=\infty$. This agrees with Remark~\ref{rem:subspaces} applied with $E_1=\{0\}$, which proves blow-up for all exponents in that case. Finally, by Lemma~\ref{lem:consistent}, the region \eqref{eq:conj} contains the blow-up region of the Escobedo--Herrero system in dimension $M+N$, in agreement with the slower linear decay of \eqref{eq:system}.

\begin{remark}\label{rem:lowdim}
The near-field discussion suggests that the first condition in \eqref{eq:conj} carries no new information when $\max\{M,N\}\le2$. This is indeed the case, as the following elementary computations show. If $M=N=1$ and $pq\le3$, then $q(p^2-p)\le3(p-1)<3p+1$, which is equivalent to $\frac12+\frac1{2p}<\beta$. If $M=N=2$ and $pq\le2$, then $\beta\ge q+1>2\ge1+\frac1p$. If $(M,N)=(1,2)$, the third condition $\frac12+\frac1q\le\alpha$ is equivalent to $q(pq-3)\le2$, and the strict inequality $q(pq-3)<2$ certainly holds when $pq\le3$. The case $(M,N)=(2,1)$ is symmetric. In each case, the first condition implies the strict form of one of the other two.
\end{remark}

\begin{remark}\label{rem:M1}
Let $M=1$ and $N\ge3$. The second condition in \eqref{eq:conj} reads $(Np+1)(pq-1)\le2p(q+1)$, that is, $pq(Np-1)\le(N+2)p+1$. Since $(2N-2)p>4$, this implies $pq<3$. Indeed, if $pq\ge3$, the left-hand side is at least $3Np-3>(N+2)p+1$. The third condition reads $(q+N)(pq-1)\le2q(p+1)$, that is, $pq(q+N-2)\le3q+N$, and this implies $pq\le3$ because $N\ge3$. Indeed, if $pq>3$, the left-hand side exceeds $3q+3N-6\ge3q+N$. We conclude that the region \eqref{eq:conj} reduces to $\{pq\le3\}$. In this case, Theorems~\ref{thm:B} and~\ref{thm:Bcrit} alone give blow-up in the whole region, and the critical curve is the hyperbola $pq=3$. The case $N=1$, $M\ge3$ is symmetric.
\end{remark}

\begin{figure}[htbp]
\centering
\begin{tikzpicture}
\begin{axis}[
  width=0.49\textwidth, height=0.46\textwidth,
  xmin=1, xmax=10, ymin=1, ymax=3.2,
  xlabel={$n$}, ylabel={threshold for $p=q$},
  title={$M=N=n$},
  legend style={font=\scriptsize, at={(0.98,0.98)}, anchor=north east},
  legend cell align=left]
\addplot[black, thick, domain=1:10, samples=100] {1+2/x};
\addlegendentry{Thm.~\ref{thm:C}: $1+2/n$}
\addplot[black, only marks, mark=square*, mark size=1.6pt] coordinates {(1,2.4142) (2,1.6180) (3,1.6180) (4,1.5) (5,1.4) (6,1.3333) (7,1.2857) (8,1.25) (9,1.2222) (10,1.2)};
\addlegendentry{Thms.~\ref{thm:C}, \ref{thm:D}}
\addplot[black, dashed, very thick, domain=1:10, samples=100] {(1+sqrt(1+x^2))/x};
\addlegendentry{critical exponent $p_c(n)$}
\addplot[black, thin, domain=1:10, samples=100] {1+1/x};
\addlegendentry{Thm.~\ref{thm:A}: $1+1/n$}
\addplot[black, densely dotted, thick, domain=1:10, samples=100] {sqrt(1+2/x)};
\addlegendentry{Thm.~\ref{thm:B}: $\sqrt{1+2/n}$}
\end{axis}
\end{tikzpicture}\hfill
\begin{tikzpicture}
\begin{axis}[
  width=0.49\textwidth, height=0.46\textwidth,
  xmin=1, xmax=10, ymin=1, ymax=3.2,
  xlabel={$N$}, ylabel={threshold for $p=q$},
  title={$M=1$},
  legend style={font=\scriptsize, at={(0.98,0.98)}, anchor=north east},
  legend cell align=left]
\addplot[black, thick, mark=square*, mark size=1.5pt] coordinates {(1,2.4142) (2,2.4142) (3,3) (4,3) (5,3) (6,3) (7,3) (8,3) (9,3) (10,3)};
\addlegendentry{Thms.~\ref{thm:C}, \ref{thm:D}}
\addplot[black, dashed, very thick, mark=*, mark size=1.5pt] coordinates {(1,2.4142) (2,2) (3,1.7321) (4,1.7321) (5,1.7321) (6,1.7321) (7,1.7321) (8,1.7321) (9,1.7321) (10,1.7321)};
\addlegendentry{critical exponent}
\addplot[black, densely dotted, thick, domain=1:10] {sqrt(3)};
\addlegendentry{Thm.~\ref{thm:B}: $\sqrt3$}
\addplot[black, thin, mark=triangle*, mark size=1.8pt] coordinates {(1,2) (2,1.6667) (3,1.5) (4,1.4) (5,1.3333) (6,1.2857) (7,1.25) (8,1.2222) (9,1.2) (10,1.1818)};
\addlegendentry{Thm.~\ref{thm:A}: $1+\frac2{1+N}$}
\end{axis}
\end{tikzpicture}
\caption{Thresholds on the diagonal $p=q$. The thick dashed curve is the critical exponent. Blow-up is proved on and below it (Corollary~\ref{cor:blowup}), and small localized data give global solutions above it (Theorem~\ref{thm:E}). The marked values show the thresholds for global existence given by Theorems~\ref{thm:C} and~\ref{thm:D} alone. Left: when $M=N=n$, the critical exponent $p_c(n)$ lies strictly between the thresholds $1+1/n$ and $1+2/n$. For $n=1,2$ the marked value coincides with $p_c(n)$ (Corollary~\ref{cor:diag}). For $n=3$ it is the golden ratio, given by Theorem~\ref{thm:D}, and for $n\ge4$ it is $1+2/n$, given by Theorem~\ref{thm:C}. Right: when $M=1$, the slaving threshold dominates for $N\ge3$, and the dashed curve coincides with $\sqrt3$. Blow-up is then proved for $p\le\sqrt3$ by Theorems~\ref{thm:B} and~\ref{thm:Bcrit}. For $N=1,2$ the critical exponent itself belongs to the blow-up range by Theorem~\ref{thm:critical}. The marked values equal $1+\sqrt2$ for $N=1,2$, by Theorem~\ref{thm:D}, and $3$ for $N\ge3$, by Theorem~\ref{thm:C}.}
\label{fig:sym}
\end{figure}
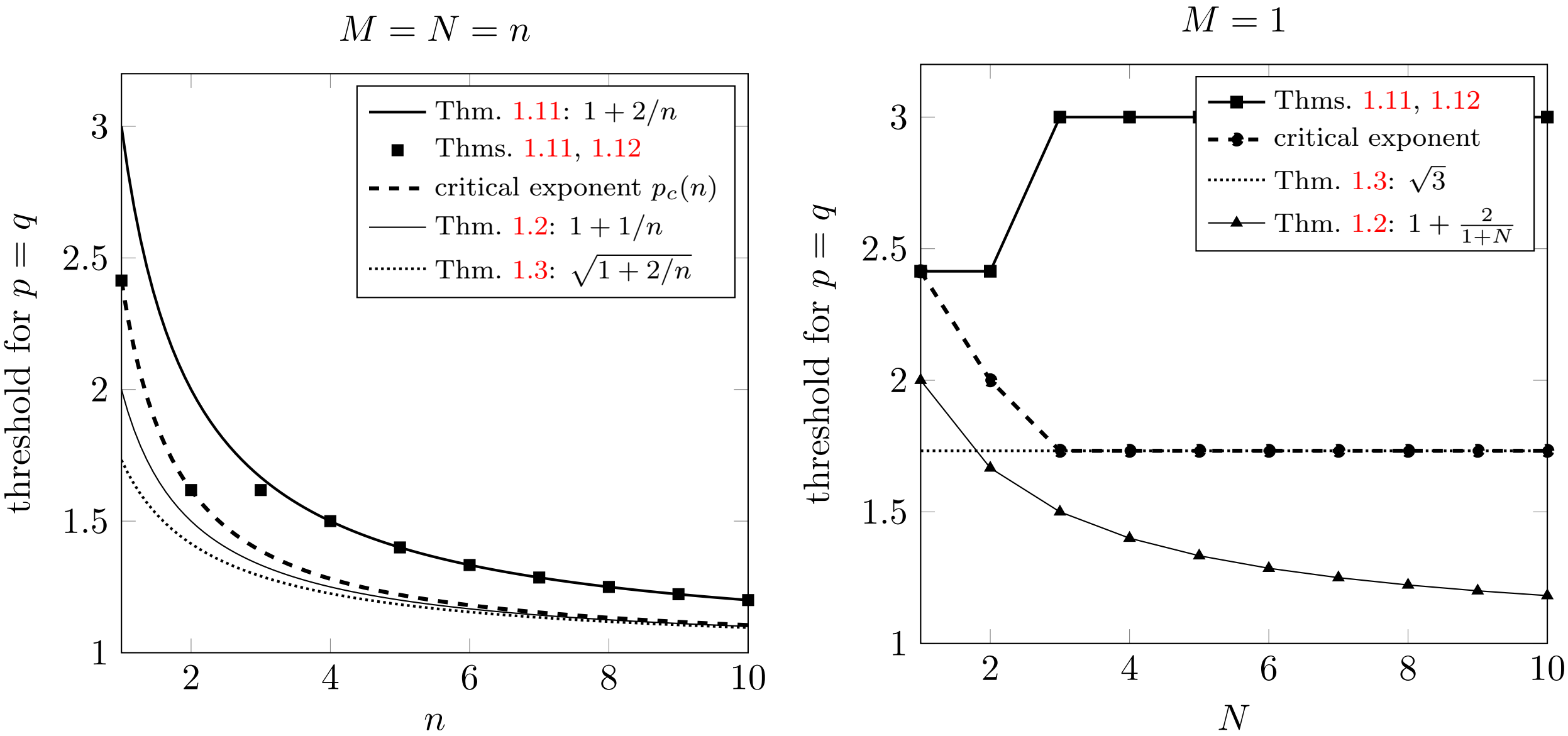

In the symmetric case $M=N=n$ and $p=q$, the second and third conditions in \eqref{eq:conj} coincide and reduce to $n(p^2-1)\le2p$. The first condition reads $n(p^2-1)\le2$. Since $2<2p$, it implies the second one, and therefore it carries no additional information. Hence the critical exponent on the diagonal is
\begin{equation*}
p_c(n)=\frac{1+\sqrt{1+n^2}}{n},\qquad 1+\frac1n<p_c(n)<1+\frac2n .
\end{equation*}
Equivalently, $p_c=1+2/d_{\mathrm{eff}}$ with the effective dimension $d_{\mathrm{eff}}=n(1+1/p_c)$, which lies between $n$ and $2n$. Corollary~\ref{cor:diag} shows that $p_c(n)$ is the exact critical exponent on the diagonal, for every $n\ge1$. It equals $1+\sqrt2$ for $n=1$ and the golden ratio $(1+\sqrt5)/2$ for $n=2$. For $n\ge3$, Theorems~\ref{thm:C} and~\ref{thm:D} alone give global solutions only for $p>\min\{(1+\sqrt5)/2,1+\frac2n\}$, and the remaining interval is covered by Theorem~\ref{thm:E}. Note that at $p=q=p_c(n)$ we have $\theta_U=\theta_V=0$, so that both $\Gamma_1$ and $\Gamma_2$ vanish, and this doubly critical point is covered by Theorem~\ref{thm:critical}. Figure~\ref{fig:sym} compares the thresholds given by the different theorems on the diagonal $p=q$, for $M=N=n$ and for $M=1$.

The relative importance of the two mechanisms depends on the dimensions. For $M=N=1$, the first condition in \eqref{eq:conj} implies the second (Remark~\ref{rem:lowdim}), and a direct computation shows that the second and third conditions read $q\le\frac{3p+1}{p(p-1)}$ and $p\le\frac{3q+1}{q(q-1)}$. The critical curve is therefore made of the graph of $q=\frac{3p+1}{p(p-1)}$ for $p\le1+\sqrt2$ and of its reflection $p=\frac{3q+1}{q(q-1)}$ for $p\ge1+\sqrt2$. Blow-up is proved on and below this curve, and small localized data give global solutions above it (Theorem~\ref{thm:E}). On the other hand, \eqref{eq:nearfield} reads $q(p-2)>1$ and $p(q-2)>1$, so that Theorem~\ref{thm:D} applies only above the curve $q=\max\{\frac1{p-2},2+\frac1p\}$, $p>2$. The two curves touch only at the point $(1+\sqrt2,1+\sqrt2)$. Between them lies the region where $\Gamma_1,\Gamma_2<0$ but $\theta_U\ge0$ or $\theta_V\ge0$, which is the heavy-tail regime of Theorem~\ref{thm:E}. For $M=1$ and $N=4$, on the contrary, the second and third conditions imply the first. Indeed, they are equivalent to $q\le\frac{6p+1}{p(4p-1)}$ and to $p\le\frac{3q+4}{q(q+2)}$, which give $pq\le\frac{6p+1}{4p-1}<3$ and $pq\le\frac{3q+4}{q+2}<3$, respectively. Hence the critical curve is the hyperbola $pq=3$, and its blow-up side, hyperbola included, is covered by Theorems~\ref{thm:B} and~\ref{thm:Bcrit}. Here \eqref{eq:nearfield} reads $q>4+\frac1p$, and Theorem~\ref{thm:D} complements Theorem~\ref{thm:C} for $p\le\frac32$. The rest of the region $\{pq>3\}$ is covered by Theorem~\ref{thm:E}, and there the near-field terms of \eqref{eq:envelopes} are essential. Figure~\ref{fig:regions} shows both cases.

\begin{figure}[htbp]
\centering
\begin{tikzpicture}
\begin{axis}[
  width=0.49\textwidth, height=0.49\textwidth,
  xmin=1, xmax=6, ymin=1, ymax=6,
  xlabel={$p$}, ylabel={$q$},
  title={$M=N=1$},
  axis on top]
\addplot[fill=gray!12, draw=none] coordinates {(1.02,1) (6,1) (6,6) (1.02,6)} -- cycle;
\addplot[fill=gray!32, draw=none, domain=1.02:6, samples=300] {min(6,max((3*x+1)/(x*(x-1)),(x+3+sqrt((x+3)^2+4*x))/(2*x)))} \closedcycle;
\addplot[fill=gray!60, draw=none, domain=1.02:6, samples=300] {min(6,max(1+2/x,2/(x-1),3/x))} \closedcycle;
\addplot[fill=gray!12, draw=none] coordinates {(2.1667,6) (2.1667,6.0000) (2.1892,5.2862) (2.2117,4.7242) (2.2342,4.2702) (2.2567,3.8958) (2.2792,3.5818) (2.3017,3.3146) (2.3242,3.0845) (2.3467,2.8843) (2.3692,2.7085) (2.3917,2.5529) (2.4142,2.4142) (2.5636,2.3901) (2.7130,2.3686) (2.8624,2.3494) (3.0118,2.3320) (3.1613,2.3163) (3.3107,2.3021) (3.4601,2.2890) (3.6095,2.2770) (3.7589,2.2660) (3.9083,2.2559) (4.0577,2.2464) (4.2071,2.2377) (4.3565,2.2295) (4.5059,2.2219) (4.6553,2.2148) (4.8047,2.2081) (4.9541,2.2019) (5.1036,2.1959) (5.2530,2.1904) (5.4024,2.1851) (5.5518,2.1801) (5.7012,2.1754) (5.8506,2.1709) (6.0000,2.1667) (6,6)} -- cycle;
\addplot[black, thin, domain=1:6, samples=100] {1+2/x};
\addplot[black, thin, domain=1:6, samples=100] ({1+2/x},{x});
\addplot[black, densely dotted, thick, domain=1:3, samples=100] {3/x};
\addplot[black, thin, densely dashdotted] coordinates {(3,6) (3,3) (6,3)};
\addplot[black, thick] coordinates {(2.1667,6.0000) (2.1892,5.2862) (2.2117,4.7242) (2.2342,4.2702) (2.2567,3.8958) (2.2792,3.5818) (2.3017,3.3146) (2.3242,3.0845) (2.3467,2.8843) (2.3692,2.7085) (2.3917,2.5529) (2.4142,2.4142) (2.5636,2.3901) (2.7130,2.3686) (2.8624,2.3494) (3.0118,2.3320) (3.1613,2.3163) (3.3107,2.3021) (3.4601,2.2890) (3.6095,2.2770) (3.7589,2.2660) (3.9083,2.2559) (4.0577,2.2464) (4.2071,2.2377) (4.3565,2.2295) (4.5059,2.2219) (4.6553,2.2148) (4.8047,2.2081) (4.9541,2.2019) (5.1036,2.1959) (5.2530,2.1904) (5.4024,2.1851) (5.5518,2.1801) (5.7012,2.1754) (5.8506,2.1709) (6.0000,2.1667)};
\addplot[black, dashed, very thick, domain=1.604:2.4142, samples=150] ({x},{(3*x+1)/(x*(x-1))});
\addplot[black, dashed, very thick, domain=1.604:2.4142, samples=150] ({(3*x+1)/(x*(x-1))},{x});
\end{axis}
\end{tikzpicture}\hfill
\begin{tikzpicture}
\begin{axis}[
  width=0.49\textwidth, height=0.49\textwidth,
  xmin=1, xmax=6, ymin=1, ymax=6,
  xlabel={$p$}, ylabel={$q$},
  title={$M=1,\ N=4$},
  axis on top]
\addplot[fill=gray!12, draw=none] coordinates {(1,1) (6,1) (6,6) (1,6)} -- cycle;
\addplot[fill=gray!60, draw=none, domain=1:6, samples=300] {min(6,max((x+3.5)/(2.5*x),3.5/(2.5*x-1),3/x))} \closedcycle;
\addplot[fill=gray!12, draw=none] coordinates {(1,6) (1.0000,5.0000) (1.0500,4.9524) (1.1000,4.9091) (1.1500,4.8696) (1.2000,4.8333) (1.2500,4.8000) (1.3000,4.7692) (1.3500,4.7407) (1.4000,4.7143) (1.4500,4.6897) (1.5000,4.6667) (1.5,4.5) (1.52,4.3462) (1.54,4.2037) (1.56,4.0714) (1.58,3.9483) (1.6,3.8333) (1.62,3.7258) (1.64,3.625) (1.66,3.5303) (1.68,3.4412) (1.7,3.3571) (1.72,3.2778) (1.74,3.2027) (1.76,3.1316) (1.78,3.0641) (1.8,3) (6,3) (6,6)} -- cycle;
\addplot[black, thin, domain=1:2.3333, samples=100] {(x+3.5)/(2.5*x)};
\addplot[black, thin, domain=1:2.3333, samples=100] ({(x+3.5)/(2.5*x)},{x});
\addplot[black, dashed, very thick, domain=1:3, samples=100] {3/x};
\addplot[black, thick] coordinates {(1.0000,5.0000) (1.0500,4.9524) (1.1000,4.9091) (1.1500,4.8696) (1.2000,4.8333) (1.2500,4.8000) (1.3000,4.7692) (1.3500,4.7407) (1.4000,4.7143) (1.4500,4.6897) (1.5000,4.6667) (1.5,4.5) (1.52,4.3462) (1.54,4.2037) (1.56,4.0714) (1.58,3.9483) (1.6,3.8333) (1.62,3.7258) (1.64,3.625) (1.66,3.5303) (1.68,3.4412) (1.7,3.3571) (1.72,3.2778) (1.74,3.2027) (1.76,3.1316) (1.78,3.0641) (1.8,3) (6,3)};
\end{axis}
\end{tikzpicture}
\caption{Blow-up and global existence regions in the $(p,q)$-plane. In the dark gray region every nontrivial nonnegative solution blows up by the test-function method (Theorems~\ref{thm:A} and~\ref{thm:B}). Its upper boundary consists of the thin solid curves of \eqref{eq:regA} and, in the right panel, of the hyperbola $pq=3$. In the medium gray region blow-up is proved by the Kaplan-type argument (Theorems~\ref{thm:farfield},~\ref{thm:Bcrit} and~\ref{thm:critical}). In the light gray region small localized data give global solutions (Theorem~\ref{thm:E}). The thick dashed curve is the critical curve of Corollary~\ref{cor:sharp}. It belongs to the blow-up region. In the left panel, the dotted hyperbola $pq=3$ shows the boundary of Theorem~\ref{thm:B}, which lies inside the region of Theorem~\ref{thm:A} (Remark~\ref{rem:BinA}). The thick solid curve is the boundary of the region of Theorem~\ref{thm:D}, which touches the dashed curve at $(1+\sqrt2,1+\sqrt2)$, and the dash-dotted lines show the boundary of the region of Theorem~\ref{thm:C}. The part of the light gray region lying between the dashed and the thick solid curves is the heavy-tail regime. In the right panel, the thick solid curve is the boundary of the union of the regions of Theorems~\ref{thm:C} and~\ref{thm:D}, and the part of the light gray region below it is covered by Theorem~\ref{thm:E} only. In the right panel, the dashed curve is the hyperbola $pq=3$, and blow-up is proved on and below it. There, the Kaplan-type argument adds only the hyperbola itself (Theorem~\ref{thm:Bcrit}).}
\label{fig:regions}
\end{figure}
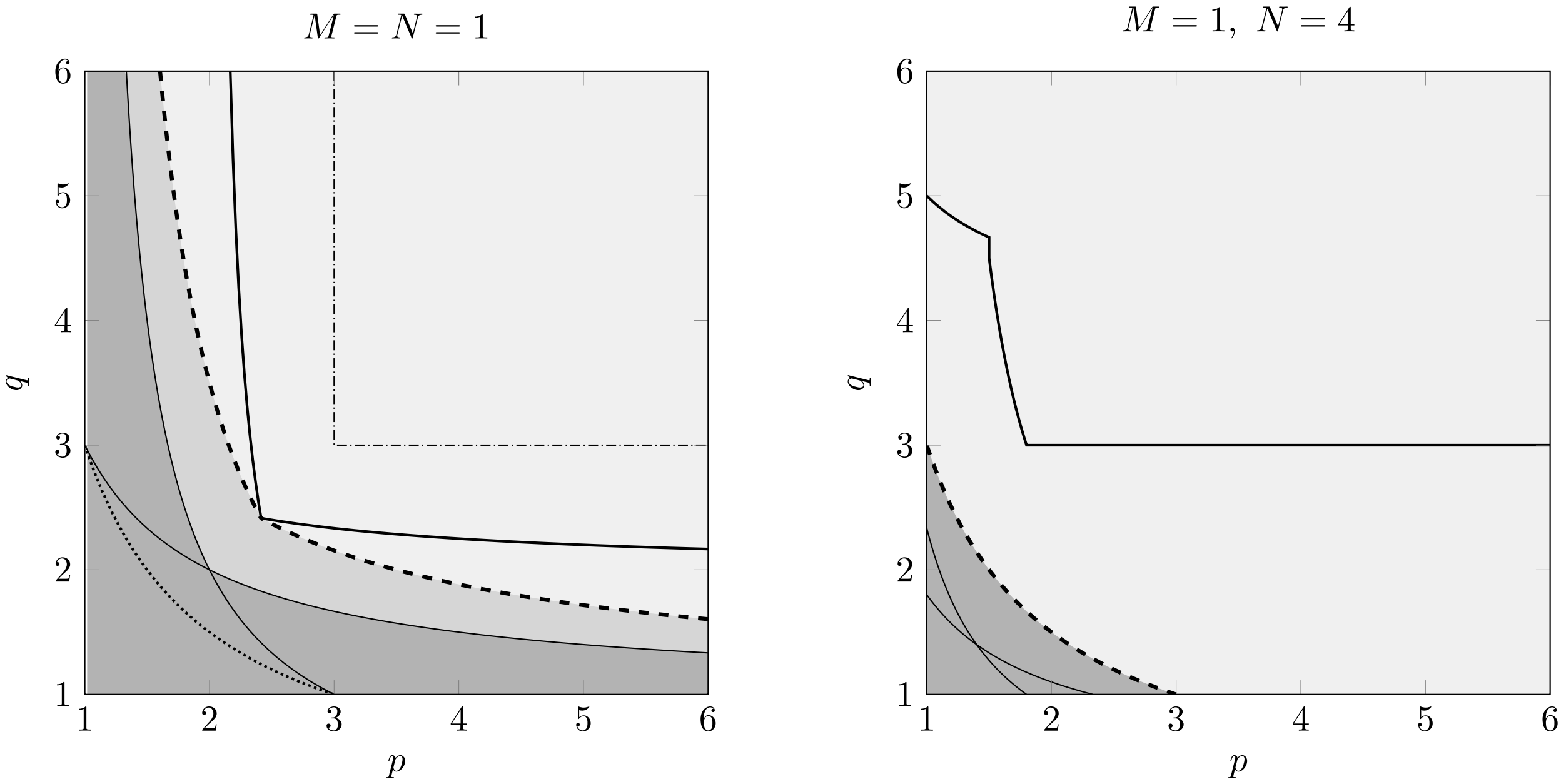

\subsection{Status of the problem}\label{subsec:status}
We now summarize what is proved and what remains open. The statements of this subsection refer only to Sections~\ref{sec:blowup} and~\ref{sec:global}.

\emph{Localized data.} By Corollary~\ref{cor:sharp}, the problem is settled. Every nontrivial nonnegative solution blows up in finite time exactly when one of the conditions \eqref{eq:conj} holds, the critical cases included, and otherwise small localized data give global bounded solutions. The global existence part rests on three results of increasing generality. Theorem~\ref{thm:C} keeps the partial masses bounded and does not use the spatial structure of the data. Theorem~\ref{thm:D} uses envelopes with a single term for each component. Denote by $\mathcal R_C$ and $\mathcal R_D$ the regions of these two theorems. By Lemma~\ref{lem:consistent}, both lie in $\{\theta_U<0,\ \theta_V<0\}$. The part of the global region that is covered by Theorem~\ref{thm:E} only is therefore the union of the two sets
\begin{gather*}
\mathcal O_1:=\Big\{pq>1+\frac2{\min\{M,N\}},\ \Gamma_1<0,\ \Gamma_2<0,\ \max\{\theta_U,\theta_V\}\ge0\Big\},\\
\mathcal O_2:=\{\theta_U<0,\ \theta_V<0\}\setminus\big(\mathcal R_C\cup\mathcal R_D\big).
\end{gather*}
The set $\mathcal O_2$ is empty when $\max\{M,N\}\le2$ (Remark~\ref{rem:D}(i)). The set $\mathcal O_1$ is nonempty for all $M,N$. Assume, for instance, that $M\le N$, and put $p_1:=(1+\sqrt{1+MN})/N$. Then $\mathcal O_1$ contains the points of the curve $\theta_V=0$, that is, $q=\frac2M+\frac1p$, with
\begin{equation*}
\max\{1,p_1\}<p<\frac M{M-2}\quad\text{if }M\ge3,\qquad p>\max\{1,p_1\}\quad\text{if }M\le2 .
\end{equation*}
This interval is nonempty, since $p_1\le p_c(N)<1+\frac2N\le1+\frac2M<\frac M{M-2}$ when $M\ge3$. Indeed, on this curve we have $pq-1=\frac{2p}M$. The upper bound on $p$ gives $q>1$, and $p>1$ gives $pq=1+\frac{2p}M>1+\frac2{\min\{M,N\}}$. Next, $\theta_U=q-\frac{Np}M<0$ is equivalent to $Np^2-2p-M>0$, that is, to $p>p_1$. Hence $\Gamma_2=\theta_U<0$ and $\Gamma_1=p\,\theta_U<0$. The case $N<M$ is symmetric, with the curve $\theta_U=0$. When $M=N$, however, $\mathcal O_1$ does not meet the diagonal, because $p=q$ gives $\theta_U=\theta_V$ and $\Gamma_1=\Gamma_2=(1+p)\theta_U$.

The set $\mathcal O_1$ is the \emph{heavy-tail regime}. There, exactly one of the numbers $\theta_U,\theta_V$ is nonnegative, since $\Gamma_1<0$ and $\theta_U\ge0$ force $\theta_V<-p\,\theta_U\le0$. If $\theta_U\ge0$, the tail $|y|^{2-Np}$ of the first generation of $U$, see \eqref{eq:gen1}, is too heavy for $U^q$ to be integrable in $y$, and the second generation of $V$ acquires the tail $|x|^{2e}$ of \eqref{eq:gen2}. Since $2ep+M=2\Gamma_1<0$, the source $V^p$ remains integrable in $x$. In the proof of Theorem~\ref{thm:E}, this regime corresponds to $2q\kappa<N$ (Remark~\ref{rem:E}(iii)). The set $\mathcal O_2$ is the \emph{near-field regime}. It appears only when $\max\{M,N\}\ge3$, and there the near-field terms $N_U$ and $N_V$ of \eqref{eq:envelopes} are needed. When $M=N=n\ge3$ and $p=q$, the set $\mathcal O_2$ meets the diagonal in the interval $(p_c(n),\min\{(1+\sqrt5)/2,1+\frac2n\}]$, which lies between the dashed curve and the marked values in the left panel of Figure~\ref{fig:sym}.

{\emph{Slowly decaying data.} Theorem~\ref{thm:tails} shows that slowly decaying tails always lead to blow-up, whatever the exponents. In particular, the decay exponent $m$ in Theorems~\ref{thm:D} and~\ref{thm:E} must satisfy $m\ge\max\{\alpha,\beta\}$ (Corollary~\ref{cor:slowdecay}). The proofs of these theorems require a larger exponent, and the optimal decay is not known.}

\emph{Data in $X$.} For data that are small in $X$ but not localized, the threshold is a different one. Small data in $X$ give global solutions under the assumptions of Theorem~\ref{thm:C}. When $M=N=n$, some arbitrarily small data in $X$ blow up as soon as $\frac n2\le\max\{\alpha,\beta\}$ (Proposition~\ref{prop:diagonal}), and this set of exponents meets the global region \eqref{eq:globalregion} of localized data. The exact threshold for small data in $X$ is not known (Section~\ref{sec:open}).

The questions that remain open in these three settings are discussed in Section~\ref{sec:open}.

\emph{Conclusion.} For localized data, the question of Levine is answered completely. System \eqref{eq:system} has a Fujita critical curve, given explicitly by \eqref{eq:qstar}, and this curve belongs to the blow-up range. It depends on $M$ and $N$ separately, it is not given by scaling, and it differs from the curve predicted in \cite{Levine1996} for every pair of dimensions. What remains open concerns data that are not localized, and the finer description of the solutions. The same methods also give the complete answer for the partially degenerate example \eqref{eq:FLU} of Fila, Levine and Uda (Theorem~\ref{thm:FLU}).

\section{Comparison with Levine's conjecture}\label{app:levine}

In this appendix we compare Levine's conjecture \eqref{eq:levineconj} with the results of this paper in detail. For the overlapping example \eqref{eq:FLU}, the comparison is given in Corollary~\ref{cor:FLUlevine}.

\begin{remark}\label{rem:levine}
We compare Levine's conjecture \eqref{eq:levineconj} with the results of this paper. Write $\mathcal L:=\{(p,q):\alpha\ge\frac M2\ \text{or}\ \beta\ge\frac N2\}$ for the blow-up region predicted by \eqref{eq:levineconj}.

(i) \emph{Every proved blow-up region lies in $\mathcal L$.} Indeed, if $pq\le1+\frac2M$, then $\alpha=\frac{p+1}{pq-1}\ge\frac{M(p+1)}2>\frac M2$, and similarly $pq\le1+\frac2N$ gives $\beta>\frac N2$. Moreover, $\frac N2+\frac M{2p}\le\beta$ implies $\beta>\frac N2$, and $\frac M2+\frac N{2q}\le\alpha$ implies $\alpha>\frac M2$. In particular, Corollary~\ref{cor:blowup} proves a part of the blow-up half of \eqref{eq:levineconj}. As formulated in \cite{Levine1996}, the global half of the conjecture also asserts the existence of nonglobal solutions, and this part holds for all $p,q>1$. Indeed, let $\phi=\phi^{(M)}_1$, $\chi=\phi^{(N)}_1$ and $\Lambda:=\max\{\lambda^{(M)},\lambda^{(N)}\}$, and assume that $\iint U_0\phi\chi\ge K_*\Lambda^\alpha$. If the solution were global, then Lemma~\ref{lem:average} with $t=0$, $R_1=R_2=1$ and $\tau'=0$ would show, after dropping the term $e^{-\lambda_2\tau}g(0)$, that $(f,g)$ satisfies \eqref{eq:odeineq}, and Lemma~\ref{lem:ode} would give $f(0)<K_*\Lambda^\alpha$, a contradiction. Hence large data always lead to blow-up, compare \cite[Theorem~1.1(b)]{FilaLevineUda1994}, \cite[Theorem~3.4]{Uda1995} and \cite[Lemma~5]{Levine1996}. Consequently, for small localized data, the global half of \eqref{eq:levineconj} follows from Theorem~\ref{thm:E}. Indeed, by the first part of this remark, the complement of $\mathcal L$ is contained in the set \eqref{eq:globalregion}.

(ii) \emph{When $M\neq N$, the blow-up half of \eqref{eq:levineconj} fails} (Corollary~\ref{cor:levine}(i)). The counterexamples form a nonempty open set of exponents, whose closure contains the point $(1+\frac2M,1+\frac2M)$ when $M<N$. For instance, for $(M,N)=(1,10)$ we have $p_\flat=\frac{12}7$, and $(p,q)=(2,\frac{16}5)$ gives global solutions while $\alpha=\frac59>\frac12$. Consequently, the strategy outlined in \cite[Lemmas~1--8]{Levine1996} cannot be completed in general. In particular, the lower bound $\liminf_{\varepsilon\to0^+}T_1(\varepsilon)/T(\varepsilon)>0$ on the lifetime of the subsolutions, which is required in \cite[Remark~2]{Levine1996}, cannot hold throughout the subcritical range, unless another step of the sketched argument fails. The heuristic behind \eqref{eq:levineconj} compares $\alpha$ with the decay rate $\frac M2$ of $U$ alone. However, the source $V^p$ that feeds $U$ is spread in $y$ and decays like $t^{-Np/2}$, so that the relevant comparison involves both dimensions, as in Theorem~\ref{thm:farfield} and Heuristic~\ref{heur:reduced}.

(iii) \emph{When $M=N=n$, the blow-up half of \eqref{eq:levineconj} fails as well, for localized data.} In this case $\mathcal L$ is the Escobedo--Herrero blow-up region \eqref{eq:EH} in $\R^n$, and it is disjoint from the region of Theorem~\ref{thm:C}. Indeed, if $\alpha\ge\frac n2$ and $q>1+\frac2n$, then $n(pq-1)\le2(p+1)$ and $n(pq-1)>np+2p-n$, whence $p<1+\frac2n$, and the case $\beta\ge\frac n2$ is symmetric. Moreover, Proposition~\ref{prop:diagonal} shows that, for every $(p,q)\in\mathcal L$, some arbitrarily small data in $X$ lead to blow-up. Thus Levine's threshold is exactly the threshold of diagonal data. For localized data it is not correct, in any dimension $n$. Indeed, by Corollary~\ref{cor:levine}(ii), small localized data give global solutions when $p=q\in(p_c(n),1+\frac2n]$, although $(p,p)\in\mathcal L$. More generally, the set of exponents in $\mathcal L$ for which small localized data give global solutions is $\mathcal L\cap\mathcal G$, and it contains a neighborhood of $(p,p)$ for every $p\in(p_c(n),1+\frac2n)$, since both $\mathcal G$ and the interior of $\mathcal L$ are open. Thus the difference between the two thresholds is entirely due to the localization of the data.

(iv) Levine also states \cite[Lemma~9]{Levine1996} that small-data global solutions exist when $\alpha<\frac M2$ and $\beta<\frac N2$, and he attributes this to a manuscript of Uda, where it is said to follow from standard comparison arguments. The corresponding published paper \cite{Uda1995} proves global existence for $\max\{\alpha,\beta\}<\frac n2$ only when $L_1$ and $L_2$ are uniformly elliptic on the whole space $\R^n$ \cite[Theorem~4.2]{Uda1995}. Its proof compares the fundamental solutions of $\partial_t-L_i$ with Gaussians, using Aronson's bounds \cite[Lemma~1.1]{Uda1995}, and reduces the problem to the case of Laplacians. For \eqref{eq:system}, such a comparison is impossible, since the kernel of $\Sx(t)$ on $\R^{M+N}$ is the product of a Gaussian in $x$ and a Dirac mass in $y$. Moreover, the threshold of \cite{Uda1995} involves the full dimension $n$, whereas Levine's statement involves $M$ and $N$ separately. Hence the argument of \cite{Uda1995} does not prove Levine's Lemma~9 for \eqref{eq:system}. For small localized data, the statement is nevertheless true, by (i) and Theorem~\ref{thm:E}. If this statement held for all sufficiently small data in $X$, it would complement Theorem~\ref{thm:C}, since the region $\{\alpha<\frac M2,\ \beta<\frac N2\}$ is not contained in that of Theorem~\ref{thm:C} (see the example $(2.9,10)$ in Remark~\ref{rem:shear}(ii)). When $M=N=n$, this region is the Escobedo--Herrero global region in $\R^n$, which Remark~\ref{rem:shear}(ii) identifies as an upper bound for the global region of data small in $X$. Levine's Lemma~9 would therefore give the exact threshold for small data in $X$ when $M=N$.
\end{remark}

\bigskip

\section*{Acknowledgments}
The author is grateful to Professor Howard A.~Levine for raising the question studied in this paper, for an inspiring exchange, and for his encouraging comments on an earlier version of the manuscript, which led to the results on the critical curves and on localized data.

\section*{Declarations}
\noindent\textbf{Funding.} This research received no external funding.

\noindent\textbf{Conflict of interest.} The author declares no conflict of interest.

\noindent\textbf{Data availability.} Not applicable.

\noindent\textbf{Use of AI tools.} During the preparation of this work, the author used an AI assistant to assist with lengthy symbolic and numerical computations and to check calculations and mathematical arguments. The author has carefully reviewed and independently verified all results, proofs, and conclusions and takes full responsibility for the content of this paper.

\end{document}